\documentclass[11pt,a4paper]{amsart}

\usepackage{mymacros_english_paper}
\usepackage{mymacros_common}

\title[Serre's positivity conjecture via normalized lengths and asymptotic complexes]{Serre's positivity conjecture via normalized lengths and asymptotic complexes}

\author[R. Ishizuka]{Ryo Ishizuka}
\address{Department of Mathematics, Institute of Science Tokyo, 2-12-1 Ookayama, Meguro, Tokyo 152-8551}
\email{ishizuka.r.ac@m.titech.ac.jp}

\thanks{2020 {\em Mathematics Subject Classification\/}: 13H15, 13D22, 13D15}

\keywords{Intersection multiplicity, normalized length, rational \(\K\)-theory, derived Morita theory}

\begin{document}

\begin{abstract}
    We give an exposition of OpenAI's proof of Serre's conjecture on the positivity of 
    intersection multiplicities. 
    The key step is to express the intersection multiplicity as a limit of normalized lengths. This relies on a comparison of two Euler characteristics on a category of asymptotic sequences of complexes, one defined using ordinary length and the other using normalized length after base change to a perfectoid ring. We establish this comparison using derived Morita theory and Galois descent for rational \(\K\)-theory with support.
    Our exposition closely follows the strategy of the original proof.
\end{abstract}

\maketitle 

\tableofcontents
\section{Introduction}

This paper gives an exposition of OpenAI's proof of Serre's conjecture on the positivity of intersection multiplicities:

\begin{conjecture}[{\cite{openai2026Positivity}*{Theorem 1.1}; \Cref{theo:Serre-positivity}}] \label{conj:SerreConjecture}
    Let \((R, \mfrakm_R, k)\) be a regular local ring and let \(M\) and \(N\) be nonzero finitely generated \(R\)-modules.
    If \(\length_R(M \otimes_R N)\) is finite and \(\dim(M) + \dim(N) = \dim(R)\), then we have the positivity of Serre's intersection multiplicity:
    \begin{equation*}
        \chi^R(M, N) \defeq \sum_{i \geq 0} (-1)^i \length_R(\Tor_i^R(M, N)) > 0.
    \end{equation*}
\end{conjecture}

For two nonzero finitely generated modules \(M\) and \(N\) over a regular local ring \(R\) with \(\length_R(M \otimes_R N) < \infty\), Serre \cite{serre1975Algebre} proved the inequality \(\dim(M) + \dim(N) \leq \dim(R)\) and proposed two conjectures; (1) the vanishing conjecture: \(\chi^R(M, N) = 0\) if \(\dim(M) + \dim(N) < \dim(R)\), and (2) the positivity conjecture: \(\chi^R(M, N) > 0\) if \(\dim(M) + \dim(N) = \dim(R)\).
He proved the vanishing conjecture and the positivity conjecture in the case where \(R\) contains a field or \(R\) is unramified in mixed characteristic.

Roberts \cite{roberts1985Vanishing} and Gillet--Soul\'e \cite{gillet1987Intersection} independently proved the vanishing conjecture in general.
Using de Jong's alteration theorem, Gabber proved the nonnegativity \(\chi^R(M, N) \geq 0\) in general (\cite{berthelot1997Alterations,hochster1999Nonnegativity}).

The remaining case of the positivity conjecture was settled by OpenAI in \cite{openai2026Positivity}.
In this paper, we follow the original strategy and give a detailed exposition of the arguments needed for \Cref{conj:SerreConjecture}.

\subsection{Strategy of the proof}

For the reader's convenience, we give an overview of the proof of Serre's conjecture.
We first describe the reduction steps. We then explain how normalized lengths are used to compute intersection multiplicities and how rational \(\K\)-theory and derived Morita theory are needed.

\subsubsection{Reduction to the generically Galois setup (\Cref{section:positivity-of-Serre})}

We begin with a reduction in the proof of Serre's conjecture.
To state it precisely and use it later, we introduce the following terminology.

\begin{definition} \label{def:setup}
    A \emph{generically Galois setup} is a triple \((A, \Gamma, \underline{x})\) satisfying the following conditions:
    \begin{itemize}
        \item \(A\) is a regular local ring \((A, \mfrakm_A, k)\) of dimension \(d > 0\) with perfect residue field \(k\) of characteristic \(p > 0\).
        \item \(\Gamma\) is a noetherian normal local domain that is a finite extension of \(A\) with the same residue field.
        \item \(\underline{x} = x_1, \dots, x_d\) is a system of parameters of \(A\), with \(x_1 = p\) if \(A\) is of mixed characteristic \((0, p)\).
        \item The extension \(\Frac(\Gamma)/\Frac(A)\) is Galois with Galois group \(G\).\footnote{In this case, \(G\) acts on \(\Gamma\) over \(A\) and there exists an element \(g \in \mfrakm_A \setminus \{0\}\) such that \(A[1/g] \to \Gamma[1/g]\) is finite étale and \(\Gamma^G = A\) holds.}
    \end{itemize}
    We call such a triple \((A, \Gamma, \underline{x})\) an \emph{unramified generically Galois setup} if \(A\) is \(\mfrakm_A\)-adically complete and unramified, and \(\underline{x}\) is a regular system of parameters.
    Here \(A\) is unramified if it is of characteristic \(p\) or if it is of mixed characteristic \((0, p)\) and \(p \in \mfrakm_A \setminus \mfrakm_A^{2}\).
\end{definition}

Using this terminology, we can reduce the positivity conjecture to the following statement:

\begin{maintheorem}[{\Cref{lem:reduction,theo:Serre-positivity-setup-case}; cf.~\cite{openai2026Positivity}*{\S 5}}] \label{maintheo:reduction-to-setup}
    Let \((R, \mfrakm_R, k)\) be a complete regular local ring with algebraically closed residue field of characteristic \(p > 0\).
    Let \(S\) and \(T\) be positive-dimensional normal local domains that are finite over \(R\) and have the same residue field \(k\).
    Suppose that they admit unramified generically Galois setups \((A_S, S, \underline{s})\) and \((A_T, T, \underline{t})\), respectively.
    In this situation, if \(\length_R(S \otimes_R T) < \infty\) and \(\dim(S) + \dim(T) = \dim(R)\), then \(\chi^R(S, T) > 0\) holds.
\end{maintheorem}

By \Cref{lem:Serre-regular-sequence}, we can choose an \(R\)-regular sequence \(\underline{r} = r_1, \dots, r_{\dim(S)}\) in \(\ker(R \to T)\) whose image in \(S\) is a system of parameters of \(S\).

\subsubsection{Normalized lengths and faithful flatness with respect to a length function (\Cref{section:length-functions,section:normalized-length})}

The proof of \Cref{maintheo:reduction-to-setup} relies on the following existence theorem for an unramified generically Galois setup.

\begin{maintheorem}[{\Cref{cor:setup-basic-setup}; cf.~\cite{openai2026Positivity}*{\S 2}}] \label{maintheo:existence-normalized-lengths}
    Let \((A, \Gamma, \underline{x})\) be an unramified generically Galois setup.
    \begin{enumerate}
        \item (\Cref{lem:normalized-length-base-change}): There exists a sequence \(\{\Gamma_n\}_{n \geq 0}\) of finite free extensions of local \(\Gamma\)-algebras with a length function \(\lambda_{\Gamma}\) defined on all \(\mfrakm_{\Gamma}^{\infty}\)-torsion \(\Gamma_{\infty}\)-modules, where \(\Gamma_{\infty} \defeq \varinjlim_n \Gamma_n\). For any finite length \(\Gamma_n\)-module \(M_n\), we have
        \begin{equation*}
            \lambda_{\Gamma}(M_n \otimes_{\Gamma_n} \Gamma_{\infty}) = \frac{\length_{\Gamma_n}(M_n)}{\rank_{\Gamma}(\Gamma_n)}.
        \end{equation*}
        \item (\Cref{theo:normalized-length-nontrivial}): There exists a (perfectoid) \(\Gamma_{\infty}\)-algebra \(C\) such that
        \begin{equation*}
            \lambda_{\Gamma}(\Tor_i^A(k, C)) = \begin{cases}
                \rank_A(\Gamma) & (i = 0), \\
                0 & (i > 0).
            \end{cases}
        \end{equation*}
    \end{enumerate}
    The action of \(G\) on \(\Gamma\) extends compatibly to \(\{\Gamma_n\}_{n \geq 0}\) and to \(C\), and \(\lambda_{\Gamma}\) is preserved under the extension of scalars along the induced automorphism  on \(\Gamma_{\infty}\).
\end{maintheorem}

\begin{remark} \label{remark:maintheorem-existence-normalized-lengths}
    Here are some remarks on \Cref{maintheo:existence-normalized-lengths}:
    \begin{enumerate}
        \item The function \(\lambda_{\Gamma}\) is called the \emph{normalized length} on \(\Gamma_{\infty}\) (with respect to \(\{\Gamma_n\}_{n \geq 0}\)). This notion goes back to Faltings (\cite{faltings2002Almost}) and was further developed by Gabber--Ramero (\cite{gabber2018Foundations}*{\S 14.5}).
        \item Part (2) can be interpreted as saying that \(C\) is ``faithfully flat over \(A\) up to \(\lambda_{\Gamma}\)-length'', which we call \emph{\(\lambda_{\Gamma}\)-completely faithfully flat over \(A\)} (\Cref{def:lambda-completely-faithfully-flat}).
        \item The existence of such \(C\) essentially follows from the theory of \emph{perfectoid algebras}. We use the almost purity theorem and the isogeny theorem of perfectoidization introduced by Bhatt--Scholze and Cai--Lee--Ma--Schwede--Tucker (\cite{bhatt2022Prismsa}*{Theorem 10.9} and \cite{cai2025Perfectoida}*{Proposition 2.23}). This is the \emph{only} part where we use the perfectoid theory in this paper.
    \end{enumerate}
\end{remark}

We establish some basic properties of length functions and \(\lambda_{\Gamma}\)-completely faithfully flat algebras in \Cref{section:length-functions}. In particular, we show that such \(C\) satisfies \(\lambda_{\Gamma}(H_i(\underline{y}; C)) = 0\) for \(i > 0\) and \(\infty > \lambda_{\Gamma}(C/(\underline{y})C) > 0\) for any system of parameters \(\underline{y}\) of \(\Gamma\) (\Cref{prop:nontrivial-CM}).
These properties play an important role in the proofs of \Cref{prop:normalized-length-approximation} and \Cref{cor:length-Koszul-bound} stated below.

\subsubsection{Intersection multiplicity as limits of normalized lengths (\Cref{section:normalized-length,sec:euler-comparison})}

We now explain how the intersection multiplicity \(\chi^R(S, T)\) can be computed by the limit of normalized lengths.
Under the following notations, we first use \(C_S\) to replace the ordinary length appearing in \(\chi^R(S, T)\) by normalized lengths and then we approximate them by rescaled ordinary lengths. Finally using \(C_T\), we replace the resulting alternating sum by a normalized length again.

\begin{maintheorem}[{cf.~\cite{openai2026Positivity}*{\S 5}}] \label{maintheo:approximation-by-normalized-lengths}
    Keep the setting of \Cref{maintheo:reduction-to-setup} and let \(\lambda_{S}\), \(\lambda_{T}\) and \(C_S\), \(C_T\) be as in \Cref{maintheo:existence-normalized-lengths} for the unramified generically Galois setups \((A_S, S, \underline{s})\) and \((A_T, T, \underline{t})\), respectively.
    \begin{enumerate}
        \item (\Cref{cor:Euler-characteristic-equal-perfect}): Fix a perfect \(S\)-complex \(P\) with \(\length_{S}(H_i(P)) < \infty\) for any \(i \in \setZ\). Then the equality
        \begin{equation*}
            \sum_{i \in \setZ} (-1)^i \length_{S}(H_i(P)) = \sum_{i \in \setZ} (-1)^i \lambda_{S}(H_i(P \otimes^L_{S} C_S))
        \end{equation*}
        holds in \(\setR\).
        \item (\Cref{prop:normalized-length-approximation}): There exists a sequence \(\{C_{S,n}\}_{n \geq 0}\) of finite \(R/(\underline{r})\)-modules and a sequence of positive integers \(\{s_n\}_{n \geq 0}\) such that \(\mfrakm_R^a C_{S,n} = 0\) for some \(a > 0\) independent of \(n\) and
        \begin{equation*}
            \lambda_{S}(\Tor^R_i(N, C_S)) = \lim_{n \to \infty} \frac{\length_{R/(\underline{r})}(\Tor^{R/(\underline{r})}_i(N, C_{S,n}))}{s_n}
        \end{equation*}
        holds for any finite \(R/(\underline{r})\)-module \(N\) and any \(i \geq 0\).
        \item (\Cref{cor:Euler-characteristic-equal-perfectoid}): In the situation of (2), we have
        \begin{equation*}
            \lim_{n \to \infty} \sum_{i=0}^{\dim(T)} (-1)^i \frac{\length_{R/(\underline{r})}(\Tor_i^{R/(\underline{r})}(T, C_{S, n}))}{s_n} = \lim_{n \to \infty} \frac{\lambda_{T}(C_{S, n} \otimes_{R/(\underline{r})} C_T)}{s_n}.
        \end{equation*}
    \end{enumerate}
\end{maintheorem}

Applying (1) to \(P = S \otimes_R^L T\) and using a higher vanishing of \(\lambda_{S}\) on the Tor groups (\Cref{cor:nontrivial-Tor}), we can identify \(\chi^R(S, T)\) with an alternating sum of normalized lengths.
By (2) and (3), this equals the limit on the right-hand side of (3).
Then we can show that this limit is bounded below by the positive product \(\lambda_S(C_S/\mfrakm_S C_S) \cdot \lambda_T(C_T/\mfrakm_T C_T)\); see the proof of \Cref{theo:Serre-positivity-setup-case} for details.

\subsubsection{Rational \(\K\)-theory and comparison of Euler characteristics (\Cref{section:rational-K-theory,sec:euler-comparison})}

Since \(R/(\underline{r})\) is not necessarily regular, \(C_{S, n}\) may have infinite projective dimension over \(R/(\underline{r})\).
However, \Cref{maintheo:approximation-by-normalized-lengths}(2) gives an asymptotic behavior \(\beta_i^{R/(\underline{r})}(C_{S, n}) = \smallo(s_n)\) of Betti numbers for \(i > \dim(T)\).
To show \Cref{maintheo:approximation-by-normalized-lengths} (1) and (3), we need to work in a category of sequences of complexes whose higher terms are asymptotically negligible as follows.

\begin{definition}[{\Cref{def:category-of-sequences}}]
    Let \((A, \Gamma, \underline{x})\) be an unramified generically Galois setup and let \(\{s_n\}_{n \geq 0}\) be a sequence of positive integers.
    The category of sequences \(\mcalS_{\{s_n\}}(\Gamma)\) with growth \(\{s_n\}_{n \geq 0}\) is the thick full subcategory of \(\prod_{n \geq 0} \mcalD(\Gamma)\) generated by \((\Gamma^{a_n})_{n \geq 0}\) satisfying \(a_n = \bigO(s_n)\).
    We also define \(\mcalN_{\{s_n\}}(\Gamma)\) to be the thick full subcategory generated by the sequences \((\Gamma^{a_n})_{n \geq 0}\) satisfying \(a_n = o(s_n)\).
    Their full subcategories \(\mcalS_{\{s_n\}}^{\mfrakm_A}(\Gamma)\) and \(\mcalN_{\{s_n\}}^{\mfrakm_A}(\Gamma)\) consist of sequences \(F = (F_n)_{n \geq 0}\) such that \(x_i^v \cdot \id_F \simeq 0\) for some \(v \geq 1\) and for any \(1 \leq i \leq d\).

    Then we define \emph{the category of supported asymptotic sequences of complexes} \(\mcalP_{\{s_n\}}^{\mfrakm_A}(\Gamma)\) with growth \(\{s_n\}_{n \geq 0}\) to be the idempotent completion of the Verdier quotient \(\mcalS_{\{s_n\}}^{\mfrakm_A}(\Gamma)/\mcalN_{\{s_n\}}^{\mfrakm_A}(\Gamma)\) (\Cref{lem:category-of-sequences-supported-properties}).
    When \(A = \Gamma\), we can equip these categories with natural \(t\)-structures whose hearts can be identified with the abelian categories of sequences of finite length modules and a Serre quotient (\Cref{lem:category-of-sequences-heart}).
\end{definition}

To compare Euler characteristics without assuming that the sequences converge, we work in the real vector space \(V \defeq \ell^\infty(\setZ_{\geq 0}, \setR)/ c_0(\setZ_{\geq 0}, \setR)\) of bounded sequences modulo sequences converging to zero.
Then we can define additive functions
\begin{equation*}
    \chi_{\Gamma}, \chi_{C} \colon \K_0(\mcalP_{\{s_n\}}^{\mfrakm_A}(\Gamma)) \to V,
\end{equation*}
satisfying
\begin{align*}
    \chi_{\Gamma}([q_{\Gamma}(F)]) & = \bracketlr{\parenlr{\sum_{i \in \setZ} (-1)^i \frac{\length_{\Gamma}(H_i(F_n))}{s_n}}_{n \geq 0}}, \\
    \chi_{C}([q_{\Gamma}(F)]) & = \bracketlr{\parenlr{\sum_{i \in \setZ} (-1)^i \frac{\lambda_{\Gamma}(H_i(F_n \otimes^L_{\Gamma} C))}{s_n}}_{n \geq 0}}
\end{align*}
in \(V\), where \(F = (F_n) \in \mcalS_{\{s_n\}}^{\mfrakm_A}(\Gamma)\) and \(q_{\Gamma} \colon \mcalS_{\{s_n\}}^{\mfrakm_A}(\Gamma) \to \mcalP_{\{s_n\}}^{\mfrakm_A}(\Gamma)\) is the quotient functor (\Cref{lem:Euler-characteristic-computation}).

The key step is to prove that these two functions coincide.
For this purpose, we use derived Morita theory and Galois descent of rational \(\K\)-theory with support.

\begin{maintheorem}[{cf.~\cite{openai2026Positivity}*{\S\S 3--4}}] \label{maintheo:Euler-characteristic-equal}
    Let \((A, \Gamma, \underline{x})\) be an unramified generically Galois setup with Galois group \(G\) and fix a sequence of positive integers \(\{s_n\}_{n \geq 0}\).
    Writing \(f \colon A \to \Gamma\) for the canonical inclusion, we have the following properties: 
    \begin{enumerate} 
        \item (\Cref{prop:category-of-sequences-derived-Morita}): There exists a connective \(\setE_1\)-\(A\)-algebra \(H\) for which we have natural \(A\)-linear equivalences
        \begin{equation*}
            \mcalP_{\{s_n\}}^{\mfrakm_A}(\Gamma) \simeq \Perf^{\mfrakm_A}(H \otimes^L_A \Gamma) \quad \text{and} \quad \mcalP_{\{s_n\}}^{\mfrakm_A}(A) \simeq \Perf^{\mfrakm_A}(H)
        \end{equation*}
        of stable \(\infty\)-categories.
        \item (\Cref{prop:K-theory-supported-Galois}): Restriction and extension of scalars along \(f\) induce morphisms \(f_* \colon \K_0^{\mfrakm_A}(\Gamma \otimes^L_A H)_{\setQ} \rightleftarrows \K_0^{\mfrakm_A}(H)_{\setQ} \colon f^*\) of \(\setQ\)-vector spaces and they satisfy
        \begin{equation*}
            f_*f^*(y) = \rank_A(\Gamma) \cdot y, \quad f^*f_*(x) = \sum_{g \in G} g^*(x),
        \end{equation*}
        for any \(y \in \K_0^{\mfrakm_A}(H)_{\setQ}\) and \(x \in \K_0^{\mfrakm_A}(\Gamma \otimes^L_A H)_{\setQ}\), where \(\K_0^{\mfrakm_A}(\Gamma \otimes^L_A H)_{\setQ} \defeq \K_0(\Perf^{\mfrakm_A}(\Gamma \otimes^L_A H)) \otimes_{\setZ} \setQ\).
        \item (\Cref{lem:Euler-characteristic-equal} and \Cref{cor:K-theory-supported-Galois-unique}): Any \(G\)-invariant group homomorphism \(\K_0(\mcalP_{\{s_n\}}^{\mfrakm_A}(\Gamma)) \to V\) is uniquely determined by its value on the classes \([f^*(q_A(M))] \in \K_0(\mcalP_{\{s_n\}}^{\mfrakm_A}(\Gamma))\) for all \(M \in \mcalS_{\{s_n\}}^{\mfrakm_A}(A)^{\heartsuit}\).
        \item (\Cref{theo:Euler-characteristic-equal}): The two additive functions \(\chi_{\Gamma}\) and \(\chi_{C}\) coincide.
    \end{enumerate}
\end{maintheorem}

The second equality in (2) is deduced from the Galois descent property of rational \(\K\)-theory with support stated in \cite{openai2026Positivity}*{Theorem 3.1}, which we prove in detail in \Cref{theo:Galois-descent-general}. This proof requires results on \(\K\)-theory in \cites{blumberg2013Universal,land2019Ktheory}.

Combining this comparison with \Cref{prop:normalized-length-approximation}, we obtain \Cref{maintheo:approximation-by-normalized-lengths} and complete the proof of \Cref{conj:SerreConjecture}.

\subsection{Related work}

In addition to this paper, several related works have appeared since \cite{openai2026Positivity}.

\begin{itemize}
    \item Ma \cites{ma2026Short} gave a shorter proof inspired by his previous work on lim Cohen--Macaulay sequences (\cite{bhatt2026Lim}). He uses a descent result in rational \(\K\)-theory with support and his theory on (perfectoid) Dutta multiplicities developed in \cite{ma2026Lechs}. He avoids the construction of the category of asymptotic sequences of complexes and derived Morita theory by using a reduction to the diagonal via \(A_{\inf}\).
    \item Lau gave a different proof in \cite{lau2026Classical} based on Gabber's use of de Jong's alterations theorem.
    \item The expository article \cite{jiang2026Cauchy}, contributed to Hexagon by Jiang, discusses normalized length from the viewpoint of Cauchy completions of categories with respect to a measure.
\end{itemize}

In this paper, we retain the category of asymptotic sequences of complexes used in the original proof in \cite{openai2026Positivity}.
We also explain how its description by derived Morita theory allows us to use the transfer identities (\Cref{maintheo:Euler-characteristic-equal}(2)) coming from Galois descent for rational \(\K\)-theory with support.

\subsection{Notation} \label{notation}

\begin{itemize}
    \item Unless otherwise specified, all rings are commutative and have an identity. For a ring \(\Gamma\), we denote by \(\Mod(\Gamma)\) the category of \(\Gamma\)-modules and by \(\mcalD(\Gamma)\) the derived \(\infty\)-category of \(\Gamma\)-modules. The full subcategory of \(\mcalD(\Gamma)\) consisting of perfect complexes is denoted by \(\Perf(\Gamma)\).
    \item We use the term \emph{discrete ring} to distinguish an ordinary ring from an \(\setE_1\)-ring spectrum.
    \item We use homological grading throughout this paper.
    \item A module \(M\) over a ring \(\Gamma\) is said to be \emph{\(J^{\infty}\)-torsion} for an ideal \(J \subseteq \Gamma\) if there exists \(n > 0\) such that \(J^n M = 0\).
    \item As usual, we use the notion of \emph{length} of a module \(M\) over a noetherian local ring \(A\) and denote it by \(\length_A(M)\).
    When we use length functions in the sense of \Cref{def:length-function}, we say \emph{\(\lambda\)-length} to distinguish it from the usual length.
    \item For a sequence \(\{a_n\}_{n \geq 0}\) of real numbers and a sequence \(\{s_n\}_{n \geq 0}\) of positive real numbers, we write \(a_n = \bigO(s_n)\) if there exists a constant \(C > 0\) such that \(\abs{a_n} \leq C \abs{s_n}\) for all \(n \geq 0\). We write \(a_n = \smallo(s_n)\) if \(\lim_{n \to \infty} a_n/s_n = 0\).
    \item Let \(\Cat_{\infty}^{\perf}\) be the \(\infty\)-category of small idempotent-complete stable \(\infty\)-categories and exact functors (\cite{land2019Ktheory}*{Notation 1.1}). It admits a symmetric monoidal structure and \(\Perf(\Gamma)\) becomes a commutative algebra object in \(\Cat_{\infty}^{\perf}\).
    \item A \emph{\(\Gamma\)-linear \(\infty\)-category} is an object of the module category \(\Mod_{\Perf(\Gamma)}(\Cat_{\infty}^{\perf})\). We denote the relative tensor product of \(\Gamma\)-linear \(\infty\)-categories by \(- \otimes_{\Perf(\Gamma)} -\), which preserves exact sequences (\cite{land2019Ktheory}*{Lemma 3.12}). We also have a canonical functor \(\mcalC \times \mcalD \to \mcalC \otimes_{\Perf(\Gamma)} \mcalD\) and we denote it by \(- \boxtimes -\). See \cite{lurie2017Higher}*{\S 4.5}, \cite{land2019Ktheory}*{Remark 1.18}, and \cite{perry2019Noncommutative}*{\S 2.3} for more details.
\end{itemize}

\subsection{Acknowledgements and AI disclosure}
The author first made use of ChatGPT to understand the original proof, to reconstruct the arguments in \cite{openai2026Positivity}, and to prepare preliminary notes for this exposition.
The author then wrote the manuscript independently, with assistance from ChatGPT in correcting grammatical and typographical errors.
The author takes full responsibility for the content of this article.

The author was supported by JSPS KAKENHI Grant Number JP24KJ1085.

\section{Preliminaries on length functions} \label{section:length-functions}

We start with some preliminaries on the general theory of length functions and a notion of \(\lambda\)-completely faithfully flat algebras.

\subsection{Length functions}

\begin{definition} \label{def:length-function}
    Let \(\Gamma\) be a ring and let \(\mcalM\) be a Serre subcategory of \(\Mod(\Gamma)\).
    A \emph{length function} on \(\mcalM\) is a function \(\lambda \colon \mcalM \to \setR_{\geq 0} \cup \{\infty\}\) satisfying the following conditions:
    \begin{enumerate}
        \item \(\lambda(0) = 0\).
        \item For any \(M \cong N\) in \(\mcalM\), we have \(\lambda(M) = \lambda(N)\).
        \item For any short exact sequence \(0 \to N \to M \to L \to 0\) in \(\mcalM\), we have \(\lambda(M) = \lambda(N) + \lambda(L)\).
        \item For any \(M \in \mcalM\), we have \(\lambda(M) = \sup\set{\lambda(N)}{N \subseteq M, N \in \mcalM \  \text{finitely generated}}\).
    \end{enumerate}
    We call \(\lambda(M)\) the \emph{\(\lambda\)-length} of \(M\).
    Unless otherwise specified, we do not mention on which subcategory \(\lambda\) is defined, and we just say \(\lambda\) is a length function on \(\Gamma\).

    For any morphism \(f \colon N \to M\) in \(\mcalM\), we define
    \begin{equation*}
        \delta_{\lambda}(f) \defeq \lambda(\Ker(f)) + \lambda(\Coker(f)).
    \end{equation*}
    The morphism \(f\) is a \emph{\(\lambda\)-isomorphism} if \(\delta_{\lambda}(f) = 0\).
\end{definition}

\begin{lemma} \label{lem:properties-length-function}
    Let \(\Gamma\) be a ring and let \(\lambda\) be a length function on \(\Gamma\) with \(\lambda(\Gamma) < \infty\).
    \begin{enumerate}
        \item The full subcategory consisting of modules whose \(\lambda\)-length is zero is a Serre subcategory of \(\Mod(\Gamma)\).
        \item This \(\lambda\) is determined by the values on finitely presented \(\Gamma\)-modules.
        \item Fix a set of ideals \(\{I_n\}_{n \geq 0}\) in \(\Gamma\) and a \(\Gamma\)-module \(M\) satisfying \(\lim_{n \to \infty} \lambda(\Gamma/I_n) = 0\) and \(I_n M = 0\) for all \(n \geq 0\). Then \(\lambda(M) = 0\).
        \item For any morphisms \(f, g \colon N \to M\) and \(h \colon M \to L\) of \(\Gamma\)-modules with finite \(\lambda\)-length, we have
        \begin{align*}
            \lambda(\Image(f + g)) \leq \lambda(\Image(f)) + \lambda(\Image(g)), \quad & \lambda(\Image(h \circ f)) \leq \min\{\lambda(\Image(h)), \  \lambda(\Image(f))\}, \\
            \delta_{\lambda}(f) = \lambda(M) + \lambda(N) - 2 \lambda(\Image(f)), \quad & \delta_{\lambda}(h \circ f) \leq \delta_{\lambda}(h) + \delta_{\lambda}(f).
        \end{align*}
        In particular, \(\abs{\lambda(M) - \lambda(N)} \leq \delta_{\lambda}(f)\).
    \end{enumerate}
    Part (4) holds for any length function \(\lambda\) on \(\Gamma\) without assuming \(\lambda(\Gamma) < \infty\).
\end{lemma}

\begin{proof}
    (1): This follows from the additivity of \(\lambda\) in short exact sequences.
    
    (2): By \Cref{def:length-function}(4), it suffices to show that \(\lambda(M)\) for any finitely generated \(\Gamma\)-module \(M\) is determined by the value of \(\lambda(N)\) for finitely presented \(\Gamma\)-modules \(N\).
    Take a presentation \(0 \to K \to \Gamma^n \to M \to 0\).
    Then we have
    \begin{align*}
        \lambda(M) & = \lambda(\Gamma^n) - \lambda(K) = \inf\set{\lambda(\Gamma^n) - \lambda(K')}{K' \subseteq K, \  K' \text{ finitely generated}} \\
        & = \inf\set{\lambda(\Gamma^n/K')}{K' \subseteq K, \  K' \text{ finitely generated}},
    \end{align*}
    which is determined by the value of finitely presented \(\Gamma\)-modules \(\Gamma^n/K'\).
    
    (3): Fix a surjection \(\Gamma^a \twoheadrightarrow M'\) for any finitely generated submodule \(M' \subseteq M\).
    Using \(I_nM = 0\), this surjection induces a surjection \((\Gamma/I_n)^a \twoheadrightarrow M'\), which shows that \(\lambda(M') \leq a \cdot \lambda(\Gamma/I_n)\) for any \(n \geq 0\).
    So \(\lambda(M') = 0\) by taking the limit \(n \to \infty\). This shows that \(\lambda(M) = 0\) by \Cref{def:length-function}(4).
    
    (4): The four relations follow from the additivity of \(\lambda\) in short exact sequences.
    The last assertion follows from the fourth formula.
\end{proof}

\begin{lemma} \label{lem:complex-length}
    Let \(\Gamma\) be a ring and let \(\lambda\) be a length function on \(\Gamma\).
    Take a complex \(M_{\bullet}\) of \(\Gamma\)-modules with finite \(\lambda\)-length.
    Then we have \(\lambda(H_i(M_{\bullet})) \leq \lambda(M_i)\) and, if \(M_{\bullet}\) is bounded, then we have
    \begin{equation*}
        \sum_{i \in \setZ} (-1)^i \lambda(H_i(M_{\bullet})) = \sum_{i \in \setZ} (-1)^i \lambda(M_i).
    \end{equation*}
\end{lemma}

\begin{proof}
    The short exact sequences \(0 \to \Image(d_{i+1}) \to \Ker(d_i) \to H_i(M_{\bullet}) \to 0\) and \(0 \to \Ker(d_i) \to M_i \to \Image(d_i) \to 0\) imply
    \begin{equation*}
        \lambda(H_i(M_{\bullet})) = \lambda(\Ker(d_i)) - \lambda(\Image(d_{i+1})) \leq \lambda(\Ker(d_i)) \leq \lambda(M_i) = \lambda(\Ker(d_i)) + \lambda(\Image(d_i))
    \end{equation*}
    for any \(i \in \setZ\).
    This proves the first assertion and the second assertion follows from the alternating sum of them.
\end{proof}

\begin{lemma} \label{lem:Approximation-length}
    Let \(\Gamma\) be a ring and let \(\lambda\) be a length function on \(\Gamma\) with \(\lambda(\Gamma) < \infty\).
    For any \(\Gamma\)-module \(M\) with finite \(\lambda\)-length and for any \(\epsilon > 0\), there exists a finitely presented \(\Gamma\)-module \(M_{\epsilon}\) and a morphism \(f_{\epsilon} \colon M_{\epsilon} \to M\) of \(\Gamma\)-modules with finite \(\lambda\)-length such that \(\delta_{\lambda}(f_{\epsilon}) < \epsilon\).
\end{lemma}

\begin{proof}
    By \Cref{def:length-function}(4), we can take a finitely generated submodule \(N_0 \subseteq M\) such that \(\lambda(M/N_0) < \epsilon/2\).
    Taking an exact sequence \(0 \to K_0 \to \Gamma^n \to N_0 \to 0\), using the same approximation argument for \(K_0\), we know
    \begin{equation*}
        \lambda(N_0) = \inf\set{\lambda(\Gamma^n/K)}{K \subseteq K_0, \  K \text{ finitely generated}}.
    \end{equation*}
    Hence we can find a finitely generated submodule \(K \subseteq K_0\) such that \(\lambda(\Gamma^n/K) - \lambda(N_0) < \epsilon/2\).
    Let \(M_{\epsilon} \defeq \Gamma^n/K\) and let \(f_{\epsilon} \colon M_{\epsilon} \to M\) be the composition \(M_{\epsilon} \twoheadrightarrow N_0 \hookrightarrow M\).
    Then we have
    \begin{equation*}
        \delta_{\lambda}(f_{\epsilon}) \leq \delta_{\lambda}(M_{\epsilon} \twoheadrightarrow N_0) + \delta_{\lambda}(N_0 \hookrightarrow M) \leq \lambda(M_{\epsilon}) - \lambda(N_0) + \lambda(M/N_0) < \epsilon
    \end{equation*}
    as desired.
\end{proof}

\begin{lemma} \label{lem:Limit-length}
    Let \(\Gamma\) be a ring and let \(\lambda\) be a length function on \(\Gamma\) with \(\lambda(\Gamma) < \infty\).
    Let \(\{f_n \colon M_n \to M\}_{n \geq 0}\) be a set of morphisms of finite \(\lambda\)-length modules.
    Then we have
    \begin{equation*}
        \abs{\lambda(M_n) - \lambda(M)} \leq \delta_{\lambda}(f_n)
    \end{equation*}
    for any \(n \geq 0\).
    In particular, if \(\lim_{n \to \infty} \delta_{\lambda}(f_n) = 0\), then we have \(\lim_{n \to \infty} \lambda(M_n) = \lambda(M)\).
\end{lemma}

\begin{proof}
    This is \Cref{lem:properties-length-function}(4).
\end{proof}

\begin{lemma} \label{lem:Tensor-length}
    Let \(A \to \Gamma\) be a morphism of rings and let \(\lambda\) be a length function on \(\Gamma\).
    Pick a complex \(F\) of finite free \(A\)-modules and a morphism \(f \colon N \to M\) of \(\Gamma\)-modules with finite \(\lambda\)-length.
    Then we have
    \begin{equation*}
        \delta_{\lambda}(H_i(F \otimes_A f)) \leq \parenlr{\rank_A(F_{i-1}) + \rank_A(F_i) + \rank_A(F_{i+1})} \delta_{\lambda}(f),
    \end{equation*}
    where \(H_i(F \otimes_A f) \colon H_i(F \otimes_A N) \to H_i(F \otimes_A M)\) is the induced morphism on the \(i\)-th homology.
\end{lemma}

\begin{proof}
    Factor \(f\) as a surjection \(f_1 \colon N \twoheadrightarrow L\) followed by an injection \(f_2 \colon L \hookrightarrow M\).
    Then we have
    \begin{equation*}
        \delta_{\lambda}(H_i(F \otimes_A f)) = \delta_{\lambda}(H_i(F \otimes_A f_2) \circ H_i(F \otimes_A f_1)) \leq \delta_{\lambda}(H_i(F \otimes_A f_2)) + \delta_{\lambda}(H_i(F \otimes_A f_1))
    \end{equation*}
    by \Cref{lem:properties-length-function}(4).
    The long exact sequence of homology for the short exact sequence shows that this sum is bounded by
    \begin{equation*}
        \lambda(H_i(F \otimes_A \coker(f_2))) + \lambda(H_{i+1}(F \otimes_A \coker(f_2))) + \lambda(H_{i-1}(F \otimes_A \ker(f_1))) + \lambda(H_i(F \otimes_A \ker(f_1))).
    \end{equation*}
    Since each \(F_i\) is finite free, \Cref{lem:complex-length} shows that this is bounded by
    \begin{equation*}
        (\rank_A(F_i) + \rank_A(F_{i+1})) \cdot \lambda(\coker(f)) + (\rank_A(F_{i}) + \rank_A(F_{i-1})) \cdot \lambda(\ker(f))
    \end{equation*}
    which is bounded by \(\parenlr{\rank_A(F_{i-1}) + \rank_A(F_i) + \rank_A(F_{i+1})} \delta_{\lambda}(f)\).
\end{proof}

\subsection{Flatness and Cohen--Macaulayness with respect to length functions}

\begin{lemma} \label{prop:Tor-length}
    Let \((A, \mfrakm_A, k)\) be a noetherian local ring and let \(\Gamma\) be an \(A\)-algebra.
    Let \(\lambda\) be a length function on \(\Gamma\) defined on all \(\mfrakm_A^{\infty}\)-torsion \(\Gamma\)-modules.
    For any \(\Gamma\)-module \(M\), the following assertions hold:
    \begin{enumerate}
        \item For any finite length \(A\)-module \(L\) and any \(i \geq 0\), the inequality
        \begin{equation*}
            \lambda(\Tor_i^A(L, M)) \leq \length_A(L) \cdot \lambda(\Tor_i^A(k, M))
        \end{equation*}
        holds.
        \item Suppose that \(\lambda(\Tor_i^A(k, M)) = 0\) for any \(i > 0\). Then
        \begin{equation*}
            \lambda(\Tor_i^A(L, M)) = \begin{cases}
                \length_A(L) \cdot \lambda(M/\mfrakm_A M) & (i = 0), \\
                0 & (i > 0)
            \end{cases}
        \end{equation*}
        holds for any finite length \(A\)-module \(L\).
    \end{enumerate}
\end{lemma}

\begin{proof}
    (1): We can take a sequence of submodules \(0 = L_0 \subset L_1 \subset \cdots \subset L_n = L\) such that \(L_i/L_{i-1} \cong k\) for any \(i = 1, \dots, n\).
    Then the additivity of \(\lambda\) and the long exact sequence of \(\Tor\) give the desired inequality.

    (2): The assumption implies that \(\lambda(\Tor_i^A(L, M)) = 0\) for any \(i > 0\) by (1).
    By the exact sequence
    \begin{equation*}
        \Tor_1^A(k, M) \to L_{i-1} \otimes_A M \to L_i \otimes_A M \to k \otimes_A M \to 0,
    \end{equation*}
    we have \(\lambda(L_i \otimes_A M) = \lambda(L_{i-1} \otimes_A M) + \lambda(k \otimes_A M)\) for any \(i = 1, \dots, n\).
    So the equality \(\lambda(L \otimes_A M) = \length_A(L) \cdot \lambda(M/\mfrakm_A M)\) holds.
\end{proof}

\begin{definition} \label{def:basicsetup}
    A \emph{basic setup}\footnote{This name is inspired by the concept of a basic setup in almost mathematics (\cite{gabber2003Almost}).} \((A, \Gamma, \Gamma_{\infty}, \lambda)\) consists of a regular local ring \((A, \mfrakm_A, k)\), a noetherian local ring \((\Gamma, \mfrakm_{\Gamma})\) which is finite over \(A\), a \(\Gamma\)-algebra \(\Gamma_{\infty}\), and a length function \(\lambda\) on \(\Gamma_{\infty}\) defined on all \(\mfrakm_{\Gamma}^{\infty}\)-torsion \(\Gamma_{\infty}\)-modules.
\end{definition}

\begin{definition} \label{def:lambda-completely-faithfully-flat}
    Let \((A, \Gamma, \Gamma_{\infty}, \lambda)\) be a basic setup.
    A \(\Gamma_{\infty}\)-module \(M\) is \emph{\(\lambda\)-completely faithfully flat over \(A\) (with respect to \((A, \Gamma,  \Gamma_{\infty}, \lambda)\))} if the following conditions
    \begin{equation*}
        \lambda(\Tor_i^A(k, M)) = 0 \quad (i > 0), \quad \infty > \lambda(M/\mfrakm_A M) > 0
    \end{equation*}
    hold.

    A \(\Gamma_{\infty}\)-module \(M\) is \emph{\(\lambda\)-Cohen--Macaulay over \(\Gamma\) (with respect to \((A, \Gamma,  \Gamma_{\infty}, \lambda)\))} if the following conditions
    \begin{equation*}
        \lambda(H_i(\underline{x}; M)) = 0 \quad (i > 0), \quad \infty > \lambda(M/(\underline{x})M) > 0
    \end{equation*}
    hold for any system of parameters \(\underline{x}\) of \(\Gamma\).
\end{definition}

Roughly speaking, these conditions say that a \(\Gamma_{\infty}\)-module \(M\) is \(\mfrakm_A\)-completely faithfully flat over \(A\) ``up to \(\lambda\)-length'' and that \(M\) is big Cohen--Macaulay over \(\Gamma\) ``up to \(\lambda\)-length'', respectively.

\begin{proposition} \label{prop:nontrivial-CM}
    Let \((A, \Gamma, \Gamma_{\infty}, \lambda)\) be a basic setup and let \(M\) be a \(\Gamma_{\infty}\)-module.
    Assume that \(\lambda(\Tor_i^A(k, M)) = 0\) for any \(i > 0\) and \(\lambda(M/\mfrakm_A M) > 0\).
    For any system of parameters \(\underline{x} = (x_1, \dots, x_d)\) of \(\Gamma\), we have
    \begin{equation*}
        \lambda(H_i(\underline{x}; M)) = 0 \quad (i > 0), \quad \lambda(M/(\underline{x})M) \geq \lambda(M/\mfrakm_{\Gamma} M) > 0,
    \end{equation*}
    where \(H_i(\underline{x}; M)\) is the \(i\)-th homology of the Koszul complex \(\Kos(\underline{x}; M)\).

    In particular, if \(M\) is \(\lambda\)-completely faithfully flat over \(A\), then \(M\) is \(\lambda\)-Cohen--Macaulay over \(\Gamma\).
\end{proposition}

\begin{proof}
    Set \(e \defeq \dim(A)\) and \(d \defeq \dim(\Gamma)\).
    Since \(A \to \Gamma\) is finite local and \(\underline{x}\Gamma\) is \(\mfrakm_{\Gamma}\)-primary, we can choose positive powers \(\underline{a} = a_1, \dots, a_e\) of a regular system of parameters of \(A\) such that \(a_i \in (\underline{x})\Gamma\).

    Applying \Cref{prop:Tor-length} for the finite length \(A\)-module \(A/(\underline{a})\), we have
    \begin{equation*}
        \lambda(H_i(\underline{a}; M)) = \lambda(\Tor_i^A(A/(\underline{a}), M)) = \begin{cases}
            \length_A(A/(\underline{a})) \cdot \lambda(M/\mfrakm_A M) > 0 & (i = 0), \\
            0 & (i > 0).
        \end{cases}
    \end{equation*}
    Using the fiber sequence
    \begin{equation*}
        \Kos(\underline{a}; M) \xrightarrow{\times x_1} \Kos(\underline{a}; M) \to \Kos(\underline{a}, x_1; M)
    \end{equation*}
    in \(\mcalD(\Gamma_{\infty})\), we have \(\lambda(H_i(\underline{a}, x_1; M))\) is zero for \(i > 1\), and finite for \(i = 0, 1\) if \(\lambda(M/\mfrakm_A M)\) is finite.
    By induction, \(\lambda(H_i(\underline{a}, \underline{x}; M))\) is zero for \(i > d\), and finite for any \(0 \leq i \leq d\) if \(\lambda(M/\mfrakm_A M)\) is finite.

    Since each \(a_i\) belongs to the ideal generated by \(\underline{x}\), the action of \(a_i\) on \(\Kos(\underline{x}; M)\) is nullhomotopic.
    Hence \Cref{lem:Koszul-summand} shows that \(H_i(\underline{x}; M)\) is a direct summand of \(H_{i+e}(\underline{a}, \underline{x}; M)\) for any \(i \in \setZ\).
    Therefore, the above vanishing result and the inequality \(e \geq d\) show that \(\lambda(H_i(\underline{x}; M)) = 0\) for \(i > 0\).

    Applying \Cref{prop:Tor-length}(1) for the \(\Gamma\)-module \(M\) and the finite length \(\Gamma\)-module \(\Gamma/\mfrakm_A \Gamma\), we have
    \begin{equation*}
        \lambda(\Tor_0^{\Gamma}(\Gamma/\mfrakm_A \Gamma, M)) \leq \length_{\Gamma}(\Gamma/\mfrakm_A \Gamma) \cdot \lambda(M/\mfrakm_{\Gamma} M).
    \end{equation*}
    Since the first term is equal to \(\lambda(M/\mfrakm_A M)\), this is strictly positive and so is \(\lambda(M/\mfrakm_{\Gamma} M)\).
    Together with the surjection \(M/(\underline{x})M \twoheadrightarrow M/\mfrakm_{\Gamma} M\), we have \(\lambda(M/(\underline{x})M) \geq \lambda(M/\mfrakm_{\Gamma} M) > 0\). Since \(M/(\underline{x})M\) is isomorphic to \(H_0(\underline{a}, \underline{x}; M)\), its \(\lambda\)-length is finite if \(\lambda(M/\mfrakm_A M)\) is finite.
\end{proof}

\begin{lemma} \label{lem:Koszul-summand}
    Let \(A\) be a ring and let \(X\) be an object of \(\mcalD(A)\).
    Assume that a sequence of elements \(a_1, \dots, a_t\) in \(A\) acts nullhomotopically on \(X\).
    Then the canonical morphisms
    \begin{equation*}
        X \to \Kos(a_1, \dots, a_t; X) \quad \text{and} \quad \Kos(a_1, \dots, a_t; X)[-t] \to X
    \end{equation*}
    admit a retraction and a section, respectively, in \(\mcalD(A)\).
    In particular, \(H_i(X)\) is a direct summand of \(H_{i+t}(a_1, \dots, a_t; X)\) for any \(i \in \setZ\).
\end{lemma}

\begin{proof}
    The cofiber of \(X \xrightarrow{\times a_1} X\) in \(\mcalD(A)\) is \(X \oplus X[1]\).
    If the Koszul complex \(\Kos(a_1, \dots, a_{t-1}; X)\) is isomorphic to \(\bigoplus_{j=0}^{t-1} X[j]^{\oplus \binom{t-1}{j}}\) in \(\mcalD(A)\), then the cofiber of the multiplication by \(a_t\) on \(\Kos(a_1, \dots, a_{t-1}; X)\) is isomorphic to 
    \begin{equation*}
        \bigoplus_{j=0}^{t-1} \parenlr{X \oplus X[1]}[j]^{\oplus \binom{t-1}{j}} \cong X \oplus \parenlr{\bigoplus_{j=1}^{t-1} X[j]^{\oplus \binom{t-1}{j} + \binom{t-1}{j-1}}} \oplus X[t] \cong \bigoplus_{j=0}^{t} X[j]^{\oplus \binom{t}{j}}
    \end{equation*}
    in \(\mcalD(A)\).
    By induction on \(t\), we have \(\Kos(a_1, \dots, a_t; X) \cong \bigoplus_{j=0}^{t} X[j]^{\oplus \binom{t}{j}}\) in \(\mcalD(A)\) and the assertion follows by taking the \((i+t)\)-th homology.
\end{proof}

We next study the \(\lambda\)-lengths of \(\Tor\) modules over another regular local ring \(R\).
The following result allows us to work with finitely generated modules over a quotient of a suitable regular sequence of \(R\) instead of finite length modules.

\begin{corollary} \label{cor:nontrivial-Tor}
    Let \((A, \Gamma, \Gamma_{\infty}, \lambda)\) be a basic setup and let \(M\) be a \(\Gamma_{\infty}\)-module which is \(\lambda\)-completely faithfully flat over \(A\).
    Fix a finite morphism \(R \to \Gamma\) from a regular local ring \(R\) which admits a regular sequence \(\underline{x}\) whose image in \(\Gamma\) is a system of parameters.
    Then \(M\) satisfies 
    \begin{equation*}
        \lambda(\Tor_i^R(M, L)) = \lambda(\Tor_i^{R/(\underline{x})}(M/(\underline{x})M, L)) < \infty
    \end{equation*}
    for any \(i \geq 0\) and for any finitely generated \(R/(\underline{x})\)-module \(L\).
    Moreover, this vanishes for all \(i > \dim(R) - \dim(\Gamma)\).
\end{corollary}

\begin{proof}
    Since \(\underline{x}\) becomes a system of parameters of \(\Gamma\), \Cref{prop:nontrivial-CM} shows that \(\lambda(H_i(\underline{x}; M)) = 0\) for \(i > 0\) and \(\infty > \lambda(M/(\underline{x})M) > 0\).
    Since \(\underline{x}\) is a regular sequence of \(R\), the isomorphism
    \begin{equation*}
        \Kos(\underline{x}; M) \otimes^L_{R/(\underline{x})} L \cong M \otimes^L_R L
    \end{equation*}
    in \(\mcalD(\Gamma)\) holds.
    Hence we have
    \begin{equation*}
        \lambda(\Tor_i^R(M, L)) = \lambda(H_i(\Kos(\underline{x}; M) \otimes^L_{R/(\underline{x})} L)) = \lambda(\Tor_i^{R/(\underline{x})}(M/(\underline{x})M, L))
    \end{equation*}
    for all \(i \geq 0\) by, for example, a spectral sequence \(E^2_{i,j}=\Tor_i^{R/(\underline{x})}(H_j(\underline{x};M),L)\Longrightarrow\Tor_{i+j}^R(M,L)\).
    Taking a free resolution of \(L\) over \(R/(\underline{x})\) and using the finiteness of \(\lambda(M/(\underline{x})M)\), this value is finite for any \(i \geq 0\).

    Since \(L\) is an \(R/(\underline{x})\)-module, these elements \(x_i\) act nullhomotopically on \(M \otimes^L_R L\).
    Hence \Cref{lem:Koszul-summand} shows that \(H_i(M \otimes^L_R L)\) is a direct summand of \(H_{i+\dim(\Gamma)}(\underline{x}; M \otimes^L_R L)\) for any \(i \in \setZ\).
    Using \Cref{prop:nontrivial-CM} again, we have
    \begin{equation*}
        \lambda(\Tor_i^R(M, L)) \leq \lambda(H_{i+\dim(\Gamma)}(\underline{x}; M \otimes^L_R L)) = \lambda(\Tor_{i+\dim(\Gamma)}^R(M/\underline{x}M, L))
    \end{equation*}
    for all \(i \geq 0\).
    Since \(R\) is regular, we have \(\Tor_{i+\dim(\Gamma)}^R(M/\underline{x}M, L) = 0\) for \(i > \dim(R) - \dim(\Gamma)\).
\end{proof}

For later use in the proof of \Cref{theo:normalized-length-nontrivial}, we consider the following computation of \(\lambda(M/\mfrakm_A M)\).

\begin{lemma} \label{lem:nontrivial-rank}
    Let \((A, \Gamma, \Gamma_{\infty}, \lambda)\) be a basic setup and let \(M\) be a \(\Gamma_{\infty}\)-module.
    Assume that \(A\) is of residue characteristic \(p > 0\) and let \(\widehat{\Gamma_{\infty}}\) denote the \(p\)-adic completion of \(\Gamma_{\infty}\).
    Let
    \begin{equation} \label{eq:exact-sequence-nontrivial-rank}
        0 \to N \otimes_A \widehat{\Gamma_{\infty}} \to M \to Q \to 0
    \end{equation}
    be an exact sequence of \(\Gamma_{\infty}\)-modules such that \(N\) is a finitely generated \(A\)-module and \(Q\) is killed by an element of \(\mfrakm_A \setminus \{0\}\).
    Assume that \(\widehat{\Gamma_{\infty}}\) is flat over \(A\), that \(\lambda(\Tor_i^A(k, M)) = 0\) for any \(i > 0\), and that \(\lambda(L \otimes_A \Gamma_{\infty}) < \infty\) for any finite length \(A\)-module \(L\).

    Then there exists a system of parameters \(\underline{a}\) of \(A\) such that
    \begin{equation*}
        \lambda(M/\mfrakm_A M) = \frac{\rank_A(N) \cdot \lambda(\Gamma_{\infty}/(\underline{a})\Gamma_{\infty})}{\length_A(A/(\underline{a}))} < \infty.
    \end{equation*}
\end{lemma}

\begin{proof}
    The assumption on \(M\) implies that \(\lambda(\Tor_i^A(L, M))\) is zero for any \(i > 0\) and \(\lambda(L \otimes_A M)\) is equal to \(\length_A(L) \cdot \lambda(M/\mfrakm_A M)\) for any finite length \(A\)-module \(L\) by \Cref{prop:Tor-length}.

    Let \(b \in \mfrakm_A \setminus \{0\}\) be an element which kills \(Q\).
    Then there exists a system of parameters \(\underline{a} = \underline{u}, b = u_1, \dots, u_{d-1}, b\) of \(A\) for \(d \defeq \dim(A)\). This becomes a regular sequence of \(A\) since \(A\) is Cohen--Macaulay.
    Since \(A/(\underline{a})\) is a finite length \(A\)-module, we have
    \begin{equation} \label{eq:nontrivial-rank}
        \lambda(A/(\underline{a}) \otimes_A M) = \length_A(A/(\underline{a})) \cdot \lambda(M/\mfrakm_A M).
    \end{equation}

    Since \(\widehat{\Gamma_{\infty}}\) is flat over \(A\) and \(\lambda(L \otimes_A \widehat{\Gamma_{\infty}})\) is finite for any finite length \(A\)-module \(L\), we have
    \begin{equation*}
        \lambda(H_i(\underline{a}; N \otimes_A \widehat{\Gamma_{\infty}})) = \lambda(H_i(\underline{a}; N) \otimes_A \Gamma_{\infty}) < \infty
    \end{equation*}
    for any \(i \geq 0\) in which we use the fact that \(H_i(\underline{a}; N)\) is \(p^\infty\)-torsion to remove the \(p\)-adic completion.
    The long exact sequence of Koszul homology associated to \eqref{eq:exact-sequence-nontrivial-rank} shows that \(\lambda(H_i(\underline{a}; Q))\) and \(\lambda(H_i(\underline{a}; M))\) are finite for any \(i \geq 1\).

    Since \(b\) kills \(Q\), we have \(\Kos(\underline{a}; Q) \cong \Kos(\underline{u}; Q) \oplus \Kos(\underline{u}; Q)[1]\) in \(\mcalD(\Gamma_{\infty})\).
    Hence we have
    \begin{equation} \label{eq:nontrivial-rank-Koszul-Q}
        \lambda(H_i(\underline{a}; Q)) = \lambda(H_i(\underline{u}; Q)) + \lambda(H_{i-1}(\underline{u}; Q))
    \end{equation}
    for any \(i \geq 1\), which is finite and so is the \(\lambda\)-length of \(H_0(\underline{u}; Q) \cong H_0(\underline{a}; Q)\).
    Again using the long exact sequence as above, we conclude that \(\lambda(H_i(\underline{a}; Q))\) and \(\lambda(H_i(\underline{a}; M))\) are finite for any \(i \geq 0\).

    Therefore, we can take the equation of finite Euler sums
    \begin{equation*}
        \sum_{i=0}^d (-1)^i \lambda(H_i(\underline{a}; N \otimes_A \widehat{\Gamma_{\infty}})) + \sum_{i=0}^d (-1)^i \lambda(H_i(\underline{a}; Q)) = \sum_{i=0}^d (-1)^i \lambda(H_i(\underline{a}; M))
    \end{equation*}
    by taking the alternating sum of the long exact sequence of Koszul homology associated to \eqref{eq:exact-sequence-nontrivial-rank}.
    By \Cref{prop:Tor-length}(1), we know that \(\lambda(H_i(\underline{a}; M)) = \lambda(\Tor^A_i(A/(\underline{a}), M)) = 0\) for any \(i > 0\) since \(\underline{a}\) is a regular sequence of \(A\).
    Using \eqref{eq:nontrivial-rank-Koszul-Q}, the above equation is rewritten as
    \begin{equation} \label{eq:nontrivial-rank-Koszul-Euler}
        \lambda(A/(\underline{a}) \otimes_A M) = \lambda(H_0(\underline{a}; M)) = \sum_{i=0}^d (-1)^i \lambda(H_i(\underline{a}; N \otimes_A \widehat{\Gamma_{\infty}})).
    \end{equation}
    Taking a minimal finite free resolution \(F_{\bullet}\) of \(N\) over \(A\), we have
    \begin{equation*}
        H_i(\underline{a}; N \otimes_A \widehat{\Gamma_{\infty}}) \cong H_i(A/(\underline{a}) \otimes_A F_{\bullet} \otimes_A \Gamma_{\infty})
    \end{equation*}
    of \(\Gamma_{\infty}\)-modules.
    The right-hand side \(A/(\underline{a}) \otimes_A F_{\bullet} \otimes_A \Gamma_{\infty}\) is a bounded complex of \(\mfrakm_{\Gamma}^{\infty}\)-torsion \(\Gamma_{\infty}\)-modules.
    Since each term is isomorphic to \((\Gamma_{\infty}/(\underline{a})\Gamma_{\infty})^{\oplus \beta_i^{A}(N)}\) and \(\lambda(A/(\underline{a}) \otimes_A \Gamma_{\infty}) < \infty\), the \(\lambda\)-length of each term is finite.
    Hence \Cref{lem:complex-length} shows that the equality \eqref{eq:nontrivial-rank-Koszul-Euler} becomes
    \begin{equation} \label{eq:nontrivial-rank-Koszul-Euler-2}
        \lambda(A/(\underline{a}) \otimes_A M) = \sum_{i=0}^d (-1)^i \beta_i^{A}(N) \cdot \lambda(\Gamma_{\infty}/(\underline{a})\Gamma_{\infty}) = \rank_A(N) \cdot \lambda(\Gamma_{\infty}/(\underline{a})\Gamma_{\infty}),
    \end{equation}
    where \(\beta_i^{A}(N)\) is the \(i\)-th Betti number of \(N\) over \(A\) and the last equality follows from the fact that \(\sum_{i=0}^d (-1)^i \beta_i^{A}(N) = \rank_A(N)\).
    Combining \eqref{eq:nontrivial-rank} and \eqref{eq:nontrivial-rank-Koszul-Euler-2}, we have the desired equality.
\end{proof}

\section{Normalized length} \label{section:normalized-length}

This section is devoted to the construction of a normalized length function on a local tower of noetherian local rings. We then use perfectoid techniques to construct an algebra satisfying the conditions of \Cref{def:lambda-completely-faithfully-flat}.
Finally, we prove an approximation result for normalized lengths of \(\Tor\) modules.

\subsection{Existence of normalized length}

\begin{definition} \label{def:normalized-length}
    Let \(\Gamma = \Gamma_0 \to \Gamma_1 \to \cdots\) be a sequence of local homomorphisms of noetherian local rings such that \(\Gamma_n\) is finite free over \(\Gamma_{n-1}\) for any \(n \geq 1\) and the transition map induces an isomorphism on their residue fields. We call such a sequence a \emph{local tower over \(\Gamma\)} and denote it by \(\{\Gamma_n\}_{n \geq 0}\).
    We will write the colimit as \(\Gamma_{\infty} \defeq \colim_{n \geq 0} \Gamma_n\).

    A \emph{normalized length (with respect to \(\{\Gamma_n\}_{n \geq 0}\))} is a length function \(\lambda_{\Gamma}\) on the category of \(\mfrakm_{\Gamma}^{\infty}\)-torsion \(\Gamma_{\infty}\)-modules satisfying
    \begin{equation} \label{eq:normalized-length-condition}
        \lambda_{\Gamma}(M_n \otimes_{\Gamma_n} \Gamma_{\infty}) = \frac{\length_{\Gamma_n}(M_n)}{\rank_{\Gamma}(\Gamma_n)}
    \end{equation}
    for any finite length \(\Gamma_n\)-module \(M_n\) and any \(n \geq 0\).
\end{definition}

We extend the construction of normalized length in \cite{openai2026Positivity}*{Lemma 2.3} to arbitrary local towers.

\begin{theorem} \label{theo:normalized-length-existence}
    Let \(\{\Gamma_n\}_{n \geq 0}\) be a local tower over a noetherian local ring \((\Gamma, \mfrakm_{\Gamma}, k)\).
    Then there exists a unique normalized length \(\lambda_{\Gamma}\) with respect to \(\{\Gamma_n\}_{n \geq 0}\).

    Moreover, for any \(\mfrakm_{\Gamma}^{\infty}\)-torsion finitely generated \(\Gamma_{\infty}\)-module \(M\) with a surjection \(\Gamma_{\infty}^b \twoheadrightarrow M\) for some \(b > 0\), we have
    \begin{equation} \label{eq:normalized-length-limit}
        \lambda_{\Gamma}(M) = \lim_{n \to \infty} \frac{\length_{\Gamma_n}(M_n)}{\rank_{\Gamma}(\Gamma_n)} < \infty,
    \end{equation}
    where \(M_n \defeq \Image(\Gamma_n^b \hookrightarrow \Gamma_{\infty}^b \twoheadrightarrow M)\) for each \(n \geq 0\).
\end{theorem}

\begin{proof}
    Since we have a surjection \(\Gamma_{n+1} \otimes_{\Gamma_n} M_n \twoheadrightarrow M_{n+1}\) of \(\Gamma_{n+1}\)-modules, we have
    \begin{equation*}
        \frac{\length_{\Gamma_{n+1}}(M_{n+1})}{\rank_{\Gamma}(\Gamma_{n+1})} \leq \frac{\length_{\Gamma_{n+1}}(\Gamma_{n+1} \otimes_{\Gamma_n} M_n)}{\rank_{\Gamma}(\Gamma_{n+1})} = \length_{\Gamma_n}(M_n) \cdot \frac{\rank_{\Gamma_n}(\Gamma_{n+1})}{\rank_{\Gamma}(\Gamma_{n+1})} = \frac{\length_{\Gamma_n}(M_n)}{\rank_{\Gamma}(\Gamma_n)}
    \end{equation*}
    for any \(n \geq 0\). This shows the existence of the limit in \eqref{eq:normalized-length-limit} and its finiteness.

    For another surjection \(\Gamma_{\infty}^{b'} \twoheadrightarrow M\) for some \(b' > 0\), there exists \(n_0 > 0\) such that \(\Image(\Gamma_{n_0}^b \to M) = \Image(\Gamma_{n_0}^{b'} \to M)\).
    Hence we have \(M_n = \Image(\Gamma_n^b \to M) = \Image(\Gamma_n^{b'} \to M)\) for any \(n \geq n_0\).
    This shows that the limit in \eqref{eq:normalized-length-limit} is independent of the choice of \(b\) and the surjection \(\Gamma_{\infty}^b \twoheadrightarrow M\).

    Any injective morphism \(N \hookrightarrow M\) of \(\mfrakm_{\Gamma}^{\infty}\)-torsion finitely generated \(\Gamma_{\infty}\)-modules induces an injective morphism \(N_n \hookrightarrow M_n\) for any \(n \geq 0\) after choosing a finite generating set of \(M\) which contains a finite generating set of \(N\).
    Hence we have \(\lambda_{\Gamma}(N) \leq \lambda_{\Gamma}(M)\).

    For an arbitrary \(\mfrakm_{\Gamma}^{\infty}\)-torsion \(\Gamma_{\infty}\)-module \(M\), we define
    \begin{equation*}
        \lambda_{\Gamma}(M) \defeq \sup\set{\lambda_{\Gamma}(N)}{N \subseteq M,\ N \text{ finitely generated over } \Gamma_{\infty}}.
    \end{equation*}
    By the preceding observation, this agrees with the previous definition when \(M\) is finitely generated.

    Next, we show the additivity of the limit in \eqref{eq:normalized-length-limit} for a short exact sequence \(0 \to N \to M \to Q \to 0\) of \(\mfrakm_{\Gamma}^{\infty}\)-torsion \(\Gamma_{\infty}\)-modules such that \(M\) is finitely generated.
    For \(M_n \subseteq M\) defined as above, we set \(N_n \defeq N \cap M_n\) and \(Q_n \defeq \Image(M_n \to Q)\), which are finitely generated \(\Gamma_n\)-modules.
    For any \(m \geq n\), the equality \(\Gamma_m \cdot M_n = M_m\) and an isomorphism \(M_n/N_n \xrightarrow{\cong} Q_n\) imply that \(\Gamma_m \cdot N_n \subseteq N_m\) and
    \begin{equation*}
        \Gamma_m \otimes_{\Gamma_n} Q_n \xleftarrow{\cong} (\Gamma_m \otimes_{\Gamma_n} M_n)/(\Gamma_m \otimes_{\Gamma_n} N_n) \twoheadrightarrow M_m/\Gamma_m \cdot N_n.
    \end{equation*}
    These relations show that
    \begin{align*}
        \frac{\length_{\Gamma_m}(M_m)}{\rank_{\Gamma}(\Gamma_m)} - \frac{\length_{\Gamma_n}(Q_n)}{\rank_{\Gamma}(\Gamma_n)} & \leq \frac{\length_{\Gamma_m}(\Gamma_m \cdot N_n)}{\rank_{\Gamma}(\Gamma_m)} \\
        & \leq \frac{\length_{\Gamma_m}(N_m)}{\rank_{\Gamma}(\Gamma_m)} = \frac{\length_{\Gamma_m}(M_m)}{\rank_{\Gamma}(\Gamma_m)} - \frac{\length_{\Gamma_m}(Q_m)}{\rank_{\Gamma}(\Gamma_m)}. 
    \end{align*}
    Since the finitely generated \(\Gamma_{\infty}\)-module \(\Gamma_{\infty} \cdot N_n \subseteq N\) is the union of the finitely generated submodules \(\Gamma_m \cdot N_n\), taking the limit \(m \to \infty\) shows that
    \begin{equation*}
        \lambda_{\Gamma}(M) - \frac{\length_{\Gamma_n}(Q_n)}{\rank_{\Gamma}(\Gamma_n)} \leq \lambda_{\Gamma}(\Gamma_{\infty} \cdot N_n) \leq \lambda_{\Gamma}(M) - \lambda_{\Gamma}(Q).
    \end{equation*}
    Taking the limit \(n \to \infty\) shows that
    \begin{equation*}
        \lambda_{\Gamma}(M) - \lambda_{\Gamma}(Q) = \lim_{n \to \infty} \lambda_{\Gamma}(\Gamma_{\infty} \cdot N_n) = \lambda_{\Gamma}(N),
    \end{equation*}
    where the last equality follows from the cofinality of the sequence \(\{\Gamma_{\infty} \cdot N_n\}_{n \geq 0}\) in the set of finitely generated submodules of \(N\).

    Finally, we need to show that this satisfies the additivity for any short exact sequence \(0 \to N \to M \to Q \to 0\) of \(\mfrakm_{\Gamma}^{\infty}\)-torsion \(\Gamma_{\infty}\)-modules.
    For any finitely generated submodule \(M' \subseteq M\), the submodules \(N' \defeq N \cap M'\) and \(Q' \defeq \Image(M' \to Q)\) can be taken and the additivity proved above shows that
    \begin{equation*}
        \lambda_{\Gamma}(M') = \lambda_{\Gamma}(N') + \lambda_{\Gamma}(Q') \leq \lambda_{\Gamma}(N) + \lambda_{\Gamma}(Q)
    \end{equation*}
    which shows \(\lambda_{\Gamma}(M) \leq \lambda_{\Gamma}(N) + \lambda_{\Gamma}(Q)\).
    On the other hand, for any finitely generated submodules \(N' \subseteq N\) and \(Q' \subseteq Q\), we can take a finitely generated submodule \(M' \subseteq M\) such that \(N' \subseteq N \cap M'\) and \(Q' \subseteq \Image(M' \to Q)\).
    Hence we have
    \begin{equation*}
        \lambda_{\Gamma}(M) \geq \lambda_{\Gamma}(M') \geq \lambda_{\Gamma}(N') + \lambda_{\Gamma}(Q'),
    \end{equation*}
    which shows \(\lambda_{\Gamma}(M) \geq \lambda_{\Gamma}(N) + \lambda_{\Gamma}(Q)\) and the additivity follows.
    
    For any finite length \(\Gamma_j\)-module \(M_j\), we can find a surjection \(\Gamma_{\infty}^b \twoheadrightarrow M \defeq M_j \otimes_{\Gamma_j} \Gamma_{\infty}\) for some \(b > 0\) such that \(\Image(\Gamma_n^b \to M) = \Gamma_n \cdot M_j \subseteq M\) for any \(n \geq j\).
    Since \(\Gamma_n \to \Gamma_{\infty}\) is faithfully flat, we know \(\Gamma_n \otimes_{\Gamma_j} M_j \xrightarrow{\cong} \Gamma_n \cdot M_j\) for any \(n \geq j\).
    Using this surjection, we have
    \begin{equation*}
        \lambda_{\Gamma}(M) = \lim_{n \to \infty} \frac{\length_{\Gamma_n}(\Gamma_n \otimes_{\Gamma_j} M_j)}{\rank_{\Gamma}(\Gamma_n)} = \frac{\length_{\Gamma_j}(M_j)}{\rank_{\Gamma}(\Gamma_j)}.
    \end{equation*}
    This shows that \(\lambda_{\Gamma}\) satisfies \eqref{eq:normalized-length-condition} and consequently, it is a normalized length with respect to \(\{\Gamma_n\}_{n \geq 0}\).

    Finally, we show the uniqueness of the normalized length. Let \(\Gamma_{\infty, a} \defeq \Gamma_{\infty}/\mfrakm_{\Gamma}^a\Gamma_{\infty}\) and \(\Gamma_{n, a} \defeq \Gamma_n/\mfrakm_{\Gamma}^a\Gamma_n\) for any \(a > 0\) and \(n \geq 0\).
    Then we have \(\Gamma_{\infty, a} = \colim_{n \geq 0} \Gamma_{n, a}\).
    Let \(M\) be a finitely presented \(\Gamma_{\infty, a}\)-module with a finite presentation \(\Gamma_{\infty, a}^b \to \Gamma_{\infty, a}^c \to M \to 0\).
    Then there exists an exact sequence \(\Gamma_{n, a}^b \to \Gamma_{n, a}^c \to M_n \to 0\) for some \(n > 0\) such that \(M_n \otimes_{\Gamma_{n, a}} \Gamma_{\infty, a} \cong M\).
    Since \(\lambda_{\Gamma}\) is a normalized length, we have
    \begin{equation*}
        \lambda_{\Gamma}(M) = \frac{\length_{\Gamma_n}(M_n)}{\rank_{\Gamma}(\Gamma_n)} < \infty.
    \end{equation*}
    Together with the isomorphism \(\Gamma_n/\mfrakm_{\Gamma}^a\Gamma_n \otimes_{\Gamma_n} \Gamma_{\infty} \cong \Gamma_{\infty, a}\), we see that \(\lambda_{\Gamma}\) is uniquely determined on finitely presented \(\Gamma_{\infty, a}\)-modules and \(\lambda_{\Gamma}(\Gamma_{\infty, a})\) is finite for all \(a > 0\).
    This shows that \(\lambda_{\Gamma}\) is uniquely determined on \(\mfrakm_{\Gamma}^{\infty}\)-torsion \(\Gamma_{\infty}\)-modules by \Cref{lem:properties-length-function}(2).
\end{proof}

\begin{corollary} \label{lem:normalized-length-base-change}
    Let \(\{A_n\}_{n \geq 0}\) be a local tower over a noetherian local ring \(A\) and let \(\Gamma\) be a noetherian local ring which is finite over \(A\) and has the same residue field as \(A\).
    Then \(\{\Gamma_n \defeq A_n \otimes_A \Gamma\}_{n \geq 0}\) is a local tower over \(\Gamma\) and the normalized length \(\lambda_{\Gamma}\) with respect to \(\{\Gamma_n\}_{n \geq 0}\) satisfies \(\lambda_{\Gamma}(M) = \lambda_{A}(M)\) for any \(\mfrakm_{\Gamma}^{\infty}\)-torsion \(\Gamma_{\infty}\)-module \(M\).
    In particular, \(\lambda_{\Gamma}\) is invariant under extension of scalars along automorphisms of \(\Gamma\) over \(A\), and, if \(A\) is regular, then the data \((A, \Gamma, \Gamma_{\infty}, \lambda_{\Gamma})\) forms a basic setup.
\end{corollary}

\begin{proof}
    Since \(\Gamma_{\infty}\) is finite over \(A_{\infty}\), the upper continuity (\Cref{def:length-function}(4)) holds when we restrict \(\lambda_A\) to the category of \(\mfrakm_{\Gamma}^{\infty}\)-torsion \(\Gamma_{\infty}\)-modules.
    By the uniqueness of the normalized length (\Cref{theo:normalized-length-existence}), it suffices to show that \(\lambda_A\) satisfies
    \begin{equation*}
        \lambda_A(M_n \otimes_{\Gamma_n} \Gamma_{\infty}) = \frac{\length_{\Gamma_n}(M_n)}{\rank_{\Gamma}(\Gamma_n)}
    \end{equation*}
    for any finite length \(\Gamma_n\)-module \(M_n\) and any \(n \geq 0\).
    Since \(\Gamma_n = A_n \otimes_A \Gamma\), we have \(\rank_{\Gamma}(\Gamma_n) = \rank_A(A_n)\) and
    \begin{equation*}
        M_n \otimes_{\Gamma_n} \Gamma_{\infty} \cong M_n \otimes_{\Gamma \otimes_A A_n} (\Gamma \otimes_A A_{\infty}) \cong M_n \otimes_{A_n} A_{\infty}
    \end{equation*}
    as \(A_{\infty}\)-modules.
    The equality \(\length_{\Gamma_n}(M_n) = \length_{A_n}(M_n)\) follows from the fact that \(A_n \to \Gamma_n\) is finite and the residue fields are isomorphic.
    So the normalized length \(\lambda_A\) satisfies the desired equality.

    The last assertion follows from the fact that \(\lambda_{\Gamma}\) is defined on the category of \(\mfrakm_{\Gamma}^{\infty}\)-torsion \(\Gamma_{\infty}\)-modules and extension of scalars of \(\Gamma_{\infty}\)-modules along an \(A\)-automorphism of \(\Gamma\) preserves the underlying \(A_{\infty}\)-module structure.
\end{proof}

\subsection{Normalized length over a regular local ring}

Using perfectoid techniques, we can show that there exists a perfectoid algebra which is completely faithfully flat with respect to a normalized length (\Cref{theo:normalized-length-nontrivial}). This is the only part where we use perfectoid input.

\begin{construction} \label{const:perfectoid-tower-regular}
    Let \((A, \mfrakm_A, k)\) be a complete unramified regular local ring with perfect residue field \(k\) of characteristic \(p > 0\).
    Let \(\underline{x} = (x_1, \ldots, x_d)\) be a regular system of parameters of \(A\).
    If \(A\) is \(p\)-torsion-free, then we set \(x_1 = p\).

    Define \(A_n \defeq A[x_1^{1/p^n}, \ldots, x_d^{1/p^n}]\) for any \(n \geq 0\), where, for each \(1 \leq i \leq d\), \(\{x_i^{1/p^n}\}_{n \geq 0}\) is a compatible system of \(p\)-th roots of \(x_i\) in a fixed algebraic closure of the fraction field of \(A\).
    Then \(A_n\) is a complete regular local ring with the same residue field as \(A\) and \(\rank_A(A_n) = p^{nd}\).
    Then \(\{A_n\}_{n \geq 0}\) is a local tower over \(A\) and the \(p\)-adic completion \(\widehat{A_{\infty}}\) of \(A_{\infty}\) is a perfectoid ring.
    By \Cref{theo:normalized-length-existence}, there exists a unique normalized length \(\lambda_A\) with respect to \(\{A_n\}_{n \geq 0}\).

    For any noetherian local finite \(A\)-algebra \(\Gamma\) with the same residue field as \(A\), we can define a basic setup \((A, \Gamma, \Gamma_{\infty}, \lambda_{\Gamma})\).
    Any automorphism of \(\Gamma\) over \(A\) induces an automorphism of \(\Gamma_{\infty}\) over \(A_{\infty}\) and \(\lambda_{\Gamma}\) is invariant under the base change along such automorphisms by \Cref{lem:normalized-length-base-change}.
\end{construction}

\begin{lemma} \label{lem:normalized-length-perfectoid}
    Let \(\{A_n\}_{n \geq 0}\) be the local tower over an unramified complete regular local ring \(A\) as in \Cref{const:perfectoid-tower-regular}.
    Let \(P\) be a perfectoid ring which admits a surjection \(\widehat{A_{\infty}} \twoheadrightarrow P\) such that \(gP = 0\) for some \(g \in \mfrakm_A \setminus \{0\}\).
    Then \(\lambda_A(P/\mfrakm_A P) = 0\).
\end{lemma}

\begin{proof}
    Fix an integer \(n > 0\).
    Since \(g \in \mfrakm_A \setminus \{0\}\), there exists \(a \geq 0\) and \(h \in A \setminus pA\) such that \(g = p^a h\) in \(A\).
    Put \(\pi_n \defeq p^{1/p^n}\) in \(A_n\) for each \(n \geq 0\). Here we set \(p^{1/p^n} = 0\) if \(p = 0\) in \(A\).
    Since \(A_n/\pi_nA_n \xrightarrow{x \mapsto x^{p^n}} A/pA\) is an isomorphism, there exists an element \(b \in A_n\) such that \(b^{p^n} - h \in pA_n\).

    For any \(\pi_m = p^{1/p^m}\), we have \((\pi_m h)^{p^N} = p^{p^{N-m}} \cdot h^{p^N} \in gP = 0\) for \(N \geq m + a\).
    Since \(P\) is reduced, we have \(\pi_m h = 0\) in \(P\).
    Thus \((\pi_m b)^{p^n} = \pi_m^{p^n}(b^{p^n} - h) \in pP\) holds by the choice of \(b\).
    Since \(P\) is perfectoid and it admits a system of \(p\)-power roots \(\{p^{1/p^n}\}_{n \geq 0}\) of \(p\), the isomorphism \(P/\pi_nP \xrightarrow{x \mapsto x^{p^n}} P/pP\) shows that \(\pi_m b \in \pi_nP\).

    Set an \(\mfrakm_A^{\infty}\)-torsion \(A_{\infty}\)-module \(Q \defeq P/(\pi_n, \mfrakm_A)P\).
    The above argument shows that
    \begin{equation} \label{eq:normalized-length-perfectoid-1}
        (\pi_m, \mfrakm_A)A_{\infty} \cdot bQ = 0 \quad (m \geq 0)
    \end{equation}
    and this gives a surjection \(A_{\infty}/(\pi_m, \mfrakm_A)A_{\infty} \twoheadrightarrow bQ\) by \(1 \mapsto b\) for any \(m \geq 0\).
    If \(A\) is of mixed characteristic \((0, p)\), then we have
    \begin{align*}
        & \lambda_A(bQ) \leq  \lambda_A(A_{\infty}/(\pi_m, \mfrakm_A)A_{\infty}) = \lambda_A(A_m/(\pi_m, \mfrakm_A)A_m \otimes_{A_m} A_{\infty}) \\
        & = \frac{\length_{A_m}(A_m/(\pi_m, \mfrakm_A)A_m)}{\rank_A(A_m)} = p^{-md} \cdot \length_{A/pA}(A/(p, x_1^{p^m}, \dots, x_d^{p^m})A) = p^{-m}
    \end{align*}
    holds and it converges to \(0\) as \(m \to \infty\).

    If \(A\) is of characteristic \(p\), then we can take \(g\) as \(h\) and hence \(bP = 0\) because of \(b^{p^n} = g = 0\) in \(P\). Therefore, we have \(\lambda_A(bQ) = 0\) in this case as well.

    Using \(\lambda_A(bQ) = 0\), a surjection \(\widehat{A_{\infty}} \twoheadrightarrow P\), the vanishing \eqref{eq:normalized-length-perfectoid-1}, and \(b^{p^n} - h \in pA_n\), we have
    \begin{align*}
        \lambda_A(Q) & = \lambda_A(Q/bQ) \leq \lambda_A(A_{\infty}/(\pi_n, \mfrakm_A, b)A_{\infty}) \\
        & = \frac{\length_{A_n}(A_n/(\pi_n, \mfrakm_A, b)A_n)}{\rank_A(A_n)} = p^{-nd} \cdot \length_A(A/(p, x_1^{p^n}, \dots, x_d^{p^n}, h)A) \\
        & \leq p^{-nd} \cdot \length_A(A/(p, \mfrakm_A^{d(p^n-1) + 1}, h)A).
    \end{align*}
    If \(h \in (A/pA)^{\times}\), then this length is \(0\).
    If not, the Hilbert--Samuel multiplicity shows the last term is \(\bigO(p^{-nd} \cdot (d(p^n-1)+1)^{\dim(A/(p, h))}) = \bigO(p^{n(\dim(A/(p, h))-d)})\).

    Assume that \(A\) is of characteristic \(p\). Then \(P/\mfrakm_A P = Q\) and \(\dim(A/(p, h)) = d-1\) for \(h = g\).
    So the above argument shows that \(\lambda_A(P/\mfrakm_A P) = \bigO(p^{-n})\) for all \(n > 0\) and hence \(\lambda_A(P/\mfrakm_A P) = 0\).

    Assume that \(A\) is of mixed characteristic. If \(h \in (A/pA)^{\times}\), then \(\lambda_A(Q) = 0\) as above.
    If \(h \notin (A/pA)^{\times}\), then \(d > 1\) and thus \(\dim(A/(p, h)) = d-2\).
    Consider the \(\pi_n\)-adic filtration of \(\overline{P} \defeq P/\mfrakm_A P\).
    This is a finite filtration since \(\pi_n^{p^n} \overline{P} = p \overline{P} = 0\) and each graded piece \(\pi_n^k \overline{P}/\pi_{n}^{k+1} \overline{P}\) is a homomorphic image of \(\overline{P}/\pi_n \overline{P} = Q\).
    Therefore, we have    
    \begin{equation*}
        \lambda_A(\overline{P}) \leq p^n \cdot \lambda_A(Q) = \bigO(p^n \cdot p^{-2n}) = \bigO(p^{-n})
    \end{equation*}
    for all \(n > 0\) and hence \(\lambda_A(P/\mfrakm_A P) = 0\).
\end{proof}

\begin{corollary} \label{lem:normalized-length-perfectoid-vanishing}
    Keep the setting in \Cref{lem:normalized-length-perfectoid}.
    Set \(J \defeq \Ker(\widehat{A_{\infty}} \twoheadrightarrow P)\).
    Then any \(\mfrakm_A^{\infty}\)-torsion \(\widehat{A_{\infty}}\)-module annihilated by \(J\) has \(\lambda_A\)-length zero.
\end{corollary}

\begin{proof}
    Let \(M\) be an \(\mfrakm_A^a\)-torsion \(\widehat{A_{\infty}}\)-module for some \(a > 0\) such that \(JM = 0\).
    Put \(M_n \defeq \mfrakm_A^nM/\mfrakm_A^{n+1}M\) for \(0 \leq n \leq a-1\), which is an \(A_{\infty}/(J, \mfrakm_A)A_{\infty}\)-module.
    Since \(J = \Ker(\widehat{A_{\infty}} \twoheadrightarrow P)\), we have \(\widehat{A_{\infty}}/(J, \mfrakm_A)\widehat{A_{\infty}} \cong P/\mfrakm_A P\).
    By \Cref{lem:normalized-length-perfectoid}, \(\lambda_A(P/\mfrakm_A P) = 0\) holds.
    Applying \Cref{lem:properties-length-function}(3) for \(M_n\) and the ideal \(J\) of \(A_{\infty}/\mfrakm_A A_{\infty}\), we have \(\lambda_A(M_n) = 0\) for all \(0 \leq n \leq a-1\).
    Since \(M\) has a finite filtration whose graded pieces are \(M_n\), we have \(\lambda_A(M) = 0\).
\end{proof}

The following theorem provides the normalized-length input of \cite{openai2026Positivity}*{Theorem~2.5} in the form needed in this paper.
For arbitrary systems of parameters of \(\Gamma\), the required vanishing and positivity of the normalized length of Koszul homology follow from \Cref{prop:nontrivial-CM}.

\begin{theorem} \label{theo:normalized-length-nontrivial}
    Let \((A, \Gamma, \Gamma_{\infty}, \lambda_{\Gamma})\) be the basic setup induced from \(A\) and \(\Gamma\) in \Cref{const:perfectoid-tower-regular}.
    Suppose that \(\Gamma\) is an integral domain extension of \(A\) and that \(A[1/g] \to \Gamma[1/g]\) is \'etale for some \(g \in \mfrakm_A \setminus \{0\}\).
    Then there exists a perfectoid \(\Gamma_{\infty}\)-algebra \(C\) such that \(C\) is \(\lambda_{\Gamma}\)-completely faithfully flat over \(A\) and \(\lambda_{\Gamma}(C/\mfrakm_A C) = \rank_A(\Gamma)\).
    Moreover, every \(A\)-endomorphism of \(\Gamma\) extends to an \(A_{\infty}\)-endomorphism of \(C\).
\end{theorem}

\begin{proof}
    The base change \(\Gamma \otimes_A \widehat{A_{\infty}}\) is a finitely presented finite \(\widehat{A_{\infty}}\)-algebra such that \((\Gamma \otimes_A \widehat{A_{\infty}})[1/g]\) is finite \'etale over \(\widehat{A_{\infty}}[1/g]\).
    By \cite{bhatt2022Prismsa}*{Theorem 10.9}, the perfectoidization \(C \defeq (\Gamma \otimes_A \widehat{A_{\infty}})_{\perfd}\) is a perfectoid \((\Gamma \otimes_A \widehat{A_{\infty}})\)-algebra, which is compatible with endomorphisms of \(\Gamma\) over \(A\).
    Since \(C\) is \(p\)-adically complete, it is over \(\Gamma \widehat{\otimes}_A \widehat{A_{\infty}} \cong \widehat{\Gamma_{\infty}}\).

    Also, since \(\widehat{A_{\infty}}/g\widehat{A_{\infty}}\) is a semiperfectoid ring, its perfectoidization \((\widehat{A_{\infty}}/g\widehat{A_{\infty}})_{\perfd}\) is a perfectoid ring and a quotient of \(\widehat{A_{\infty}}\) whose kernel is written as \((g\widehat{A_{\infty}})_{\perfd}\) (\cite{bhatt2022Prismsa}*{Theorem 7.4}).

    \begin{claim} \label{claim:shortexact-existence}
        There exists an integer \(N \geq 1\) and an exact sequence
        \begin{equation*}
            0 \to \Gamma \otimes_A \widehat{A_{\infty}} \to C \to Q \to 0
        \end{equation*}
        of \(\widehat{A_{\infty}}\)-modules such that \(g^N Q = 0\) and \((g\widehat{A_{\infty}})_{\perfd} \cdot \Tor_i^A(k, C) = 0\) for all \(i > 0\).
    \end{claim}

    \begin{claimproof}
        By \cite{cai2025Perfectoida}*{Proposition 2.23 and Proposition 2.25}, the morphism \(\widehat{A_{\infty}} \to C\) is \(p\)-completely \((g\widehat{A_{\infty}})_{\perfd}\)-almost flat and \(\Gamma \otimes_A \widehat{A_{\infty}} \to C\) is a \(g\)-isogeny.
        These conditions imply that \(\Tor_i^{\widehat{A_{\infty}}}(M, C)\) is annihilated by \((g\widehat{A_{\infty}})_{\perfd}\) for all \(i > 0\) and for any \(p\)-torsion \(\widehat{A_{\infty}}\)-module \(M\) and that the cofiber of \(\Gamma \otimes_A \widehat{A_{\infty}} \to C\) is annihilated by \(g^N\) for some \(N > 0\).
        Since \(A \to \widehat{A_{\infty}}\) is flat, we have
        \begin{equation*}
            (g\widehat{A_{\infty}})_{\perfd} \cdot \Tor_i^A(k, C) \cong (g\widehat{A_{\infty}})_{\perfd} \cdot \Tor_i^{\widehat{A_{\infty}}}(k \otimes_A \widehat{A_{\infty}}, C) = 0.
        \end{equation*}
        Using the long exact sequence induced from the cofiber of \(\Gamma \otimes_A \widehat{A_{\infty}} \to C\) and the \(g\)-torsion-freeness of \(\Gamma\), we have an exact sequence
        \begin{equation*}
            0 \to \Gamma \otimes_A \widehat{A_{\infty}} \to C \to Q \to 0
        \end{equation*}
        of \(\widehat{A_{\infty}}\)-modules such that \(g^N Q = 0\) for some \(N > 0\).
    \end{claimproof}

    The surjection \(\widehat{A_{\infty}} \twoheadrightarrow (\widehat{A_{\infty}}/g\widehat{A_{\infty}})_{\perfd}\) and the element \(g\) satisfy the assumptions in \Cref{lem:normalized-length-perfectoid-vanishing}.
    Hence we have \(\lambda_A(\Tor_i^A(k, C)) = 0\) for all \(i > 0\) by \Cref{claim:shortexact-existence} above.

    We now show that \(\lambda_A(C/\mfrakm_A C) = \rank_A(\Gamma)\).
    For any finite length \(A\)-module \(L\), the normalized length \(\lambda_A\) satisfies \(\lambda_A(L \otimes_A A_{\infty}) = \length_A(L)\) by \eqref{eq:normalized-length-condition}.
    Therefore, we can apply \Cref{lem:nontrivial-rank} for the basic setup \((A, A, A_{\infty}, \lambda_A)\) and the exact sequence in \Cref{claim:shortexact-existence} to obtain
    \begin{equation*}
        \lambda_A(C/\mfrakm_A C) = \frac{\rank_A(\Gamma) \cdot \lambda_A(A/(\underline{a}) \otimes_A A_{\infty})}{\length_A(A/(\underline{a}))} = \rank_A(\Gamma)
    \end{equation*}
    for a system of parameters \(\underline{a}\) of \(A\), where the last equality follows from \eqref{eq:normalized-length-condition}.

    By \Cref{lem:normalized-length-base-change}, we have \(\lambda_{\Gamma}(\Tor_i^A(k, C)) = 0\) for \(i > 0\) and \(\lambda_{\Gamma}(C/\mfrakm_A C) = \lambda_A(C/\mfrakm_A C) = \rank_A(\Gamma) > 0\) and hence \(C\) is \(\lambda_{\Gamma}\)-completely faithfully flat over \(A\).
\end{proof}

Consequently, any unramified generically Galois setup admits the following properties.

\begin{corollary} \label{cor:setup-basic-setup}
    Any unramified generically Galois setup \((A, \Gamma, \underline{x})\) (\Cref{def:setup}) satisfies the following properties:
    \begin{enumerate}
        \item There exists a local tower \(\{\Gamma_n\}_{n \geq 0}\) over \(\Gamma\) which carries a normalized length \(\lambda_{\Gamma}\) and the data \((A, \Gamma, \Gamma_{\infty}, \lambda_{\Gamma})\) forms a basic setup.
        \item There exists a perfectoid \(\Gamma_{\infty}\)-algebra \(C\) such that \(C\) is \(\lambda_{\Gamma}\)-completely faithfully flat over \(A\) and \(\lambda_{\Gamma}(C/\mfrakm_A C) = \rank_A(\Gamma)\).
        \item The action of \(G\) on \(\Gamma\) extends compatibly to the tower \(\{\Gamma_n\}_{n \geq 0}\) and to \(C\), and \(\lambda_{\Gamma}\) is invariant under the base change along the induced action on \(\Gamma_{\infty}\) over \(A_{\infty}\).
    \end{enumerate}
\end{corollary}

\begin{proof}
    This follows from \Cref{lem:normalized-length-base-change} and \Cref{theo:normalized-length-nontrivial}.
\end{proof}

\subsection{Approximation of normalized length}

Apart from the above arguments, we can also show that the normalized length of \(\Tor\) can be approximated by the usual length of \(\Tor\) in the following sense.

\begin{proposition} \label{prop:normalized-length-approximation}
    Let \(\{\Gamma_n\}_{n \geq 0}\) be a local tower with normalized length \(\lambda_{\Gamma}\) with a basic setup \((A, \Gamma, \Gamma_{\infty}, \lambda_{\Gamma})\).
    Let \(R \to \Gamma\) be another finite morphism from a regular local ring \((R, \mfrakm_R, k)\) with the same residue field as \(\Gamma\).
    Fix a \(\Gamma_{\infty}\)-module \(M\) which is \(\lambda_{\Gamma}\)-completely faithfully flat over \(A\).
    Assume that \(R\) admits a regular sequence \(\underline{x}\) whose image in \(\Gamma\) is its system of parameters.

    Then there exists a sequence of finite \(R/(\underline{x})\)-modules \(\{M_n\}_{n \geq 0}\) and a sequence of positive integers \(\{s_n\}_{n \geq 0}\) such that \(\mfrakm_R^a M_n = 0\) for some \(a > 0\) and
    \begin{equation} \label{eq:approximation}
        \lim_{n \to \infty} \frac{\length_{R/(\underline{x})}(\Tor_i^{R/(\underline{x})}(M_n, N))}{s_n} = \lambda_{\Gamma}(\Tor_i^{R/(\underline{x})}(M/(\underline{x})M, N)) = \lambda_{\Gamma}(\Tor_i^{R}(M, N)) < \infty
    \end{equation}
    holds for any finite \(R/(\underline{x})\)-module \(N\) and any \(i \geq 0\).
\end{proposition}

\begin{proof}
    The last equality and the finiteness in \eqref{eq:approximation} follow from \Cref{cor:nontrivial-Tor}.

    For \(n = 0\), we set \(M_0 = 0\) and \(s_0 = 1\).
    Set \(\overline{\Gamma}_n \defeq \Gamma_n/(\underline{x})\Gamma_n\) and \(\overline{\Gamma}_{\infty} \defeq \Gamma_{\infty}/(\underline{x})\Gamma_{\infty}\) for \(n > 0\).
    Each \(\overline{\Gamma}_n\) is finite over \(R/(\underline{x})R\), the residue fields of \(\overline{\Gamma}_n\) are isomorphic to \(k\), and \(\overline{\Gamma}_{\infty} = \colim_{n > 0} \overline{\Gamma}_n\).
    Since \(\underline{x}\) is a system of parameters of \(\Gamma\), there exists a positive integer \(a\) such that \(\mfrakm_R^a \overline{\Gamma}_n = 0\) for any \(n > 0\).

    By \eqref{eq:normalized-length-condition}, we have
    \begin{equation*}
        \lambda_{\Gamma}(\overline{\Gamma}_{\infty}) = \lambda_{\Gamma}(\Gamma/(\underline{x})\Gamma \otimes_{\Gamma} \Gamma_{\infty}) = \length_{\Gamma}(\Gamma/(\underline{x})\Gamma) < \infty.
    \end{equation*}
    By \Cref{prop:nontrivial-CM}, \(\lambda_{\Gamma}(M/(\underline{x})M)\) is finite and strictly positive.
    Applying \Cref{lem:Approximation-length} for the \(\overline{\Gamma}_{\infty}\)-module \(M/(\underline{x})M\), there exists a sequence of morphisms \(f_n \colon P_n \to M/(\underline{x})M\) of \(\overline{\Gamma}_{\infty}\)-modules with finite \(\lambda_{\Gamma}\)-length such that \(\delta_{\lambda_{\Gamma}}(f_n) < 1/n\) and \(P_n\) is finitely presented over \(\overline{\Gamma}_{\infty}\).

    Fix a finite \(R/(\underline{x})\)-module \(N\).
    Since \(\lambda_{\Gamma}(P_n)\) and \(\lambda_{\Gamma}(M/(\underline{x})M)\) are finite, the morphism
    \begin{equation*}
        \Tor_i^{R/(\underline{x})}(f_n, N) \colon \Tor_i^{R/(\underline{x})}(P_n, N) \to \Tor_i^{R/(\underline{x})}(M/(\underline{x})M, N)
    \end{equation*}
    induced from \(f_n\) is a morphism of \(\Gamma_{\infty}\)-modules with finite \(\lambda_{\Gamma}\)-length: The finiteness follows from taking a free resolution of \(N\) over \(R/(\underline{x})\) and using \Cref{lem:complex-length}.
    Moreover, using the minimal free resolution of \(N\) over \(R/(\underline{x})\), we can use \Cref{lem:Tensor-length} to show that
    \begin{equation*}
        \abslr{\lambda_{\Gamma}(\Tor_i^{R/(\underline{x})}(P_n, N)) - \lambda_{\Gamma}(\Tor_i^{R/(\underline{x})}(M/(\underline{x})M, N))} \leq \delta_{\lambda_{\Gamma}}(\Tor_i^{R/(\underline{x})}(f_n, N)) \leq \frac{1}{n} \cdot \sum_{j=i-1}^{i+1} \beta_j^{R/(\underline{x})}(N)
    \end{equation*}
    for any \(i \geq 0\) and for any \(n \geq 1\), where \(\beta_j^{R/(\underline{x})}(N)\) is the \(j\)-th Betti number of \(N\) over \(R/(\underline{x})\).
    This shows
    \begin{equation} \label{eq:limit-Tor-approximation}
        \lim_{n \to \infty} \lambda_{\Gamma}(\Tor_i^{R/(\underline{x})}(P_n, N)) = \lambda_{\Gamma}(\Tor_i^{R/(\underline{x})}(M/(\underline{x})M, N)) = \lambda_{\Gamma}(\Tor_i^{R}(M, N)),
    \end{equation}
    where the last equality follows from \Cref{cor:nontrivial-Tor}.
    
    Taking a finite presentation
    \begin{equation*}
        \overline{\Gamma}_{\infty}^{\oplus u_n} \xrightarrow{\Phi_n} \overline{\Gamma}_{\infty}^{\oplus v_n} \to P_n \to 0 
    \end{equation*}
    of \(P_n\) over \(\overline{\Gamma}_{\infty}\), we can find a sufficiently large \(j_n \geq 1\) and an exact sequence
    \begin{equation*}
        \overline{\Gamma}_{j_n}^{\oplus u_n} \xrightarrow{\Phi_{n, j_n}} \overline{\Gamma}_{j_n}^{\oplus v_n} \to M_n \to 0
    \end{equation*}
    of \(\overline{\Gamma}_{j_n}\)-modules with an isomorphism
    \begin{equation} \label{eq:isomorphism-Pn-Mn}
        P_n \cong M_n \otimes_{\overline{\Gamma}_{j_n}} \overline{\Gamma}_{\infty} \cong M_n \otimes_{\Gamma_{j_n}} \Gamma_{\infty}
    \end{equation}
    of \(\Gamma_{\infty}\)-modules. Since \(\overline{\Gamma}_{j_n}\) is finite over \(R/(\underline{x})\), \(M_n\) is a finite \(R/(\underline{x})\)-module.

    Using the isomorphism \eqref{eq:isomorphism-Pn-Mn} and the flatness of \(\Gamma_{j_n} \hookrightarrow \Gamma_{\infty}\), the equality \eqref{eq:limit-Tor-approximation} shows that
    \begin{equation} \label{eq:normalized-length-condition-limit}
        \lim_{n \to \infty} \lambda_{\Gamma}\parenlr{\Tor_i^{R/(\underline{x})}(M_n, N) \otimes_{\Gamma_{j_n}} \Gamma_{\infty}} = \lambda_{\Gamma}\parenlr{\Tor_i^{R}(M, N)}.
    \end{equation}

    Set \(s_n \defeq \rank_{\Gamma}(\Gamma_{j_n})\).
    Since \(M_n\) is \(\mfrakm_{\Gamma}^{\infty}\)-torsion, \(\Tor_i^{R/(\underline{x})}(M_n, N)\) has finite length over \(\Gamma_{j_n}\).
    Hence the equality \eqref{eq:normalized-length-condition} shows that
    \begin{equation*}
        \lambda_{\Gamma}\parenlr{\Tor_i^{R/(\underline{x})}(M_n, N) \otimes_{\Gamma_{j_n}} \Gamma_{\infty}} = \frac{\length_{\Gamma_{j_n}}(\Tor_i^{R/(\underline{x})}(M_n, N))}{s_n} = \frac{\length_{R/(\underline{x})}(\Tor_i^{R/(\underline{x})}(M_n, N))}{s_n},
    \end{equation*}
    where the last equality follows from the fact that the morphism \(R \to \Gamma_{j_n}\) is finite and has the same residue field.
    Combining this equality and \eqref{eq:normalized-length-condition-limit}, we obtain the desired equality \eqref{eq:approximation}.
\end{proof}

\begin{corollary} \label{cor:normalized-length-approximation-asymptotic}
    Keep the notation and assumptions in \Cref{prop:normalized-length-approximation}.
    Then we have
    \begin{enumerate}
        \item \(\lim_{n \to \infty} (\length_{R/(\underline{x})}(M_n)/s_n) = \lambda_{\Gamma}(M/(\underline{x})M) < \infty\),
        \item \(\lim_{n \to \infty} (\beta_i^{R/(\underline{x})}(M_n)/s_n) = \lambda_{\Gamma}(\Tor_i^R(M, k)) < \infty\) for all \(i \geq 0\), and
        \item moreover, \(\beta_i^{R/(\underline{x})}(M_n) = \smallo(s_n)\) for all \(i > \dim(R) - \dim(\Gamma)\).
    \end{enumerate}
    In particular, \(\length_{R/(\underline{x})}(M_n) = \bigO(s_n)\) and \(\beta_i^{R/(\underline{x})}(M_n) = \bigO(s_n)\) for all \(i \geq 0\).
\end{corollary}

\begin{proof}
    The first (resp., second) assertion follows from \eqref{eq:approximation} for \(i = 0\) and \(N = R/(\underline{x})\) (resp., for \(N = k\)).
    The last assertion follows from \Cref{cor:nontrivial-Tor}.
\end{proof}

\section{Rational \texorpdfstring{\(\K\)}{K}-theory with support} \label{section:rational-K-theory}

In this section, we will review some basic properties of sheaves with respect to the finite closed cover topology and the Galois descent of sheaves (\Cref{lem:Galois-descent-F-general}) and then we will define the rational supported \(\K\)-theory and prove the descent property and the transfer identities (\Cref{theo:Galois-descent-general,prop:K-theory-supported-Galois}).

\subsection{Galois descent of sheaves}

\begin{construction} \label{const:ffc-topology}
    Let \(A\) be a noetherian ring and let \(\Aff^{\fin}_A\) be the category of affine schemes which are finite over \(\Spec(A)\).
    Regard \(\Aff^{\fin}_A\) as a site with the topology generated by finite families of closed immersions whose images cover the target.
    We will denote the presheaf represented by \(X \in \Aff^{\fin}_A\) as \(h_X \colon (\Aff^{\fin}_A)^{\opposite} \to \Set\).

    Following \cite{asok2017Affine}*{Lemma 3.1.3}, a \emph{\(\mcalD(\setQ)\)-valued sheaf \(\mcalF\) on \(\Aff^{\fin}_A\)} is a functor \(\mcalF \colon (\Aff^{\fin}_A)^{\opposite} \to \mcalD(\setQ)\) such that \(\mcalF(\emptyset) \simeq 0\) and, for any cover \(\{f_i \colon Z_i \hookrightarrow X\}_{i=1}^n\) in \(\Aff^{\fin}_A\), the canonical morphism
    \begin{equation*}
        \mcalF(X) \to \lim_{[q] \in \Delta} \prod_{(i_0, \dots, i_q) \in \{1, \dots, n\}^{q+1}} \mcalF(Z_{i_0} \times_X \cdots \times_X Z_{i_q})
    \end{equation*}
    is an isomorphism in \(\mcalD(\setQ)\), where the fiber products are taken in ordinary schemes and the limit is taken in \(\mcalD(\setQ)\).
    We will denote the \(\infty\)-category of \(\mcalD(\setQ)\)-valued sheaves on \(\Aff^{\fin}_A\) as \(\Shv(\Aff^{\fin}_A, \mcalD(\setQ))\).

    For each \(X \in \Aff^{\fin}_A\), we define a sheaf
    \begin{equation*}
        \setQ[X] \defeq (\setQ[h_X])^{\sharp} \colon (\Aff^{\fin}_A)^{\opposite} \to \mcalD(\setQ); \quad (Y \mapsto \setQ[\Hom_A(Y, X)])^{\sharp}
    \end{equation*}
    as the sheafification of the presheaf \(\setQ[h_X]\) represented by \(X\) with respect to the above topology.
\end{construction}

The sheaf condition on \(\Aff^{\fin}_A\) can be detected by the excision property of closed immersions as follows.

\begin{lemma} \label{lem:ffc-sheaf-condition}
    Let \(\mcalF \in \PSh(\Aff^{\fin}_{A}, \mcalD(\setQ))\) be a \(\mcalD(\setQ)\)-valued presheaf on \(\Aff^{\fin}_A\) as in \Cref{const:ffc-topology}.
    Then \(\mcalF\) is a sheaf if and only if \(\mcalF(\emptyset) \cong 0\) and for any two closed immersions \(Z_1 \hookrightarrow X\) and \(Z_2 \hookrightarrow X\) in \(\Aff^{\fin}_A\) whose images cover the underlying topological space of \(X\), the canonical morphism
    \begin{equation*}
        \mcalF(X) \to \mcalF(Z_1) \times_{\mcalF(Z_1 \times_X Z_2)} \mcalF(Z_2)
    \end{equation*}
    is an isomorphism in \(\mcalD(\setQ)\).
\end{lemma}

\begin{proof}
    This follows from \cite{asok2017Affine}*{Theorem 3.2.5}. We briefly explain the argument.

    Let \(P\) be a collection of commutative squares in \(\Aff^{\fin}_A\) consisting of two closed immersions \(Z_1 \hookrightarrow X\) and \(Z_2 \hookrightarrow X\) with \(\abs{X} = \abs{Z_1} \cup \abs{Z_2}\) and its fiber product \(Z_1 \times_X Z_2\).
    Then \(P\) is a cd-structure on \(\Aff^{\fin}_A\) in the sense of \cite{asok2017Affine}*{Definition 2.1.1}, which defines the topology \(t_P\) on \(\Aff^{\fin}_A\) generated by \(Z_1 \to X\) and \(Z_2 \to X\) for all squares in \(P\).
    We can check that this \(P\) satisfies the conditions in \cite{asok2017Affine}*{Theorem 3.2.5} and hence a presheaf \(\mcalF\) on \(\Aff^{\fin}_A\) is a sheaf with respect to the topology \(t_P\) if and only if \(\mcalF\) satisfies \(P\)-excision, which is equivalent to the condition in the statement.
    

    It remains to show that the topology \(t_P\) coincides with the topology defined in \Cref{const:ffc-topology}.
    It suffices to show that any cover \(\{Z_i \hookrightarrow X\}_{i=1}^n\) in \(\Aff^{\fin}_A\) is a composition of covers in \(t_P\).
    When \(n = 1\), the assertion follows by taking both closed immersions in a square of \(P\) to be \(Z_1 \hookrightarrow X\).
    Set \(X = \Spec(B)\) and \(Z_i = V(I_i)\) for some ideals \(I_i \subset B\).
    The closed subscheme \(Y \defeq V(\cap_{i = 1}^{n-1} I_i)\) of \(X\) gives a cover \(\{Z_n \hookrightarrow X, Y \hookrightarrow X\}\) in \(t_P\).
    Since \(\{Z_i \to Y\}_{i = 1}^{n-1}\) is a cover in \(\Aff^{\fin}_A\), we can apply the same argument to \(Y\) and the induction on \(n\) shows that \(\{Z_i \hookrightarrow X\}_{i=1}^n\) is a composition of covers in \(t_P\).
\end{proof}

\begin{definition} \label{def:hG-construction}
    Let \(M\) be an object of \(\mcalD(\setQ)\) with an action of a finite group \(G\), namely, a functor \(BG \to \mcalD(\setQ)\) from the classifying space \(BG\) of \(G\).
    We define the \emph{homotopy orbits} and \emph{homotopy fixed points} of \(M\) as
    \begin{equation*}
        M_{hG} \defeq \colim_{BG} M (\cong \setQ \otimes^L_{\setQ[G]} M) \quad \text{and} \quad M^{hG} \defeq \lim_{BG} M (\cong R\Hom_{\setQ[G]}(\setQ, M))
    \end{equation*}
    in \(\mcalD(\setQ)\) (\cite{nikolaus2018Topologicala}*{Definition I.1.5}), respectively, where \(\setQ[G]\) denotes the group ring of \(G\) over \(\setQ\), and the isomorphisms follow from the equivalence \(\mcalD(\setQ[G]) \simeq \Fun(BG, \mcalD(\setQ))\) of \(\infty\)-categories.

    Since we work over \(\setQ\), the order of \(G\) is invertible in \(\setQ\) and hence \(\setQ\) is a projective \(\setQ[G]\)-module and we have the natural isomorphisms
    \begin{equation} \label{eq:homotopy-hG}
        \pi_i(M^{hG}) \xrightarrow{\cong} \pi_i(M)^G \cong \pi_i(M)_G \xrightarrow{\cong} \pi_i(M_{hG})
    \end{equation}
    in \(\Mod_{\setQ}\) for all \(i \in \setZ\), where \(\pi_i(M)^G\) (resp., \(\pi_i(M)_G\)) denotes the \(G\)-invariant submodule (resp., \(G\)-coinvariant quotient) of \(\pi_i(M)\). See \cite{bachmann2024Etale}*{Corollary C.7}.
\end{definition}

\begin{definition} \label{def:hG-sheaf}
    Keep the notation in \Cref{const:ffc-topology} and assume that \(X \in \Aff^{\fin}_A\) admits an action of a finite group \(G\) over \(A\).
    This action induces a functor \(BG \to \Aff^{\fin}_A\) sending the unique object of \(BG\) to \(X\).
    The naturality of the sheafification of the Yoneda embedding gives a functor \(BG \to \Shv(\Aff^{\fin}_A, \mcalD(\setQ))\) sending the unique object of \(BG\) to \(\setQ[X]\).

    Then we define the homotopy orbits and homotopy fixed points of \(\setQ[X]\) as
    \begin{equation*}
        \setQ[X]_{hG} \defeq \colim_{BG} \setQ[X] \cong (Y \mapsto \setQ[X](Y)_{hG})^{\sharp} \quad \text{and} \quad \setQ[X]^{hG} \defeq \lim_{BG} \setQ[X] \cong (Y \mapsto \setQ[X](Y)^{hG})
    \end{equation*}
    in \(\Shv(\Aff^{\fin}_A, \mcalD(\setQ))\), respectively, where the isomorphisms follow from the fact that the sheafification commutes with colimits and taking limits preserves sheaves.
\end{definition}

\begin{proposition} \label{lem:Galois-descent-Q}
    Keep the notation in \Cref{const:ffc-topology} and let \(f \colon X \to Y\) be a morphism in \(\Aff^{\fin}_A\).
    Suppose that \(f\) admits a section \(s \colon Y \to X\) such that \(f \circ s = \id_Y\) and an action of a finite group \(G\) on \(X\) over \(Y\) which acts transitively on geometric fibers of \(f\).\footnote{This means that for any geometric point \(\overline{y} \to Y\) and any two lifts \(\overline{x}_1, \overline{x}_2 \to X\) of \(\overline{y}\), there exists an element \(g \in G\) such that \(g \circ \overline{x}_1 = \overline{x}_2\), where \(g \colon X \to X\) is the automorphism induced from the action of \(g \in G\).}
    Then the canonical morphism \(\setQ[X] \to \setQ[Y]\) in \(\Shv(\Aff^{\fin}_A, \mcalD(\setQ))\) induces an isomorphism
    \begin{equation} \label{eq:Galois-descent-Q}
        \setQ[X]_{hG} \xrightarrow{\cong} \setQ[Y] \in \Shv(\Aff^{\fin}_A, \mcalD(\setQ))
    \end{equation} 
    whose composition with \(\setQ[Y] \xrightarrow{\setQ[s]} \setQ[X] \to \setQ[X]_{hG}\) is the identity of \(\setQ[Y]\).
\end{proposition}

\begin{proof}
    Consider the \(\Set\)-valued presheaves \(h_X\) and \(h_Y\) on \(\Aff^{\fin}_A\) represented by \(X\) and \(Y\), respectively.
    The action of \(G\) on \(X\) over \(Y\) induces a morphism
    \begin{equation} \label{eq:quotient-presheaf}
        (h_X/G)^{\sharp} \to h_Y^{\sharp}; \quad [Z \to X] \mapsto [Z \to X \xrightarrow{f} Y]
    \end{equation}
    in \(\Shv(\Aff^{\fin}_A, \Set)\), where \((h_X/G)(Z)\) denotes the quotient of the set \(h_X(Z)\) by the action of \(G\) for each \(Z \in \Aff^{\fin}_A\) and \([Z \to X]\) denotes the equivalence class of \(Z \to X\) in \((h_X/G)(Z)\).

    \begin{claim} \label{claim:quotient-presheaf-isomorphism}
        The morphism \eqref{eq:quotient-presheaf} is an isomorphism in \(\Shv(\Aff^{\fin}_A, \Set)\).
    \end{claim}
    
    \begin{claimproof}
        For any morphism \(h \colon Z \to Y\) in \(\Aff^{\fin}_A\), the composition \(Z \xrightarrow{h} Y \xrightarrow{s} X\) gives a morphism \(Z \to X\) over \(Y\) and hence the morphism \((h_X/G)^{\sharp} \to h_Y^{\sharp}\) is surjective.

        Let \(u, v \colon Z \to X\) be two morphisms over \(Y\) such that \(h = f \circ u = f \circ v\) for the given morphism \(h \colon Z \to Y\).
        Define the ideal
        \begin{equation*}
            \mcalI_g \defeq (u(x) - v(g(x)) \mid x \in \mcalO_X) \subseteq \mcalO_Z
        \end{equation*}
        for each \(g \in G\), where we regard \(u\) and \(v\) as morphisms of \(\mcalO_Y\)-algebras \(\mcalO_X \to \mcalO_Z\).
        This defines a closed subscheme \(Z_g \subseteq Z\) for each \(g \in G\) and a finite family of closed subschemes \(\{Z_g\}_{g \in G}\) of \(Z\).

        We claim that \(\{Z_g\}_{g \in G}\) is a covering of \(Z\), namely, \(\bigcup_{g \in G} Z_g = Z\).
        Take any geometric point \(\xi \colon \Spec(\kappa) \to Z\).
        This defines two geometric points \(u \circ \xi, v \circ \xi \colon \Spec(\kappa) \to X\) over the geometric point \(h \circ \xi \colon \Spec(\kappa) \to Y\).
        By the transitivity of the \(G\)-action on geometric fibers of \(f\), there exists an element \(g \in G\) such that \(u \circ \xi = g \circ v \circ \xi\) as morphisms \(\Spec(\kappa) \to X\).
        This shows that any \(x \in \mcalO_X\) satisfies \(u(x) = v(g(x))\) in \(\kappa\) and hence \(\xi\) factors through \(Z_g\).
        This proves that \(\{Z_g\}_{g \in G}\) is a covering of \(Z\).

        Moreover, for any \(g \in G\), the restriction of \(u\) and \(v\) to \(Z_g\) satisfies \(\restr{u}{Z_g} = \restr{g \circ v}{Z_g}\) as morphisms \(Z_g \to X\) over \(Y\).
        This shows that the sheafified morphism \eqref{eq:quotient-presheaf} is injective and hence an isomorphism in \(\Shv(\Aff^{\fin}_A, \Set)\).
    \end{claimproof}

    The natural morphism \eqref{eq:Galois-descent-Q} is the sheafification of the morphism \(\setQ[h_X]_{hG} \to \setQ[h_Y]\) of presheaves induced from \(h_X \to h_Y\).
    For each \(Z \in \Aff_A^{\fin}\), since colimits of presheaves are computed objectwise, there exists a natural morphism
    \begin{equation*}
        \setQ[h_X]_{hG}(Z) = \setQ[h_X(Z)]_{hG} \to \setQ[(h_X/G)(Z)]
    \end{equation*}
    in \(\mcalD(\setQ)\).
    By \eqref{eq:homotopy-hG} in \Cref{def:hG-construction}, each \(i\)-th homotopy group of this morphism is \(0 \to 0\) for \(i \neq 0\) and the natural morphism
    \begin{equation*}
        \setQ[h_X(Z)]_G \to \setQ[(h_X/G)(Z)]
    \end{equation*}
    is an isomorphism for \(i = 0\) as the usual coinvariant of the \(G\)-action on the \(\setQ\)-vector space \(\setQ[h_X(Z)]\).
    

    Consequently, to prove the isomorphism \eqref{eq:Galois-descent-Q}, it suffices to show that the natural morphism \(\setQ[h_X/G]^{\sharp} \to \setQ[Y]\) is an isomorphism in \(\Shv(\Aff^{\fin}_A, \mcalD(\setQ))\).
    This follows from above \Cref{claim:quotient-presheaf-isomorphism} and adjunctions of sheafification and \(\setQ[-]\).
    The last assertion follows from the fact that the composition \(h_Y^{\sharp} \xrightarrow{s \circ -} h_X^{\sharp} \to (h_X/G)^{\sharp} \xrightarrow{f \circ -} h_Y^{\sharp}\) is the identity of \(h_Y^{\sharp}\) since \(f \circ s = \id_Y\).
\end{proof}

\begin{corollary} \label{lem:Galois-descent-F-general}
    Keep the notation in \Cref{const:ffc-topology}.
    Let \(f \colon X \to Y\) be a morphism in \(\Aff^{\fin}_A\) satisfying the assumptions in \Cref{lem:Galois-descent-Q}.
    Let \(\mcalF\) be an object of \(\Shv(\Aff^{\fin}_A, \mcalD(\setQ))\).
    Then the morphism \(f^* \colon \mcalF(Y) \to \mcalF(X)\) induces an isomorphism
    \begin{equation*}
        \mcalF(Y) \xrightarrow{\cong} \mcalF(X)^{hG} \in \mcalD(\setQ),
    \end{equation*}
    where \((-)^{hG}\) denotes the homotopy fixed points of the \(G\)-action on \(\mcalF(X)\) induced from the action of \(G\) on \(X\).
    Moreover, the composition \(\mcalF(Y) \to \mcalF(X)^{hG} \to \mcalF(X) \xrightarrow{s^*} \mcalF(Y)\) is the identity of \(\mcalF(Y)\). 
\end{corollary}

\begin{proof}
    Using the Yoneda lemma, it suffices to show that the canonical morphism
    \begin{equation*}
        \mapspt(\setQ[Y], \mcalF) \to \lim_{BG} \mapspt(\setQ[X], \mcalF)
    \end{equation*}
    is an isomorphism in \(\mcalD(\setQ)\) and the composition with \(\mapspt(\setQ[X], \mcalF) \xrightarrow{- \circ \setQ[s]} \mapspt(\setQ[Y], \mcalF)\) is the identity of \(\mapspt(\setQ[Y], \mcalF)\), where \(\mapspt(-, -)\) denotes the mapping spectrum in \(\Shv(\Aff^{\fin}_A, \mcalD(\setQ))\).
    Since the limit outside \(\mapspt\) goes to the colimit on the source of \(\mapspt\), it suffices to show that the canonical morphism
    \begin{equation*}
        \colim_{BG} \setQ[X] = \setQ[X]_{hG} \to \setQ[Y]
    \end{equation*}
    is an isomorphism in \(\Shv(\Aff^{\fin}_A, \mcalD(\setQ))\) and the composition with \(\setQ[X] \to \setQ[X]_{hG}\) and \(\setQ[Y] \xrightarrow{\setQ[s]} \setQ[X]\) is the identity of \(\setQ[Y]\), which follows from \Cref{lem:Galois-descent-Q}.
\end{proof}

\subsection{Generalities on supported localizing invariants} \label{subsec:supported-localizing-invariants}

We begin with a general lemma on full subcategories of supported objects in \(\infty\)-categories.
We will use the notation for \(\infty\)-categories from \Cref{notation}.

\begin{definition} \label{def:K-theory-supported}
    Let \(A\) be a discrete ring and let \(J = (x_1, \dots, x_n)\) be a finitely generated ideal of \(A\).
    For a connective \(\setE_1\)-\(A\)-algebra \(S\), define the full subcategory
    \begin{equation*}
        \Perf^{J}(S) \defeq \setlr{M \in \Perf(S)}{M \otimes^L_A A[1/x_i] \cong 0 \text{ for all } 1 \leq i \leq n},
    \end{equation*}
    where \(\Perf(S)\) is the \(\infty\)-category of perfect (right) \(S\)-modules. Since \(M\) is perfect, this condition is equivalent to saying that there is \(v > 0\) such that \(x_i^v \id_M \simeq 0\) for all \(1 \leq i \leq n\).

    Since \(\Perf^{J}(S)\) is a small idempotent-complete stable \(\infty\)-category, the nonconnective \(\K\)-theory functor \(\K\) (\cite{blumberg2013Universal}*{Definition 9.6}) defines the \emph{rational \(K\)-theory of \(S\) with support in \(J\)} as
    \begin{equation*}
        \K^J(S)_{\setQ} \defeq \K(\Perf^{J}(S)) \otimes^L \setQ \in \mcalD(\setQ).
    \end{equation*}
    Since \(\K\) is a localizing invariant (\cite{blumberg2013Universal}*{Theorem 9.8}), so is its rationalization \(\K(-)_{\setQ}\).
\end{definition}

\begin{lemma} \label{lem:supported-subcategory}
    Let \(A\) be a discrete ring and let \(J = (x_1, \dots, x_n)\) be a finitely generated ideal of \(A\).
    Let \(\mcalC\) be an \(A\)-linear \(\infty\)-category, i.e., \(\mcalC \in \Mod_{\Perf(A)}(\Cat_{\infty}^{\perf})\).
    Define the full subcategory \(\mcalC^J \subseteq \mcalC\) consisting of objects \(X \in \mcalC\) such that there exists a positive integer \(v\) with \(x_i^v \id_X \simeq 0\) for all \(1 \leq i \leq n\).
    Then there exists a natural equivalence
    \begin{equation*}
        \mcalC \otimes_{\Perf(A)} \Perf^J(A) \xrightarrow{\simeq} \mcalC^J
    \end{equation*}
    of \(A\)-linear \(\infty\)-categories.
    Moreover, for any \(x \in A\), we have an exact sequence\footnote{In the sense of \cite{blumberg2013Universal}*{Definition 5.12 and Proposition 5.13}.}
    \begin{equation} \label{eq:supported-subcategory-exact-sequence}
        \mcalC^{J + (x)} \to \mcalC^J \to (\mcalC \otimes_{\Perf(A)} \Perf(A[1/x]))^J
    \end{equation}
    of \(A\)-linear \(\infty\)-categories.
\end{lemma}

\begin{proof}
    By \cite{clausen2020Descent}*{Corollary A.10}, we have an exact sequence \(\Perf^{(x)}(A) \to \Perf(A) \to \Perf(A[1/x])\). Since \(\mcalC \otimes_{\Perf(A)} -\) preserves exact sequences (\cite{land2019Ktheory}*{Lemma 3.12}), we have an exact sequence
    \begin{equation} \label{eq:supported-subcategory-exact-sequence-1}
        \mcalC \otimes_{\Perf(A)} \Perf^{(x)}(A) \to \mcalC \to \mcalC \otimes_{\Perf(A)} \Perf(A[1/x])
    \end{equation}
    of \(A\)-linear \(\infty\)-categories.
    The essential image of the first functor consists of objects \(X \in \mcalC\) such that \(X \boxtimes A[1/x] \cong 0\) in \(\mcalC \otimes_{\Perf(A)} \Perf(A[1/x])\).
    Using the K\"unneth formula (\cite{perry2019Noncommutative}*{Lemma 2.10}), we have an isomorphism of internal endomorphism rings
    \begin{equation*}
        \underline{\End}_{A[1/x]}(X \boxtimes A[1/x]) \cong \underline{\End}_A(X) \otimes^L_A A[1/x]
    \end{equation*}
    in \(\mcalD(A[1/x])\).
    Therefore, \(X \boxtimes A[1/x] \cong 0\) if and only if \(x^v \id_X \simeq 0\) for some \(v > 0\).
    This proves that the essential image of the first functor is \(\mcalC^{(x)}\) and it gives an equivalence \(\mcalC \otimes_{\Perf(A)} \Perf^{(x)}(A) \xrightarrow{\simeq} \mcalC^{(x)}\).

    Applying this argument inductively to \(x_1, \dots, x_n\), we obtain the equivalence
    \begin{equation*}
        \mcalC^J \simeq \mcalC \otimes_{\Perf(A)} \Perf^{(x_1)}(A) \otimes_{\Perf(A)} \cdots \otimes_{\Perf(A)} \Perf^{(x_n)}(A)
    \end{equation*}
    in \(\Mod_{\Perf(A)}(\Cat_{\infty}^{\perf})\).
    Using this for \(\mcalC = \Perf(A)\), we have the first assertion.
    The second assertion follows by applying the first assertion to \(\mcalC^J\) and using the exact sequence \eqref{eq:supported-subcategory-exact-sequence-1} for \(\mcalC^J\).
\end{proof}

\begin{definition} \label{def:truncating-nil-invariant-excision}
    We use the following terminology for functors \(E \colon \CAlg(\mcalD_{\geq 0}(A)) \to \Spectrum\):
    \begin{enumerate}
        \item \(E\) preserves finite products, i.e., \(E(0) \simeq 0\) and \(E(B_1 \times B_2) \cong E(B_1) \times E(B_2)\) for any \(B_1, B_2 \in \CAlg(\mcalD_{\geq 0}(A))\).
        \item \(E\) is \emph{nil-invariant}, i.e., \(E(B) \xrightarrow{\cong} E(B/I)\) for any discrete \(A\)-algebra \(B\) and any nilpotent ideal \(I \subset B\).
        \item \(E\) is \emph{truncating}, i.e., \(E(B) \xrightarrow{\cong} E(\pi_0(B))\) for any \(B \in \CAlg(\mcalD_{\geq 0}(A))\).
        \item \(E\) satisfies \emph{excision for Milnor squares}, i.e., any fiber product \(B \defeq B_1 \times_{B_{12}} B_2\) of discrete \(A\)-algebras such that \(B_1 \to B_{12}\) is surjective induces an isomorphism \(E(B) \xrightarrow{\cong} E(B_1) \times_{E(B_{12})} E(B_2)\).
    \end{enumerate}
\end{definition}

\begin{definition} \label{def:infinitesimal-K-theory}
    Let \(\mcalC\) be a small idempotent-complete \(\setZ\)-linear stable \(\infty\)-category.
    The \emph{rational infinitesimal \(\K\)-theory} of \(\mcalC\) is defined as
    \begin{equation*}
        \K^{\inf}_{\setQ}(\mcalC) \defeq \fib\parenlr{\K(\mcalC) \otimes^L \setQ \to \HN((\mcalC \otimes_{\setZ} \setQ)/\setQ)} \in \mcalD(\setQ),
    \end{equation*}
    where \(\HN(-/\setQ)\) is the negative cyclic homology functor and \(- \otimes_{\setZ} \setQ\) is the abbreviation of the base change functor \(- \otimes_{\Perf(\setZ)} \Perf(\setQ)\).
    The morphism in the definition is induced by the Goodwillie--Jones Chern character after rationalization; see paragraphs before \cite{land2019Ktheory}*{Corollary 3.9}.
    When we take \(\mcalC\) as \(\Perf(S)\) for a connective \(\setE_1\)-\(A\)-algebra \(S\), we denote \(\K^{\inf}_{\setQ}(\Perf(S))\) by \(\K^{\inf}_{\setQ}(S)\).

    By \cite{land2019Ktheory}*{Corollary 3.9 and Remark 3.2}, and its proof with \cite{goodwillie1986Relative}*{Main Theorem}, the rational infinitesimal \(\K\)-theory \(\K^{\inf}_{\setQ}\) is localizing,\footnote{In this paper, ``localizing'' means that a spectra-valued functor on small idempotent-complete stable \(\infty\)-categories sends exact sequences to fiber sequences of spectra as in \cite{land2019Ktheory}.} nil-invariant, truncating, and satisfies excision for, in particular, Milnor squares.
\end{definition}

\begin{lemma} \label{lem:supported-invariance}
    Let \(A\) be a discrete ring and let \(J = (x_1, \dots, x_n)\) be a finitely generated ideal of \(A\).
    For a connective \(\setE_1\)-\(A\)-algebra \(H\) and a truncating localizing invariant \(E\), the functor
    \begin{equation*}
        E^J_H \colon \CAlg(\mcalD_{\geq 0}(A)) \to \Spectrum; \quad B \mapsto E(\Perf^J(B \otimes^L_A H))
    \end{equation*}
    is truncating, nil-invariant, satisfies excision for Milnor squares, and preserves finite products.
\end{lemma}

\begin{proof}
    By \cite{land2019Ktheory}*{Theorem 3.3 and Remark 3.2}, \(E\) satisfies excision for pullback squares of connective \(\setE_1\)-ring spectra given by \(B_1 \times_{B_{12}} B_2\) such that \(\pi_0(B_1) \to \pi_0(B_{12})\) is surjective.
    In particular, it satisfies excision for Milnor squares of discrete \(A\)-algebras.

    We proceed by induction on \(n \geq 0\) by setting \(J_i \defeq (x_1, \dots, x_i)\) and \(J_0 \defeq (0)\).
    When \(n = 0\), the functor \(E^{J_0}_H\) is equivalent to \(S \mapsto E(\Perf(S \otimes^L_A H)) \cong E(\Perf(S) \otimes_{\Perf(A)} \Perf(H))\) by \cite{land2019Ktheory}*{Lemma B.2}.
    On the other hand, the functor
    \begin{equation*}
        \Mod_{\Perf(A)}(\Cat_{\infty}^{\perf}) \to \Spectrum; \quad \mcalC \mapsto E(\mcalC \otimes_{\Perf(A)} \Perf(H))
    \end{equation*}
    is a truncating localizing invariant of \(A\)-linear \(\infty\)-categories by \cite{land2019Ktheory}*{Appendix B}.
    Thus, \(E^{J_0}_H\) is a truncating invariant, which becomes nil-invariant by \cite{land2019Ktheory}*{Corollary 3.5}.

    Moreover, the base change of a Milnor square \(B = B_1 \times_{B_{12}} B_2\) of discrete \(A\)-algebras along \(- \otimes^L_A H\) is again a pullback square and the resulting morphism \(\pi_0(B_1 \otimes^L_A H) \to \pi_0(B_{12} \otimes^L_A H)\) is surjective.
    Therefore, we can apply the excision property of \(E\) to this square by \cite{land2019Ktheory}*{Remark 3.2} and conclude that \(E^{J_0}_H\) satisfies excision for Milnor squares.
    Using this, we can also conclude that \(E^{J_0}_H\) preserves finite products.

    Suppose that \(E^{J_{n-1}}_H\) is truncating, nil-invariant, satisfies excision for Milnor squares, and preserves finite products.
    Applying \Cref{lem:supported-subcategory} to \(\Perf(B \otimes^L_A H)\), \(J_{n-1}\), and \(x_n\), we have an exact sequence
    \begin{equation*}
        \Perf^{J_n}(B \otimes^L_A H) \to \Perf^{J_{n-1}}(B \otimes^L_A H) \to \Perf^{J_{n-1}}(B[1/x_n] \otimes^L_A H)
    \end{equation*}
    in \(\Mod_{\Perf(A)}(\Cat_{\infty}^{\perf})\).
    Since \(E\) is localizing, we have a fiber sequence
    \begin{equation*}
        E^{J_n}_H(B) \to E^{J_{n-1}}_H(B) \to E^{J_{n-1}}_H(B[1/x_n]) (\cong E^{J_{n-1}}_{H[1/x_n]}(B))
    \end{equation*}
    in \(\Spectrum\) for any \(B \in \CAlg(\mcalD_{\geq 0}(A))\).
    Since every property in \Cref{def:truncating-nil-invariant-excision} is preserved under fiber sequences, the induction hypothesis shows that so is \(E^{J_n}_H\).
\end{proof}

\begin{lemma} \label{lem:K-theory-supported-ring-homomorphism}
    Let \(A\) be a discrete ring and let \(J = (x_1, \dots, x_n)\) be a finitely generated ideal of \(A\).
    For any connective \(\setE_1\)-\(A\)-algebra \(S\), an object \(L \in \Perf(A)\), and a localizing invariant \(E\), we can define a functor
    \begin{equation*}
        T_L \colon \Perf^J(S) \to \Perf^J(S); \quad P \mapsto P \otimes^L_A L
    \end{equation*}
    and the assignment \(L \mapsto T_L\) induces a ring homomorphism
    \begin{equation} \label{eq:K-theory-supported-ring-homomorphism}
        \K_0(A) \to \End_{\setZ}(\pi_i(E(\Perf^J(S)))); \quad [L] \mapsto \pi_i(E(T_L))
    \end{equation}
    for each \(i \in \setZ\), where \(\pi_i(E(T_L))\) is the \(i\)-th homotopy group of the induced endomorphism \(E(T_L)\) on \(E(\Perf^J(S))\).
\end{lemma}

\begin{proof}
    Since \(L\) is perfect over \(A\), the tensor product \(- \otimes^L_A L\) on \(\mcalD(S)\) preserves \(\Perf(S)\).
    Also, the commutativity of the tensor products \(- \otimes^L_A L\) and \(- \otimes^L_A A[1/x_i]\) shows that \(T_L\) preserves the full subcategory \(\Perf^J(S)\) so the functor \(T_L\) is well-defined and preserves isomorphism classes.
    
    Any fiber sequence \(L' \to L \to L''\) in \(\Perf(A)\) gives a pointwise fiber sequence \(T_{L'} \to T_L \to T_{L''}\) of exact functors.
    Applying the additivity (\cite{hebestreit2024Localisation}*{Proposition 2.4 and Lemma 2.5}) of the localizing invariant \(E\) for pointwise fiber sequences of exact functors, we obtain an equivalence
    \begin{equation*}
        E(T_L) \simeq E(T_{L'}) + E(T_{L''})
    \end{equation*}
    of endomorphisms of \(E(\Perf^J(S))\).
    Taking the \(i\)-th homotopy group, the relation \([L] = [L'] + [L'']\) in \(\K_0(A)\) is sent to the relation \(\pi_i(E(T_L)) = \pi_i(E(T_{L'})) + \pi_i(E(T_{L''}))\) in \(\End_{\setZ}(\pi_i(E(\Perf^J(S))))\).
    This shows that the map \([L] \mapsto \pi_i(E(T_L))\) is a well-defined additive homomorphism \(\K_0(A) \to \End_{\setZ}(\pi_i(E(\Perf^J(S))))\).

    For any \(L_1, L_2 \in \Perf(A)\), the commutativity of the tensor products \(- \otimes^L_A L_1\) and \(- \otimes^L_A L_2\) shows that \(T_{L_1} \circ T_{L_2} \simeq T_{L_1 \otimes^L_A L_2}\) and, together with \(T_{A} \simeq \id\), we can conclude that \eqref{eq:K-theory-supported-ring-homomorphism} is a unital ring homomorphism.
\end{proof}

\subsection{Transfer identities in rational supported \texorpdfstring{\(\K\)}{K}-theory} \label{subsec:transfer-identities}

Now we prove the transfer identities in rational \(\K\)-theory with support (\Cref{prop:K-theory-supported-Galois}).
To show this, we give a Galois descent property of rational \(\K\)-theory with support (\Cref{theo:Galois-descent-general}).


\begin{construction} \label{const:K-theory-supported-functor}
    Let \(A\) be a noetherian \(\setZ_{(p)}\)-algebra with finite Krull dimension and let \(J = (p, x_1, \dots, x_n)\) be a finitely generated ideal of \(A\).
    Fix a connective \(\setE_1\)-\(A\)-algebra \(H\). Then we define a functor
    \begin{equation*}
        F_H \colon \CAlg(\mcalD_{\geq 0}(A)) \to \mcalD(\setQ), \quad B \mapsto \K^{J}(B \otimes^L_A H)_{\setQ} = \K(\Perf^{J}(B \otimes^L_A H))_{\setQ},
    \end{equation*}
    where a morphism \(f \colon B \to B'\) induces a morphism \(f^* \colon F_H(B) \to F_H(B')\) in \(\mcalD(\setQ)\) by the base change functor \(- \otimes^L_B B'\) on \(\Perf^{J}(-)\) and the functoriality of \(\K\)-theory.
    For each \(i \in \setZ\), we define a functor
    \begin{equation*}
        F_{H, i} \defeq \pi_i(F_H(-)) \colon \CAlg(\mcalD_{\geq 0}(A)) \to \Mod_{\setQ}
    \end{equation*}
    by taking the \(i\)-th homotopy group of \(F_H\).

    For the rest of this paper, whenever we consider a generically Galois setup \((A, \Gamma, \underline{x})\), we take \(J = \mfrakm_A\) and \(F_H \defeq \K^{\mfrakm_A}(- \otimes^L_A H)_{\setQ}\) in \Cref{const:K-theory-supported-functor}.
\end{construction}


\begin{lemma} \label{prop:K-theory-supported-properties}
    Keep the notation in \Cref{const:K-theory-supported-functor}.
    The functor \(F_H\) is truncating, nil-invariant, satisfies excision for Milnor squares, and preserves finite products.
\end{lemma}

\begin{proof}
    Since \(p\) belongs to the ideal \(J\), every object in \(\Perf^{J}(H \otimes^L_A B)\) is annihilated by some power of \(p\).
    Since the localization \((\Perf^{J}(H \otimes^L_A B))_{\setQ}\) is generated by such localizations of objects in \(\Perf^{J}(H \otimes^L_A B)\), it is equivalent to zero.
    Hence \(\HN((\Perf^{J}(H \otimes^L_A B)_{\setQ})/\setQ)\) is equivalent to \(0\) in \(\mcalD(\setQ)\).
    This shows that \(\K_{\setQ}^{\inf}(\Perf^{J}(H \otimes^L_A B))\) is isomorphic to \(F_H(B)\).
    So the properties follow from the properties of \(\K_{\setQ}^{\inf}\) in \Cref{def:infinitesimal-K-theory} by \Cref{lem:supported-invariance}.
\end{proof}

\begin{lemma} \label{lem:K-theory-supported-sheaf}
    Keep the notation in \Cref{const:K-theory-supported-functor} and regard \((\Aff^{\fin}_A)^{\opposite}\) as a full subcategory of \(\CAlg(\mcalD_{\geq 0}(A))\).
    Then the functor \(F_H\) is a sheaf on \(\Aff^{\fin}_A\) with respect to the topology defined in \Cref{const:ffc-topology}.
\end{lemma}

\begin{proof}
    Using \Cref{lem:ffc-sheaf-condition} and the fact that \(F_H(\emptyset) \cong 0\), it suffices to show that for any two closed immersions \(\Spec(B/I_1) \hookrightarrow \Spec(B)\) and \(\Spec(B/I_2) \hookrightarrow \Spec(B)\) in \(\Aff^{\fin}_A\) with \(V(I_1) \cup V(I_2) = \Spec(B)\), the canonical morphism
    \begin{equation*}
        F_H(B) \to F_H(B/I_1) \times_{F_H(B/(I_1 + I_2))} F_H(B/I_2)
    \end{equation*}
    is an isomorphism in \(\mcalD(\setQ)\).
    The pullback \(B/(I_1 \cap I_2) \xrightarrow{\cong} B/I_1 \times_{B/(I_1 + I_2)} B/I_2\) is a Milnor square and \(I_1 \cap I_2\) is a nilpotent ideal of \(B\) since \(B\) is noetherian.
    Therefore, the assertion follows from the excision property and nil-invariance of \(F_H\) for such squares proved in \Cref{prop:K-theory-supported-properties}.
\end{proof}

We prove \cite{openai2026Positivity}*{Theorem~3.1} in \Cref{theo:Galois-descent-general}. The next lemma is the initial step.

\begin{lemma} \label{lem:Galois-descent-F}
    Keep the notation in \Cref{const:K-theory-supported-functor} and let \(f \colon B \to C\) be a morphism of discrete finite \(A\)-algebras.
    Suppose that \(f\) admits a retraction \(r \colon C \to B\) over \(A\) such that \(r \circ f = \id_B\) and an action of a finite group \(G\) on \(\Spec(C)\) over \(\Spec(B)\) which acts transitively on geometric fibers of \(\Spec(C) \to \Spec(B)\).
    Then the morphism \(f^* \colon F_H(B) \to F_H(C)\) induces an isomorphism
    \begin{equation*}
        F_H(B) \xrightarrow{\cong} F_H(C)^{hG} \in \mcalD(\setQ)
    \end{equation*}
    with the composition \(F_H(B) \to F_H(C)^{hG} \to F_H(C) \xrightarrow{r^*} F_H(B)\) being the identity of \(F_H(B)\).
\end{lemma}

\begin{proof}
    The morphism \(\Spec(f) \colon \Spec(C) \to \Spec(B)\) admits a morphism \(\Spec(r) \colon \Spec(B) \to \Spec(C)\) such that \(\Spec(f) \circ \Spec(r) = \id_{\Spec(B)}\) and satisfies the assumptions in \Cref{lem:Galois-descent-F-general}.
    Then the conclusion follows from \Cref{lem:Galois-descent-F-general} and \Cref{lem:K-theory-supported-sheaf}.
\end{proof}

We will use the following lemma.

\begin{lemma} \label{lem:Milnor-square-finite-extension}
    Let \(R\) be an integral domain and let \(R'\) be a finite extension of \(R\).
    Then there exists an intermediate ring \(R \subseteq B \subseteq R'\) which is finite free over \(R\) and satisfies \(aR' \subseteq B\) for some \(0 \neq a \in R\).
    Moreover, we obtain a Milnor square
    \begin{equation*}
        \begin{tikzcd}
            B \arrow[r, hook] \arrow[d, two heads] & R' \arrow[d, two heads] \\
            B/aR' \arrow[r, hook] & R'/aR'
        \end{tikzcd}
    \end{equation*}
    of discrete rings.
\end{lemma}

\begin{proof}
    Since \(R \hookrightarrow R'\) is injective, \(R' \otimes_R \Frac(R)\) contains \(\Frac(R)\) as a subring and is a non-zero finite-dimensional \(\Frac(R)\)-vector space.
    So we can choose \(1, t_2, \dots, t_n \in R'\) whose images in \(R' \otimes_R \Frac(R)\) form a basis over \(\Frac(R)\).
    Let \(M \subseteq R'\) be the \(R\)-submodule generated by \(1, t_2, \dots, t_n\).
    Then \(M\) is finite free over \(R\) with a basis \(1, t_2, \dots, t_n\) and \(R'/M\) is a finitely generated torsion \(R\)-module.
    We can choose a non-zero \(b \in R\) such that \(bR' \subseteq M\).
    Set an \(R\)-submodule
    \begin{equation*}
        B \defeq R + bM = R + \sum_{j=2}^n Rbt_j \subseteq R'
    \end{equation*}
    which is isomorphic to the finite free \(R\)-module \(R \oplus \bigoplus_{j = 2}^n Rbt_j\).
    Moreover, we have \((bM)^2 \subseteq b^2R' \subseteq bM\) and hence \(B\) is a \(R\)-subalgebra of \(R'\).
    Taking \(a \defeq b^2 \in R\), we can conclude that \(aR' \subseteq B\).

    Since \(aR'\) is an ideal of \(B\), we have that \(aR' \cap B = aR'\) and the canonical morphism \(B/aR' \to R'/aR'\) is injective.
    The inverse image of \(B/aR'\) under the surjection \(R' \twoheadrightarrow R'/aR'\) is \(B\). Then \(B\) is isomorphic to the fiber product \(B/aR' \times_{R'/aR'} R'\) and we obtain the Milnor square.
\end{proof}

Then we can show the Galois descent of rational \(\K\)-theory with support as stated in \cite{openai2026Positivity}*{Theorem 3.1}.

\begin{theorem} \label{theo:Galois-descent-general}
    Keep the notation in \Cref{const:K-theory-supported-functor}.
    Let \(\Gamma\) be a finite \(A\)-algebra with an action of a finite group \(G\) over \(A\).
    Suppose that \(\Spec(\Gamma) \to \Spec(A)\) is surjective and that \(G\) acts transitively on geometric fibers of \(\Spec(\Gamma) \to \Spec(A)\).
    Then the extension of scalars induces an isomorphism
    \begin{equation*}
        \K^{J}(H)_{\setQ} = F_H(A) \xrightarrow{\cong} F_H(\Gamma)^{hG} = \parenlr{\K^{J}(H \otimes^L_A \Gamma)_{\setQ}}^{hG}
    \end{equation*}
    in \(\mcalD(\setQ)\).
\end{theorem}

\begin{proof}
    For each discrete finite \(A\)-algebra \(R\), the \(G\)-invariant morphism \(R \to R \otimes_A \Gamma\) induces a morphism
    \begin{equation*}
        u_R \colon F_H(R) \to F_H(R \otimes_A \Gamma)^{hG}
    \end{equation*}
    in \(\mcalD(\setQ)\), where the \(G\)-action on \(F_H(R \otimes_A \Gamma)\) is induced from the extension of scalars along the automorphism \(\id_R \otimes g\) on \(R \otimes_A \Gamma\) for each \(g \in G\).
    Since \(F_H\) is truncating (\Cref{prop:K-theory-supported-properties}) and \(\pi_0(R \otimes^L_A \Gamma) \cong R \otimes_A \Gamma\), we have a natural \(G\)-equivariant isomorphism \(F_H(R \otimes^L_A \Gamma) \cong F_H(R \otimes_A \Gamma)\) in \(\mcalD(\setQ)\).
    Since this functor \(R \mapsto F_H(R \otimes^L_A \Gamma)\) is equivalent to \(F_{H \otimes^L_A \Gamma}\), the morphism \(u_R\) defines a natural transformation
    \begin{equation} \label{eq:Galois-descent-natural-transformation}
        u \colon F_H(-) \to F_H(- \otimes_A \Gamma)^{hG}
    \end{equation}
    of sheaves on \(\Aff^{\fin}_A\) by \Cref{lem:K-theory-supported-sheaf}.
    Both sheaves satisfy excision for Milnor squares by \Cref{prop:K-theory-supported-properties}, since taking homotopy fixed points preserves limits.

    We prove that \(u_R\) is an isomorphism by induction on \(\dim(R)\), which is finite since \(R\) is a finite algebra over a ring \(A\) of finite Krull dimension.
    This is clear when \(R = 0\).
    Take the cover \(\{Z_i \hookrightarrow \Spec(R)\}_{i = 1}^n\) of \(\Spec(R)\) by the irreducible components \(Z_i\) of \(\Spec(R)\).
    Since both target and source of \(u\) are sheaves on such covers and the intersection of any two distinct irreducible components has dimension strictly less than \(\dim(R)\), we can apply the induction hypothesis and reduce to the case when \(R\) is an integral domain.

    The tensor product \(R' \defeq R \otimes_A \Gamma\) is a finite \(R\)-algebra.
    Since \(\Spec(\Gamma) \to \Spec(A)\) is surjective and \(R\) is reduced, the morphism \(\Spec(R') \to \Spec(R)\) is surjective and \(R \to R'\) is injective.
    The morphism \(f \colon R' \to R' \otimes_A \Gamma\) has a retraction \(r \colon R' \otimes_A \Gamma \to R'\) induced from the multiplication map \(\Gamma \otimes_A \Gamma \to \Gamma\).
    Moreover, the action of \(G\) on \(\Spec(\Gamma)\) induces an action of \(G\) on \(\Spec(R' \otimes_A \Gamma)\) over \(\Spec(R')\) by \(\id_{R'} \otimes g\) for each \(g \in G\).
    Then we have a pullback diagram
    \begin{equation*}
        \begin{tikzcd}
        \Spec(R' \otimes_A \Gamma) \arrow[r] \arrow[d, "f"] & \Spec(\Gamma) \arrow[d] \\
        \Spec(R') \arrow[r]                              & \Spec(A)                    
        \end{tikzcd}
    \end{equation*}
    whose upper horizontal morphism is \(G\)-equivariant.
    So the action of \(G\) on \(\Spec(R' \otimes_A \Gamma)\) is transitive on geometric fibers of \(\Spec(R'\otimes_A \Gamma) \to \Spec(R')\) since so is the action of \(G\) on \(\Spec(\Gamma)\) over \(\Spec(A)\).
    By \Cref{lem:Galois-descent-F}, the morphism \(u_{R'}\) is an isomorphism in \(\mcalD(\setQ)\).

    For the finite extension \(R \hookrightarrow R'\), we can choose an intermediate ring \(R \subseteq B \subseteq R'\) which is finite free over \(R\) and satisfies \(aR' \subseteq B\) for some \(0 \neq a \in R\) by \Cref{lem:Milnor-square-finite-extension}.
    If \(a\) is a unit in \(R\), then \(B/aR'\) and \(R'/aR'\) are zero. Otherwise, we have \(\dim(R/aR) < \dim(R)\).
    Then \(\dim(B/aR')\) and \(\dim(R'/aR')\) are strictly less than \(\dim(R)\) and thus \(u_{B/aR'}\) and \(u_{R'/aR'}\) are isomorphisms in \(\mcalD(\setQ)\).
    Moreover, the excision for the Milnor square \(B \cong R' \times_{R'/aR'} (B/aR')\) shows that \(u_B\) is an isomorphism in \(\mcalD(\setQ)\).

    Finally, let \(\iota \colon R \hookrightarrow B\) be the inclusion and let \(\iota_{\Gamma} \colon R \otimes_A \Gamma \to B \otimes_A \Gamma\) be the base change, which is \(G\)-equivariant.
    Combining the commutativity of \((-)^{hG}\) and \(\pi_i(-)\) in \eqref{eq:homotopy-hG}, we have a diagram
    \begin{equation} \label{eq:retraction-F}
        \begin{tikzcd}
        {F_{H, i}(R)} \arrow[d, "\iota^*"'] \arrow[r, "H_i(u_R)"]                     & {F_{H, i}(R \otimes_A \Gamma)^{G}} \arrow[d, "\iota_{\Gamma}^*"]    \\
        {F_{H, i}(B)} \arrow[d, "\iota_*"'] \arrow[r, "H_i(u_B)"] \arrow[r, "\cong"'] & {F_{H, i}(B \otimes_A \Gamma)^{G}} \arrow[d, "{\iota_{\Gamma, *}}"] \\
        {F_{H, i}(R)} \arrow[r, "H_i(u_R)"]                                           & {F_{H, i}(R \otimes_A \Gamma)^{G}}                                 
        \end{tikzcd}
    \end{equation}
    of \(\setQ\)-vector spaces for each \(i \in \setZ\), where the vertical morphisms are induced from the restriction and extension of scalars along \(\iota\) and \(\iota_{\Gamma}\): since \(B\) is finite free over \(R\), the pushforward functor preserves perfect complexes.
    The upper square is commutative by the naturality of \(u_R\).
    Since \(B\) is flat over \(R\), any \(P \in \Perf^{J}(H \otimes^L_A B)\) satisfies \(P \otimes^L_B (B \otimes_A \Gamma) \cong P \otimes^L_B (B \otimes^L_R (R \otimes_A \Gamma)) \cong P \otimes^L_R (R \otimes_A \Gamma)\).
    This gives the commutativity of the lower square.

    The composition \(\iota_* \iota^*\) of the left vertical morphisms is induced from the functor \(P \mapsto P \otimes^L_R B\).
    Applying \Cref{lem:K-theory-supported-ring-homomorphism} for \(A = R\), \(S = H \otimes^L_A R\), and \(E = \K(-)_\setQ\), we have a ring homomorphism
    \begin{equation} \label{eq:ringhom-pullback-pushforward}
        \K_0(R) \to \End_{\setZ}(\pi_i(\K(\Perf^{J}(H \otimes^L_A R))_{\setQ})) = \End_{\setZ}(F_{H, i}(R)); \quad [L] \mapsto \pi_i(\K(- \otimes^L_R L)_{\setQ}).
    \end{equation}
    Since \([B] = \rank_R(B) \cdot [R]\), the endomorphism \(\iota_* \iota^*\) on \(F_{H,i}(R)\) is equal to the multiplication by \(\rank_R(B)\).
    Since the endomorphism \(\iota_{\Gamma, *} \iota_{\Gamma}^*\) is induced from the functor \(Q \mapsto Q \otimes^L_{R \otimes_A \Gamma} (B \otimes_A \Gamma) \cong Q \otimes_R B\), the same argument shows that it is equivalent to the multiplication by \(\rank_R(B)\).

    On \(\setQ\)-vector spaces, multiplication by \(\rank_R(B)\) is invertible. Therefore, the first horizontal morphism \(H_i(u_R)\) of \eqref{eq:retraction-F} is a retract of an isomorphism \(H_i(u_B)\). Thus \(H_i(u_R)\) becomes an isomorphism.
    By induction and taking \(A\) as \(R\), we have the desired isomorphism.
\end{proof}

\begin{theorem} \label{prop:K-theory-supported-Galois}
    Let \((A, \Gamma, \underline{x})\) be a generically Galois setup in \Cref{def:setup} and let \(H\) be a connective \(\setE_1\)-\(A\)-algebra.
    Then the restriction of scalars along the inclusion \(f \colon A \hookrightarrow \Gamma\) induces a morphism \(f_* \colon F_H(\Gamma) \to F_H(A)\) in \(\mcalD(\setQ)\) and satisfies
    \begin{equation*}
        f_*f^*(y) = \rank_A(\Gamma) \cdot y \in F_{H, i}(A) \quad \text{and} \quad f^*f_*(x) = \sum_{g \in G} g^*(x) \in F_{H, i}(\Gamma)
    \end{equation*} 
    for any \(x \in F_{H, i}(\Gamma)\), any \(y \in F_{H, i}(A)\), and for any \(i \in \setZ\), where \(g^*\) is the automorphism of \(F_H(\Gamma)\) induced from the action of \(g \in G\) on \(\Gamma\).
\end{theorem}

\begin{proof}
    Since \(A\) is regular local, the finite \(A\)-module \(\Gamma\) is perfect and so is the base change \(\Gamma \otimes^L_A H\) as a left and as a right \(H\)-module.
    Therefore, the restriction of scalars along \(f \colon A \hookrightarrow \Gamma\) induces a functor \(\Perf^{\mfrakm_A}(\Gamma \otimes^L_A H) \to \Perf^{\mfrakm_A}(H)\) and hence a morphism \(f_* \colon F_H(\Gamma) \to F_H(A)\) in \(\mcalD(\setQ)\).

    We next show the first equality.
    For any \(M \in \Perf(H)\), we have an isomorphism \(M \otimes^L_A \Gamma \xrightarrow{\cong} f_*f^*(M)\) in \(\Perf(H)\).
    Take the minimal free resolution \(F_{\bullet} \defeq 0 \to A^{a_d} \to \cdots \to A^{a_0} \to 0\) of \(\Gamma\) as an \(A\)-module.
    Since \(\K_0(A)\) is isomorphic to the Grothendieck group of the category of perfect \(A\)-complexes, the equality \([\Gamma] = \sum_{i=0}^d (-1)^i [A^{a_i}] = \rank_A(\Gamma) \cdot [A]\) holds in \(\K_0(A)\).
    As in the argument around \eqref{eq:ringhom-pullback-pushforward}, applying \Cref{lem:K-theory-supported-ring-homomorphism} gives a ring homomorphism
    \begin{equation*}
        \K_0(A) \to \End_{\setZ}(\pi_i(\K(\Perf^{\mfrakm_A}(H))_{\setQ})) = \End_{\setZ}(F_{H, i}(A)); \quad [L] \mapsto \pi_i(\K(- \otimes^L_A L)_{\setQ}).
    \end{equation*}
    Since the equality \([\Gamma] = \rank_A(\Gamma) \cdot [A]\) holds and the induced functor \(- \otimes^L_A \Gamma\) is equivalent to \(f_*f^*\) on \(F_{H}(A)\), we have the first equality \(f_*f^*(y) = \rank_A(\Gamma) \cdot y\) for any \(y \in F_{H, i}(A)\).

    Next, we show the second equality.
    To use \Cref{theo:Galois-descent-general}, we check the following.

    \begin{claim} \label{claim:Galois-action-transitive}
        The morphism \(\Spec(\Gamma) \to \Spec(A)\) is surjective and the \(G\)-action on \(\Spec(\Gamma)\) over \(\Spec(A)\) is transitive on geometric fibers.
    \end{claim}

    \begin{claimproof}
        The surjectivity follows from the finite extension \(A \hookrightarrow \Gamma\).

        Fix any geometric point \(\Spec(\kappa) \to \Spec(A)\).
        Since \(A\) is normal and \(\Gamma\) is finite over \(A\), the equality \(\Frac(\Gamma)^G = \Frac(A)\) shows \(\Gamma^{G} = A\) and \(\rank_A(\Gamma) = \abs{G}\).
        Fix a finite set of generators \(t_1, \dots, t_m\) of \(\Gamma\) as an \(A\)-module and set a polynomial
        \begin{equation*}
            N(X_1, \dots, X_m) \defeq \prod_{g \in G} \parenlr{\sum_{j=1}^m g(t_j) X_j} \in A[X_1, \dots, X_m].
        \end{equation*}
        Assume that there exists a non-empty proper subset \(U \subsetneq \Spec(\Gamma \otimes_A \kappa)\) of the fiber which is stable under the \(G\)-action.
        Since \(\Gamma \otimes_A \kappa\) is Artinian, this \(U\) must be clopen and hence there exists a unique non-zero idempotent \(e \in \Gamma \otimes_A \kappa\) such that \(U = D(e) \subsetneq \Spec(\Gamma \otimes_A \kappa)\).
        Since \(U\) is stable under the \(G\)-action, we have \(g(e) = e\) for any \(g \in G\).
        Writing \(e = \sum_{j=1}^m a_j(t_j \otimes 1) \in \Gamma \otimes_A \kappa\) for some \(a_j \in \kappa\), the image of \(N(a_1, \dots, a_m) \in \kappa\) in \(\Gamma \otimes_A \kappa\) gives us
        \begin{equation*}
            N(a_1, \dots, a_m) = \prod_{g \in G} \parenlr{\sum_{j=1}^m g(t_j) a_j} = \prod_{g \in G} g(e) = e^{\abs{G}} = e \in \Gamma \otimes_A \kappa.
        \end{equation*}
        Since \(N(a_1, \dots, a_m)\) is an element of \(\kappa\), this implies that \(e\) is a unit in \(\Gamma \otimes_A \kappa\), which contradicts the assumption that \(U = D(e) \subsetneq \Spec(\Gamma \otimes_A \kappa)\).
        Therefore, the action of \(G\) on \(\Spec(\Gamma)\) over \(\Spec(A)\) is transitive on geometric fibers of \(f\), which proves the claim.
    \end{claimproof}

    Using \Cref{theo:Galois-descent-general} for \(\Spec(\Gamma) \to \Spec(A)\) and the computation of homotopy groups of homotopy fixed points \eqref{eq:homotopy-hG}, the pullback \(f^* \colon F_H(A) \to F_H(\Gamma)\) induces an isomorphism
    \begin{equation*}
        F_{H,i}(A) \xrightarrow{\cong} (F_{H, i}(\Gamma))^G
    \end{equation*}
    of \(\setQ\)-vector spaces.

    For any \(x \in F_{H, i}(\Gamma)\), set \(\overline{x} \defeq \abs{G}^{-1} \sum_{g \in G} g^*(x)\) in \(F_{H, i}(\Gamma)\).
    Since \(\overline{x}\) is \(G\)-invariant, there exists a unique element \(y \in F_{H, i}(A)\) such that \(f^*(y) = \overline{x}\) in \(F_{H, i}(\Gamma)\).
    On the other hand, since \(g \in G\) is an automorphism of \(\Gamma\) over \(A\), we have \(f_*g^* = f_* (g^{-1})_* = (g^{-1} \circ f)_* = f_*\) on \(F_{H, i}(\Gamma) \to F_{H, i}(A)\).

    Using these formulae, we have
    \begin{align*}
        f^*f_*(\overline{x}) & = \frac{1}{\abs{G}} \cdot f^*\parenlr{\sum_{g \in G} f_*g^*(x)} = f^*f_*(x) \quad \text{and} \\
        f^*f_*(\overline{x}) & = f^*f_*f^*(y) = f^*\parenlr{\abs{G} \cdot y} = \abs{G} \cdot \overline{x} = \sum_{g \in G} g^*(x)
    \end{align*}
    in \(F_{H, i}(\Gamma)\) as desired.
    \qedhere

\end{proof}

In conclusion, we have the following corollary which will be used in \Cref{sec:euler-comparison}.

\begin{corollary} \label{lem:Euler-characteristic-equal}
    Let \((A, \Gamma, \underline{x})\) be a generically Galois setup in \Cref{def:setup} and let \(H\) be a connective \(\setE_1\)-\(A\)-algebra.
    Write \(f \colon A \hookrightarrow \Gamma\) for the canonical inclusion and fix \(i \in \setZ\).
    For any abelian group \(W\), any \(G\)-invariant group homomorphism \(F_{H, i}(\Gamma) \to W\) is uniquely determined by its restriction to \(f^*(F_{H, i}(A)) \subseteq F_{H, i}(\Gamma)\).
    Here, the \(G\)-action on \(F_{H, i}(\Gamma)\) is induced from the base change along the \(G\)-action on \(\Gamma\) over \(A\).
\end{corollary}

\begin{proof}
    Take a \(G\)-invariant group homomorphism \(\phi \colon F_{H, i}(\Gamma) \to W\).
    By \Cref{prop:K-theory-supported-Galois} and \(G\)-invariance, any \(x \in F_{H, i}(\Gamma)\) satisfies the equality
    \begin{equation*}
        \phi(x) = \phi\parenlr{\sum_{g \in G} g^*\parenlr{\frac{x}{\abs{G}}}} = \phi\parenlr{f^*f_*\parenlr{\frac{x}{\abs{G}}}}
    \end{equation*}
    in \(W\) since \(F_{H, i}(\Gamma)\) is a \(\setQ\)-vector space.
    This shows that \(\phi\) is uniquely determined by its restriction to \(f^*(F_{H, i}(A))\) since \(f_*(x)\) belongs to \(F_{H, i}(A)\).
\end{proof}

\section{Comparison of Euler characteristics} \label{sec:euler-comparison}

In this section, we compare the Euler characteristics defined by ordinary length and by normalized length after base change.
To apply the transfer identities established in \Cref{section:rational-K-theory}, we first give a derived Morita description of the category of asymptotic sequences of complexes.

\subsection{Derived Morita equivalence for the category of sequences}

We start with the following definitions of categories of sequences of complexes and their asymptotic analogues.
We then proceed to establish an equivalence between these categories and the categories of perfect complexes of certain connective \(\setE_1\)-algebras.

\begin{definition} \label{def:category-of-sequences}
    Let \(A\) be a discrete ring and let \(\{s_n\}_{n \geq 0}\) be a sequence of positive integers.
    In the following definitions, we sometimes omit the subscript \(\{s_n\}\) when it is clear from the context.
    \begin{itemize}
        \item Let \(\mcalS(A) = \mcalS_{\{s_n\}}(A) \subseteq \prod_{n \geq 0} \mcalD(A)\) be the thick full subcategory generated by the objects \((A^{a_n})_{n \geq 0}\) satisfying \(a_n = \bigO(s_n)\), namely, the smallest full stable subcategory closed under retracts and containing the objects \((A^{a_n})_{n \geq 0}\) satisfying \(a_n = \bigO(s_n)\).
        We call \(\mcalS_{\{s_n\}}(A)\) the \emph{category of sequences of \(A\)-complexes (with growth \(\{s_n\}\))}.
        \item Let \(\mcalN(A) = \mcalN_{\{s_n\}}(A) \subseteq \prod_{n \geq 0} \mcalD(A)\) be the thick full subcategory generated by the objects \((A^{a_n})_{n \geq 0}\) satisfying \(a_n = o(s_n)\).
        We call \(\mcalN_{\{s_n\}}(A)\) the \emph{category of negligible sequences of \(A\)-complexes (with growth \(\{s_n\}\))}.
        \item Let \(\mcalP(A) = \mcalP_{\{s_n\}}(A) \defeq (\mcalS_{\{s_n\}}(A)/\mcalN_{\{s_n\}}(A))^{\natural}\) be the idempotent completion of the Verdier quotient \(\mcalS_{\{s_n\}}(A)/\mcalN_{\{s_n\}}(A)\).
        We call \(\mcalP_{\{s_n\}}(A)\) the \emph{category of asymptotic sequences of \(A\)-complexes (with growth \(\{s_n\}\))}.
    \end{itemize}
    Write \(q_A \colon \mcalS_{\{s_n\}}(A) \to \mcalP_{\{s_n\}}(A)\) for the quotient functor.
    The first two categories are by construction \(A\)-linear \(\infty\)-categories under the componentwise \(A\)-linear structure on \(\prod_{n \geq 0} \mcalD(A)\).
    Hence, the third category \(\mcalP_{\{s_n\}}(A)\) is also \(A\)-linear and the quotient functor \(q_A\) is \(A\)-linear.
\end{definition}

\begin{definition} \label{def:category-of-sequences-supported}
    In the situation of \Cref{def:category-of-sequences}, for each finitely generated ideal \(J = (x_1, \dots, x_r)\) of \(A\), we define full subcategories
    \begin{align*}
        \mcalS^J(A) = \mcalS_{\{s_n\}}^J(A) & \defeq \set{M \in \mcalS_{\{s_n\}}(A)}{x_i^{v} \id_M \simeq 0 \text{ for some } v \geq 1 \text{ and for all } i = 1, \dots, r}, \\
        \mcalN^J(A) = \mcalN_{\{s_n\}}^J(A) & \defeq \mcalS^J_{\{s_n\}}(A) \cap \mcalN_{\{s_n\}}(A), \\
        \mcalP^J(A) = \mcalP_{\{s_n\}}^J(A) & \defeq \set{X \in \mcalP_{\{s_n\}}(A)}{x_i^{v} \id_X \simeq 0 \text{ for some } v \geq 1 \text{ and for all } i = 1, \dots, r}.
    \end{align*}
    Restriction of \(q_A\) defines an exact functor \(q_A \colon \mcalS_{\{s_n\}}^J(A) \to \mcalP_{\{s_n\}}^J(A)\).
\end{definition}

\begin{lemma} \label{lem:category-of-sequences-representable}
    In the situation of \Cref{def:category-of-sequences}, any object of \(\mcalS(A)\) is a retract of an object \(M = (M_n)_{n \geq 0}\) in \(\prod_{n \geq 0} \mcalD(A)\) satisfying the following conditions:
    \begin{enumerate}
        \item There are an integer \(k > 0\) and sequences of nonnegative integers \(\{a_{n, i}\}_{n \geq 0}\) for \(i = -k, \dots, 0, \dots, k\) satisfying that \(a_{n, i} = \bigO(s_n)\) for each \(i\).
        \item For each \(n \geq 0\), the object \(M_n\) is represented by a complex of finite free \(A\)-modules
        \begin{equation*}
            0 \to A^{a_{n, k}} \to \dots \to A^{a_{n, 0}} \to \dots \to A^{a_{n, -k}} \to 0.
        \end{equation*}
    \end{enumerate}
    Similarly, any object of \(\mcalN(A)\) is a retract of an object \(M = (M_n)_{n \geq 0}\) in \(\prod_{n \geq 0} \mcalD(A)\) satisfying the above conditions with \(a_{n, i} = o(s_n)\) for each \(i\).
    Moreover, \(\mcalS(A) = \thick((A^{s_n})_{n \geq 0})\) in \(\prod_{n \geq 0} \mcalD(A)\), and \(\mcalP(A) = \thick(q_A((A^{s_n})_{n \geq 0}))\) in \(\mcalP(A)\) hold.
    These objects \((A^{s_n})_{n \geq 0}\) and \(q_A((A^{s_n})_{n \geq 0})\) are generators of the categories \(\mcalS(A)\) and \(\mcalP(A)\) in the sense of \cite{land2019Ktheory}*{Definition 1.8}.
\end{lemma}

\begin{proof}
    Since \(\mcalS(A)\) is the thick subcategory generated by the objects \((A^{a_n})_{n \geq 0}\) satisfying \(a_n = \bigO(s_n)\), any object of \(\mcalS(A)\) is a retract of an object \(M = (M_n)_{n \geq 0}\) in \(\prod_{n \geq 0} \mcalD(A)\) which is obtained from the objects \((A^{a_n})_{n \geq 0}\) by finite direct sums, shifts, and cofibers.
    This shows the first assertion and the second assertion follows from the definition of \(\mcalN(A)\).

    For the last assertion, we set \(E \defeq (A^{s_n})_{n \geq 0} \in \mcalS(A)\).
    For any \((A^{a_n})_{n \geq 0}\) in \(\mcalS(A)\) with \(a_n = \bigO(s_n)\), there exists an integer \(k > 0\) such that \(a_n \leq k s_n\) for all \(n \geq 0\).
    Then the standard coordinate inclusions \(A^{a_n} \hookrightarrow A^{k s_n}\) are split and hence \((A^{a_n})_{n \geq 0}\) is a retract of \(E^{\oplus k}\) in \(\mcalS(A)\).
    Since \(\mcalS(A)\) is the thick subcategory generated by the objects \((A^{a_n})_{n \geq 0}\) with \(a_n = \bigO(s_n)\), we conclude that \(\mcalS(A) \simeq \thick(E)\) and \(\mcalP(A) \simeq \thick(q_A(E))\).
\end{proof}

The following lemma can be proved by tracing their hom-sets in the homotopy categories. However, we will give a proof using the \(\infty\)-categorical language for more clarity and conciseness.

\begin{lemma} \label{lem:category-of-sequences-supported-properties}
    For each finitely generated ideal \(J = (x_1, \dots, x_r)\) of \(A\), the subcategories \(\mcalS^J(A)\), \(\mcalN^J(A)\), and \(\mcalP^J(A)\) are stable and closed under retracts in \(\mcalS(A)\), \(\mcalN(A)\), and \(\mcalP(A)\), respectively.
    The quotient functor \(q_A \colon \mcalS(A) \to \mcalP(A)\) induces an equivalence
    \begin{equation*}
        (\mcalS^J(A)/\mcalN^J(A))^{\natural} \xrightarrow{\cong} \mcalP^J(A)
    \end{equation*}
    of stable \(\infty\)-categories.
\end{lemma}

\begin{proof}
    Tensoring the exact sequence
    \begin{equation*}
        \mcalN(A) \to \mcalS(A) \xrightarrow{q_A} \mcalP(A)
    \end{equation*}
    in \(\Mod_{\Perf(A)}(\Cat_{\infty}^{\perf})\) with \(\Perf^J(A)\) preserves exactness.
    By \Cref{lem:supported-subcategory}, the resulting exact sequence is equivalent to the exact sequence
    \begin{equation*}
        \mcalN^J(A) \to \mcalS^J(A) \xrightarrow{q_A} \mcalP^J(A)
    \end{equation*}
    in \(\Mod_{\Perf(A)}(\Cat_{\infty}^{\perf})\).
\end{proof}

\begin{construction} \label{const:category-of-sequences-supported-algebra}
    Let \(A\) be a discrete ring, let \(J = (x_1, \dots, x_r)\) be a finitely generated ideal of \(A\), and let \(\{s_n\}_{n \geq 0}\) be a sequence of positive integers.
    Set \(E \defeq (A^{s_n})_{n \geq 0}\) in \(\mcalS_{\{s_n\}}(A)\) and define the endomorphism \(\setE_1\)-algebra over \(A\) by
    \begin{equation*}
        H \defeq \mapspt_{\mcalP_{\{s_n\}}(A)}(q_A(E), q_A(E)) \in \Alg_{\setE_1}(\mcalD(A)).
    \end{equation*}
\end{construction}

\begin{lemma} \label{prop:category-of-sequences-adjoints}
    Keep the notation in \Cref{const:category-of-sequences-supported-algebra} and let \(f \colon A \to \Gamma\) be a morphism of discrete rings.
    The base change functor along \(f\) induces functors \(f^* \colon \mcalS(A) \to \mcalS(\Gamma)\), \(f^* \colon \mcalN(A) \to \mcalN(\Gamma)\), and \(f^* \colon \mcalP(A) \to \mcalP(\Gamma)\) and they restrict to the supported subcategories.

    If further we assume that \(A\) is a noetherian local ring and \(\Gamma\) is perfect as an \(A\)-complex, then the restriction of scalars along \(f\) induces functors \(f_* \colon \mcalS(\Gamma) \to \mcalS(A)\) and \(f_* \colon \mcalN(\Gamma) \to \mcalN(A)\) and \(f_* \colon \mcalP(\Gamma) \to \mcalP(A)\) and they restrict to the supported subcategories.
    In this case, \(f^*\) and \(f_*\) form an adjoint pair \((f^*, f_*)\).
\end{lemma}

\begin{proof}
    Since the base change functor \(- \otimes^L_A \Gamma\) sends \(E = (A^{s_n})_{n \geq 0} \in \mcalS(A)\) to \((\Gamma^{s_n})_{n \geq 0} \in \mcalS(\Gamma)\), the base change functor along \(f\) induces a functor \(f^* \colon \mcalS(A) \to \mcalS(\Gamma)\) by \Cref{lem:category-of-sequences-representable}.
    Since \(f^*\) also sends \(\mcalN(A)\) to \(\mcalN(\Gamma)\), we obtain a functor \(f^* \colon \mcalP(A) \to \mcalP(\Gamma)\) by taking the idempotent completion of the induced functor \(\mcalS(A)/\mcalN(A) \to \mcalS(\Gamma)/\mcalN(\Gamma)\).

    If \(\Gamma\) is perfect as an \(A\)-complex, then \(\Gamma\) is isomorphic to a bounded complex of finite free \(A\)-modules and hence the restriction of scalars along \(f\) preserves the conditions in \Cref{lem:category-of-sequences-representable}. So \(f_* \colon \mcalS(\Gamma) \to \mcalS(A)\) is well-defined. The same argument shows that \(f_* \colon \mcalN(\Gamma) \to \mcalN(A)\) is well-defined and hence so is \(f_* \colon \mcalP(\Gamma) \to \mcalP(A)\).
    The supported conditions are also preserved by the base change and the restriction of scalars.
    
    The unit and counit of the componentwise adjunction descend to the Verdier quotients and extend to their idempotent completions. Since the triangle identities are preserved under these operations, we obtain the desired adjoint pair \((f^*, f_*)\).
\end{proof}

We now give a version of \cite{openai2026Positivity}*{Lemma~4.6} in the setting of stable \(\infty\)-categories.
Using the derived Morita theory of Schwede--Shipley \cite{schwede2003Stable}, we identify the category of asymptotic sequences of complexes with the category of perfect modules over the endomorphism algebra \(H\).

\begin{theorem} \label{prop:category-of-sequences-derived-Morita}
    Keep the notation in \Cref{const:category-of-sequences-supported-algebra} and let \(f \colon A \to \Gamma\) be a morphism of discrete rings such that \(\Gamma\) is perfect as an \(A\)-complex.
    Then the following assertions hold:
    \begin{enumerate}
        \item The \(\setE_1\)-\(A\)-algebra \(H\) is connective.
        \item There exist natural \(A\)-linear equivalences
        \begin{equation*}
            \mcalP_{\{s_n\}}(\Gamma) \xrightarrow{\simeq} \Perf(H \otimes^L_A \Gamma) \quad \text{and} \quad \mcalP^J_{\{s_n\}}(\Gamma) \xrightarrow{\simeq} \Perf^J(H \otimes^L_A \Gamma)
        \end{equation*}
        of stable \(\infty\)-categories.
        These equivalences are natural in \(\Gamma\) with respect to the base change functor \(f^*\) and, whenever the adjoint pair \((f^*, f_*)\) exists by \Cref{prop:category-of-sequences-adjoints}, they are also natural with respect to the restriction of scalars functor \(f_*\).
    \end{enumerate}
\end{theorem}

\begin{proof}
    (1): Since \(\mcalS(A)\) is a full subcategory of \(\prod_{n \geq 0} \mcalD(A)\), we have natural isomorphisms
    \begin{equation} \label{eq:algebra-of-endomorphisms}
        R \defeq \mapspt_{\mcalS(A)}(E, E) \cong \prod_{n \geq 0} \mapspt_{\mcalD(A)}(A^{s_n}, A^{s_n}) \cong \prod_{n \geq 0} M_{s_n}(A)
    \end{equation}
    of \(\setE_1\)-\(A\)-algebras, where \(M_{s_n}(A)\) is the noncommutative \(A\)-algebra of \(s_n \times s_n\) matrices over \(A\). In particular, \(\mapspt_{\mcalS(A)}(E, E)\) is discrete.
    Since \(\mcalS(A)\) admits a generator \(E\) by \Cref{lem:category-of-sequences-representable}, the Schwede--Shipley theorem (\cite{schwede2003Stable}) shows that there exists an \(A\)-linear equivalence
    \begin{equation} \label{eq:category-of-sequences-Perf}
        \mcalS(A) \xrightarrow{\simeq} \Perf(R); \quad M \mapsto \mapspt_{\mcalS(A)}(E, M)
    \end{equation}
    of stable \(\infty\)-categories by \cite{land2019Ktheory}*{Lemma 1.10 and Remark 1.18} and \cite{lurie2017Higher}*{Theorem 7.1.2.1}.

    Write the image of \((A^{a_n})_{n \geq 0} \in \mcalS(A)\) under the equivalence \eqref{eq:category-of-sequences-Perf} as \(P_a \defeq \mapspt_{\mcalS(A)}(E, (A^{a_n})_{n \geq 0})\) in \(\Perf(R)\).
    As in the proof of \Cref{lem:category-of-sequences-representable}, \(P_a\) is a retract of a finite free \(R\)-module and hence \(P_a\) is a finitely generated projective \(R\)-module.
    The full subcategory \(\mcalN(A) \subseteq \mcalS(A)\) corresponds to the thick subcategory of \(\Perf(R)\) generated by the objects \(P_a\) with \(a_n = o(s_n)\).
    
    Set the full subcategory
    \begin{equation*}
        \mcalM \defeq \set{M \in \mcalD(R)}{\mapspt_{\mcalD(R)}(P_a, M) \simeq 0 \text{ for all } a_n = o(s_n)} \subseteq \mcalD(R).
    \end{equation*}
    This is the full subcategory of \(\mcalD(R)\) consisting of objects which are local with respect to morphisms \(P_a[k] \to 0\) in \(\mcalD(R)\) for all \(k \in \setZ\) and sequences \(\{a_n\}_{n \geq 0}\) with \(a_n = o(s_n)\).
    Therefore, we obtain a left adjoint functor \(L \colon \mcalD(R) \to \mcalM\) of the inclusion \(\mcalM \hookrightarrow \mcalD(R)\) by \cite{lurie2009Higher}*{Proposition 5.5.4.15}.
    Moreover, using \cite{lurie2009Higher}*{Proposition 5.5.4.20}, we can identify \(\mcalM\) with the Verdier quotient \(\mcalD(R)/\Ind(\thick(\set{P_a}{a_n = o(s_n)}))\) through the localization functor \(L\).
    So the equivalence \eqref{eq:category-of-sequences-Perf} induces an equivalence
    \begin{equation*}
        \Ind(\mcalP(A)) \simeq \Ind(\mcalS(A))/\Ind(\mcalN(A)) \simeq \mcalD(R)/\Ind(\thick(\set{P_a}{a_n = o(s_n)})) \simeq \mcalM,
    \end{equation*}
    where the first equivalence follows from \cite{blumberg2013Universal}*{Definition 5.12 and Proposition 5.13}.
    Taking their compact objects, we obtain an equivalence
    \begin{equation} \label{eq:category-of-sequences-Perf-quotient}
        \mcalP(A) \simeq (\Ind(\mcalP(A)))^{\omega} \simeq (\Perf(R)/\thick(\set{P_a}{a_n = o(s_n)}))^{\natural} \xrightarrow{\simeq} \mcalM^{\omega}
    \end{equation}
    of stable \(\infty\)-categories by \cite{blumberg2013Universal}*{Lemma 2.20}, where \((-)^{\omega}\) is the full subcategory of compact objects.
    This equivalence \eqref{eq:category-of-sequences-Perf-quotient} sends \(q_A(E) \in \mcalP(A)\) to \(L(R) \in \mcalM^{\omega}\).
    Therefore, we have an isomorphism
    \begin{equation*}
        H \cong \mapspt_{\mcalM}(L(R), L(R)) \cong \mapspt_{\mcalD(R)}(R, L(R)) \cong L(R)
    \end{equation*}
    as \(A\)-modules.

    Since \(P_a\) is projective over \(R\), we have
    \begin{equation*}
        \pi_i(\mapspt_{\mcalD(R)}(P_a, M)) \cong \Hom_{\mcalD^{\heartsuit}(R)}(P_a, \pi_i(M))
    \end{equation*}
    for all \(i \in \setZ\) and \(M \in \mcalD(R)\).
    Therefore, \(M \in \mcalD(R)\) belongs to \(\mcalM\) if and only if \(\pi_i(M) \in \mcalM \cap \mcalD^{\heartsuit}(R)\) for all \(i \in \setZ\).
    This shows that \(\mcalM_{\geq 0} \defeq \mcalM \cap \mcalD_{\geq 0}(R)\) and \(\mcalM_{\leq 0} \defeq \mcalM \cap \mcalD_{\leq 0}(R)\) form a \(t\)-structure on \(\mcalM\).
    For any \(N \in \mcalM_{\leq -1}\), the adjunction gives
    \begin{equation*}
        \Map_{\mcalM}(L(R), N) \simeq \Map_{\mcalD(R)}(R, N) \simeq 0
    \end{equation*}
    and hence \(L(R) \in \mcalM_{\geq 0}\). This proves the assertion (1).

    (2): Since \(\mcalP(A)\) admits a generator \(q_A(E) = q_A((A^{s_n})_{n \geq 0})\) by \Cref{lem:category-of-sequences-representable}, the same argument around the equivalence \eqref{eq:category-of-sequences-Perf} can be applied to give an \(A\)-linear equivalence
    \begin{equation} \label{eq:category-of-sequences-Perf-quotient-2}
        \mcalP(A) \xrightarrow{\simeq} \Perf(H); \quad X \mapsto \mapspt_{\mcalP(A)}(q_A(E), X)
    \end{equation}
    of stable \(\infty\)-categories.
    
    Set \(E_{\Gamma} \defeq (\Gamma^{s_n})_{n \geq 0} \in \mcalS(\Gamma)\) and set \(H_{\Gamma} \defeq \mapspt_{\mcalP(\Gamma)}(q_{\Gamma}(E_{\Gamma}), q_{\Gamma}(E_{\Gamma}))\) in \(\Alg_{\setE_1}(\mcalD(\Gamma))\).
    Since \(\Gamma\) is perfect as an \(A\)-complex, the isomorphism \eqref{eq:algebra-of-endomorphisms} shows that
    \begin{equation*}
        R_{\Gamma} \defeq \mapspt_{\mcalS(\Gamma)}(E_{\Gamma}, E_{\Gamma}) \cong \prod_{n \geq 0} M_{s_n}(\Gamma) \cong \Gamma \otimes^L_A \parenlr{\prod_{n \geq 0} M_{s_n}(A)} \cong \Gamma \otimes^L_A R
    \end{equation*}
    in \(\Alg_{\setE_1}(\mcalD(\Gamma))\).
    This gives us an \(A\)-linear equivalence
    \begin{equation*}
        \Perf(R) \otimes_{\Perf(A)} \Perf(\Gamma) \xrightarrow{\simeq} \Perf(R_{\Gamma})
    \end{equation*}
    of stable \(\infty\)-categories.
    Under the equivalence \eqref{eq:category-of-sequences-Perf}, we therefore obtain an \(A\)-linear equivalence
    \begin{equation*}
        \mcalS(A) \otimes_{\Perf(A)} \Perf(\Gamma) \xrightarrow{\simeq} \mcalS(\Gamma).
    \end{equation*}
    This equivalence restricts to an equivalence \(\mcalN(A) \otimes_{\Perf(A)} \Perf(\Gamma) \xrightarrow{\simeq} \mcalN(\Gamma)\): Indeed, this functor is fully faithful. Since \(\Perf(\Gamma)\) is thickly generated by \(\Gamma\), the source is also thickly generated by the objects \((A^{a_n})_{n \geq 0} \boxtimes \Gamma\) with \(a_n = \smallo(s_n)\) by \cite{perry2019Noncommutative}*{Lemma 2.7}.
    Their images are \((\Gamma^{a_n})_{n \geq 0}\) with \(a_n = \smallo(s_n)\) in \(\mcalN(\Gamma)\) and hence the functor is essentially surjective.

    Consequently, we have an \(A\)-linear equivalence
    \begin{align*}
        \mcalP(\Gamma) & = (\mcalS(\Gamma)/\mcalN(\Gamma))^{\natural} \xleftarrow{\simeq} \parenlr{(\mcalS(A) \otimes_{\Perf(A)} \Perf(\Gamma))/(\mcalN(A) \otimes_{\Perf(A)} \Perf(\Gamma))}^{\natural} \\
        & \xrightarrow{\simeq} \mcalP(A) \otimes_{\Perf(A)} \Perf(\Gamma) \xrightarrow{\simeq} \Perf(H \otimes^L_A \Gamma)
    \end{align*}
    of stable \(\infty\)-categories.
    This equivalence preserves the generators \(q_{\Gamma}(E_{\Gamma}) \in \mcalP(\Gamma)\) and \(q_A(E) \boxtimes \Gamma \in \mcalP(A) \otimes_{\Perf(A)} \Perf(\Gamma)\).
    Hence the endomorphism \(\setE_1\)-algebra of \(q_{\Gamma}(E_{\Gamma})\) in \(\mcalP(\Gamma)\) is identified with \(H \otimes^L_A \Gamma\) and this functor is given by \(X \mapsto \mapspt_{\mcalP(\Gamma)}(q_{\Gamma}(E_{\Gamma}), X)\) by the K\"unneth formula in \cite{perry2019Noncommutative}*{Lemma 2.10}.
    Under these equivalences, the componentwise extension of scalars along \(A \to \Gamma\) corresponds to extension of scalars along \(H \to H \otimes_A^L \Gamma\).
    This identification is natural in \(\Gamma\), in particular with respect to \(A\)-automorphisms of \(\Gamma\).
    Moreover, whenever the right adjoints in \Cref{prop:category-of-sequences-adjoints} are defined, the corresponding restriction of scalars functors are identified by the uniqueness of right adjoints.

    Finally, since the above equivalence is \(A\)-linear, tensoring with \(\Perf^J(A)\) gives an \(A\)-linear equivalence
    \begin{equation*}
        \mcalP^J(\Gamma) \simeq \Perf(H \otimes^L_A \Gamma) \otimes_{\Perf(A)} \Perf^J(A) \simeq \Perf^J(H \otimes^L_A \Gamma)
    \end{equation*}
    as desired.
\end{proof}

\subsection{Heart of the category of sequences}

In this subsection, we introduce the abelian category of sequences of modules with length \(\bigO(s_n)\) for some sequence \(\{s_n\}_{n \geq 0}\) and its quotient category.
When the base ring is regular local, we identify them with the heart of the category of sequences in terms of \(t\)-structures.
We then apply the results in \Cref{section:rational-K-theory} to the study of length functions.

\begin{notation} \label{notation:category-of-sequences-abelian-group}
    Define the \(\setR\)-vector space \(V\) by
    \begin{equation*}
        V \defeq \ell^{\infty}(\setZ_{\geq 0}, \setR)/c_0(\setZ_{\geq 0}, \setR),
    \end{equation*}
    where \(\ell^{\infty}(\setZ_{\geq 0}, \setR)\) is the abelian group of bounded sequences of real numbers and \(c_0(\setZ_{\geq 0}, \setR)\) is the subgroup of sequences converging to zero.
    We denote by \([(b_n)_{n \geq 0}] \in V\) the equivalence class of a bounded sequence \((b_n)_{n \geq 0}\) of real numbers.
\end{notation}

\begin{definition} \label{def:abelian-category-of-sequences}
    Let \(A\) be a discrete ring, let \(J = (x_1, \dots, x_r)\) be a finitely generated ideal of \(A\), and let \(\{s_n\}_{n \geq 0}\) be a sequence of positive integers.
    Fix an \(A\)-algebra \(\Gamma\) and a length function \(\lambda\) defined on \(J^{\infty}\)-torsion \(\Gamma\)-modules.
    Let us denote by \((\prod_{n \geq 0} \Mod(\Gamma))^J\) the full subcategory of \(\prod_{n \geq 0} \Mod(\Gamma)\) consisting of sequences \((M_n)_{n \geq 0}\) such that there exists an integer \(v \geq 1\) such that \(x_j^v M_n = 0\) for all \(j = 1, \dots, r\) and \(n \geq 0\).
    
    Then we define the abelian categories
    \begin{align*}
        \mcalA_{\lambda}(\Gamma) & \defeq \setlr{M = (M_n)_{n \geq 0} \in \parenlr{\prod_{n \geq 0} \Mod(\Gamma)}^J}{\lambda(M_n) < \infty \text{ for all } n \geq 0 \text{ and } \lambda(M_n) = \bigO(s_n)} \\
        \mcalZ_{\lambda}(\Gamma) & \defeq \setlr{M = (M_n)_{n \geq 0} \in \parenlr{\prod_{n \geq 0} \Mod(\Gamma)}^J}{\lambda(M_n) < \infty \text{ for all } n \geq 0 \text{ and } \lambda(M_n) = o(s_n)}.
    \end{align*}
    We can check that \(\mcalZ_{\lambda}(\Gamma)\) is a Serre subcategory of \(\mcalA_{\lambda}(\Gamma)\) and hence we can define the quotient abelian category
    \begin{equation*}
        Q_{\Gamma, \lambda} \colon \mcalA_{\lambda}(\Gamma) \to \mcalL_{\lambda}(\Gamma) \defeq \mcalA_{\lambda}(\Gamma)/\mcalZ_{\lambda}(\Gamma).
    \end{equation*}
\end{definition}

\begin{lemma} \label{lem:abelian-category-of-sequences-additive-function}
    Keep the notation in \Cref{def:abelian-category-of-sequences}.
    The function \(\mcalA_{\lambda}(\Gamma) \to V\) defined by \((M_n)_{n \geq 0} \mapsto [(\lambda(M_n)/s_n)_{n \geq 0}]\) induces a well-defined additive function
    \begin{equation*}
        \mu_{\lambda} \colon \mcalL_{\lambda}(\Gamma) \to V; \quad Q_{\Gamma, \lambda}((M_n)_{n \geq 0}) \mapsto \bracketlr{\parenlr{\frac{\lambda(M_n)}{s_n}}_{n \geq 0}}
    \end{equation*}
\end{lemma}

\begin{proof}
    Let \(f \colon (M_n)_{n \geq 0} \to (N_n)_{n \geq 0}\) be a morphism in \(\mcalA_{\lambda}(\Gamma)\) such that its kernel and cokernel belong to \(\mcalZ_{\lambda}(\Gamma)\).
    Then the additivity of \(\lambda\) shows that
    \begin{equation*}
        \abs{\lambda(M_n) - \lambda(N_n)} = \abs{\lambda(\ker(f_n)) - \lambda(\coker(f_n))} = \smallo(s_n).
    \end{equation*}
    Hence \(\mu_{\lambda}(Q_{\Gamma, \lambda}((M_n)_{n \geq 0})) = \mu_{\lambda}(Q_{\Gamma, \lambda}((N_n)_{n \geq 0}))\) in \(V\).
    This shows that \(\mu_{\lambda}\) is well-defined on the quotient category \(\mcalL_{\lambda}(\Gamma)\).

    As in the proof of \citeSta{02MX}, any short exact sequence in \(\mcalL_{\lambda}(\Gamma)\) can be lifted to a short exact sequence in \(\mcalA_{\lambda}(\Gamma)\) up to isomorphisms in \(\mcalL_{\lambda}(\Gamma)\).
    Therefore, the additivity of \(\mu_{\lambda}\) follows from the additivity of \(\lambda\).
\end{proof}

\begin{lemma} \label{lem:length-Koszul-bound}
    Keep the notation in \Cref{def:abelian-category-of-sequences}.
    Fix an integer \(v \geq 1\) and let \(\underline{x}^v\) be the sequence \((x_1^v, \dots, x_r^v)\) of elements in \(A\).
    Put \(c_{v,j}^{\lambda} \defeq \lambda(H_j(\underline{x}^v; \Gamma))\) and assume that \(c_{v,j}^{\lambda} < \infty\) for all \(j = 0, \dots, r\).
    Take an object \(F  = (F_n)_{n \geq 0} \in \mcalS(\Gamma)\) together with finite free representatives \(F_n = (F_{n, j})_{j \in \setZ} \in \mcalD(\Gamma)\) satisfying the conditions of \Cref{lem:category-of-sequences-representable}.
    Then the inequality
    \begin{equation*}
        \lambda(H_i(\underline{x}^v; F_n)) \leq \sum_{j = 0}^{r} c_{v,j}^{\lambda} \cdot \rank_{\Gamma}(F_{n, i-j})
    \end{equation*}
    holds for all \(i \in \setZ\) and \(n \geq 0\), where \(F_{n, i-j}\) is the \((i-j)\)-th term of the complex \(F_n\). In particular, \((H_i(\underline{x}^v; F_n))_{n \geq 0} \in \mcalA_{\lambda}(\Gamma)\).
    
    When we assume \(F \in \mcalN(\Gamma)\) together with the conditions of \Cref{lem:category-of-sequences-representable} for objects in \(\mcalN(\Gamma)\), then we have \((H_i(\underline{x}^v; F_n))_{n \geq 0} \in \mcalZ_{\lambda}(\Gamma)\).
\end{lemma}

\begin{proof}
    By the condition of \Cref{lem:category-of-sequences-representable}, we can write \(F_n\) as a bounded complex of finite free \(\Gamma\)-modules
    \begin{equation*}
        F_n \colon 0 \to F_{n, k} \to F_{n, k-1} \to \dots \to F_{n, -k+1} \to F_{n, -k} \to 0
    \end{equation*}
    for some integer \(k \geq 0\) which is independent of \(n\) and \(\rank_{\Gamma}(F_{n, j}) = \bigO(s_n)\) for each \(j\). In the second assertion, we further assume that the above representatives satisfy \(\rank_{\Gamma}(F_{n, j}) = \smallo(s_n)\) for each \(j\).

    The stupid truncation of the complex \(F_n\) gives a fiber sequence
    \begin{equation*}
        \Kos(\underline{x}^v; \sigma_{\leq j-1} F_n) \to \Kos(\underline{x}^v; \sigma_{\leq j} F_n) \to \Kos(\underline{x}^v; F_{n, j}[j])
    \end{equation*}
    in \(\mcalD(\Gamma)\).
    Hence the long exact sequence of homology groups gives an inequality
    \begin{align*}
        \lambda(H_i(\underline{x}^v; \sigma_{\leq j} F_n)) & \leq \lambda(H_i(\underline{x}^v; \sigma_{\leq j-1} F_n)) + \lambda(H_i(\underline{x}^v; F_{n, j}[j])) \\
        & = \lambda(H_i(\underline{x}^v; \sigma_{\leq j-1} F_n)) + c_{v, i-j}^{\lambda} \cdot \rank_{\Gamma}(F_{n, j})
    \end{align*}
    for all \(i \in \setZ\) and \(-k \leq j \leq k\).
    Inductively applying this inequality for \(j\), we have
    \begin{equation*}
        \lambda(H_i(\underline{x}^v; F_n)) \leq \sum_{j = -k}^{k} c_{v, i-j}^{\lambda} \cdot \rank_{\Gamma}(F_{n, j}) = \sum_{j = 0}^{r} c_{v, j}^{\lambda} \cdot \rank_{\Gamma}(F_{n, i-j})
    \end{equation*}
    since \(c_{v, j}^{\lambda} = 0\) outside the range \(0 \leq j \leq r\).

    Using the condition \(\rank_{\Gamma}(F_{n, j}) = \bigO(s_n)\) (resp., \(\rank_{\Gamma}(F_{n, j}) = \smallo(s_n)\)) for each \(j\) and the independence of \(c_{v, j}^{\lambda}\) on \(n\), each \(\lambda\)-length is finite and we have \(\lambda(H_i(\underline{x}^v; F_n)) = \bigO(s_n)\) (resp., \(\lambda(H_i(\underline{x}^v; F_n)) = \smallo(s_n)\)) for all \(i\) and \(n\) as desired.
\end{proof}

\begin{corollary} \label{cor:length-Koszul-bound}
    Keep the notation in \Cref{def:abelian-category-of-sequences} and assume that \(A\) is a noetherian local ring and \(\underline{x} = x_1, \dots, x_d\) is a system of parameters of \(A\).
    Let \(\Gamma\) be a finite \(A\)-algebra and let \(F = (F_n)_{n \geq 0} \in \mcalS(\Gamma)\) be an object satisfying the conditions of \Cref{lem:category-of-sequences-representable}.
    Then the following assertions hold:
    \begin{enumerate}
        \item For \(c_{v, j}^{\length} \defeq \length_{\Gamma}(H_j(\underline{x}^v; \Gamma))\), we have an inequality
        \begin{equation*}
            \length_{\Gamma}(H_i(\underline{x}^v; F_n)) \leq \sum_{j = 0}^{d} c_{v,j}^{\length} \cdot \rank_{\Gamma}(F_{n, i-j})
        \end{equation*}
        for all \(i \in \setZ\) and \(n \geq 0\).
        In particular, \((H_i(\underline{x}^v; F_n))_{n \geq 0} \in \mcalA_{\length}(\Gamma)\) and, if \(F\) has a representative of \Cref{lem:category-of-sequences-representable} as an object in \(\mcalN(\Gamma)\), then it belongs to \(\mcalZ_{\length}(\Gamma)\).
        \item Assume that \(A\), \(\Gamma\), and \(\underline{x}\) are as in \Cref{const:perfectoid-tower-regular} and \Cref{theo:normalized-length-nontrivial} and let \((A, \Gamma, \Gamma_{\infty}, \lambda_{\Gamma})\) be the basic setup.
        Then for the perfectoid \(\Gamma_{\infty}\)-algebra \(C\) in \Cref{theo:normalized-length-nontrivial}, we have
        \begin{equation*}
            \lambda_{\Gamma}(H_i(\underline{x}^v; F_n \otimes^L_{\Gamma} C)) \leq \rank_A(\Gamma) \cdot v^d \cdot \rank_{\Gamma}(F_{n, i})
        \end{equation*}
        for all \(i \in \setZ\) and \(n \geq 0\).
        In particular, \((H_i(\underline{x}^v; F_n \otimes^L_{\Gamma} C))_{n \geq 0} \in \mcalA_{\lambda_{\Gamma}}(C)\) and, if \(F\) has a representative of \Cref{lem:category-of-sequences-representable} as an object in \(\mcalN(\Gamma)\), then it belongs to \(\mcalZ_{\lambda_{\Gamma}}(C)\).
    \end{enumerate}
\end{corollary}

\begin{proof}
    (1): This follows from the inequality in \Cref{lem:length-Koszul-bound} by taking \(\lambda = \length_{\Gamma}\).

    (2): By \Cref{lem:length-Koszul-bound} for \(\lambda = \lambda_{\Gamma}\), the \(A\)-algebra \(C\), and the object \((F_n \otimes^L_{\Gamma} C)_{n \geq 0} \in \mcalS(C)\), we have an inequality
    \begin{equation*}
        \lambda_{\Gamma}(H_i(\underline{x}^v; F_n \otimes^L_{\Gamma} C)) \leq \sum_{j = 0}^d \lambda_{\Gamma}(H_j(\underline{x}^v; C)) \cdot \rank_C(F_{n, i-j} \otimes_{\Gamma} C)
    \end{equation*}
    for all \(i \in \setZ\) and \(n \geq 0\).
    Since \(C\) is \(\lambda_{\Gamma}\)-completely faithfully flat over \(A\) (\Cref{theo:normalized-length-nontrivial}), it satisfies \(\lambda_{\Gamma}(C/\mfrakm_A C) = \rank_A(\Gamma)\) and is \(\lambda_{\Gamma}\)-Cohen--Macaulay over \(\Gamma\) by \Cref{prop:nontrivial-CM}.
    Combining this with \Cref{prop:Tor-length}, we get
    \begin{equation*}
        \lambda_{\Gamma}(H_j(\underline{x}^v; C)) = \begin{cases}
            \length_A(A/(\underline{x}^v)) \cdot \lambda_{\Gamma}(C/\mfrakm_A C) = \rank_A(\Gamma) \cdot v^d & \text{if } j = 0, \\
            0 & \text{if } j > 0.
        \end{cases}
    \end{equation*}
    This shows the desired inequality.
\end{proof}

\begin{lemma} \label{lem:category-of-sequences-abelian-SN}
    Keep the notation in \Cref{def:abelian-category-of-sequences} and assume that \(\lambda(H_j(\underline{x}^v; \Gamma)) < \infty\) for all \(v \geq 1\) and \(j = 0, \dots, r\).
    Then the componentwise homology functors \((H_i(-))_{n \geq 0} \colon \prod_{n \geq 0} \mcalD(\Gamma) \to \prod_{n \geq 0} \Mod(\Gamma)\) induce homological functors
    \begin{equation} \label{eq:homological-functor-of-sequences}
        H_i^{\mcalS} \colon \mcalS^{J}_{\{s_n\}}(\Gamma) \to \mcalA_{\lambda}(\Gamma); \quad H_i^{\mcalN} \colon \mcalN^{J}_{\{s_n\}}(\Gamma) \to \mcalZ_{\lambda}(\Gamma); \quad H_i^{\mcalP} \colon \mcalP^{J}_{\{s_n\}}(\Gamma) \to \mcalL_{\lambda}(\Gamma)
    \end{equation}
    for all \(i \in \setZ\) compatible with the exact sequences
    \begin{equation*}
        \mcalN^{J}_{\{s_n\}}(\Gamma) \to \mcalS^{J}_{\{s_n\}}(\Gamma) \xrightarrow{q_{\Gamma}} \mcalP^{J}_{\{s_n\}}(\Gamma) \quad \text{and} \quad \mcalZ_{\lambda}(\Gamma) \to \mcalA_{\lambda}(\Gamma) \xrightarrow{Q_{\Gamma, \lambda}} \mcalL_{\lambda}(\Gamma)
    \end{equation*}
    of small idempotent-complete stable \(\infty\)-categories and abelian categories, respectively, where the former comes from \Cref{lem:category-of-sequences-supported-properties}.
    For each object, the value of the functors in \eqref{eq:homological-functor-of-sequences} is zero for all but finitely many \(i \in \setZ\).
\end{lemma}

\begin{proof}
    Any \(F = (F_n)_{n \geq 0} \in \mcalS^{J}(\Gamma)\) is a retract of \(M = (M_n)_{n \geq 0} \in \mcalS(\Gamma)\) satisfying the conditions of \Cref{lem:category-of-sequences-representable}.
    Since \(x_i^v \id_F \simeq 0\) holds, the canonical morphism
    \begin{equation*}
        F \to \Kos(\underline{x}^v; \Gamma) \otimes^L_\Gamma F \to \Kos(\underline{x}^v; \Gamma) \otimes^L_\Gamma M
    \end{equation*}
    admits a retraction in \(\prod_{n \geq 0} \mcalD(\Gamma)\) by \Cref{lem:Koszul-summand}.
    Using \Cref{lem:length-Koszul-bound} for \(M \in \mcalS(\Gamma)\), we have \((H_i(\underline{x}^v; M_n))_{n \geq 0} \in \mcalA_{\lambda}(\Gamma)\) for all \(i \in \setZ\).
    The splitting tells us that \((H_i(F_n))_{n \geq 0} \in (\prod_{n \geq 0} \Mod(\Gamma))^J\) is a direct summand of \((H_i(\underline{x}^v; M_n))_{n \geq 0}\) and hence it belongs to \(\mcalA_{\lambda}(\Gamma)\) as desired.

    Since \(M\) is bounded, so is \(\Kos(\underline{x}^v; \Gamma) \otimes^L_\Gamma M\) and hence \((H_i(F_n))_{n \geq 0}\) is zero for all but finitely many \(i \in \setZ\).
    
    The same argument works for \(\mcalN^{J}(\Gamma)\) and \(\mcalZ_{\lambda}(\Gamma)\).
    So the componentwise homology functor \((H_i(-))_{n \geq 0}\) induces homological functors \(H_i^{\mcalS}\) and \(H_i^{\mcalN}\) in \eqref{eq:homological-functor-of-sequences} compatible with the inclusion \(\mcalN^{J}(\Gamma) \hookrightarrow \mcalS^{J}(\Gamma)\).

    Since \((H_i(-))_{n \geq 0}\) is a homological functor, so are the restrictions \(H_i^{\mcalS}\) and \(H_i^{\mcalN}\), namely, they send fiber sequences to long exact sequences.
    If we have a fiber sequence \(F' \to F \to F''\) in \(\mcalS^{J}(\Gamma)\) with \(F'' \in \mcalN^{J}(\Gamma)\), then we have a long exact sequence
    \begin{equation*}
        \cdots \to H_i^{\mcalS}(F') \to H_i^{\mcalS}(F) \to H_i^{\mcalN}(F'') \to H_{i-1}^{\mcalS}(F') \to \cdots
    \end{equation*}
    in \(\mcalA_{\lambda}(\Gamma)\).
    Since \(H_i^{\mcalN}(F'') \in \mcalZ_{\lambda}(\Gamma)\), sending this long exact sequence to the quotient category \(\mcalL_{\lambda}(\Gamma)\) along \(Q_{\Gamma, \lambda}\) gives an isomorphism
    \begin{equation*}
        Q_{\Gamma, \lambda}(H_i^{\mcalS}(F')) \xrightarrow{\simeq} Q_{\Gamma, \lambda}(H_i^{\mcalS}(F))
    \end{equation*}
    in \(\mcalL_{\lambda}(\Gamma)\).
    This shows that \(Q_{\Gamma, \lambda} \circ H_i^{\mcalS}\) descends to a homological functor \(\mcalS^{J}(\Gamma)/\mcalN^{J}(\Gamma) \to \mcalL_{\lambda}(\Gamma)\) by \cite{blumberg2013Universal}*{Proposition 5.14} and \citeSta{05RJ}(1).
    Since abelian categories are idempotent-complete, this induces a functor \(H_i^{\mcalP} \colon \mcalP^{J}(\Gamma) \to \mcalL_{\lambda}(\Gamma)\) with the desired compatibility.
    Since any object of \(\mcalP^{J}(\Gamma)\) is a retract of \(q_\Gamma(F)\) for some \(F \in \mcalS^{J}(\Gamma)\), it suffices to show that the induced functor \(\mcalS^{J}(\Gamma)/\mcalN^{J}(\Gamma) \to \mcalL_{\lambda}(\Gamma)\) is homological but this follows from the above argument.
\end{proof}

\begin{corollary} \label{lem:homological-functor-of-sequences}
    Let \((A, \Gamma, \underline{x})\) be an unramified generically Galois setup with the basic setup \((A, \Gamma, \Gamma_{\infty}, \lambda_{\Gamma})\) and a perfectoid \(\Gamma_{\infty}\)-algebra \(C\) in \Cref{cor:setup-basic-setup}.
    Fix a sequence of positive integers \(\{s_n\}_{n \geq 0}\).
    
    Then for each \(i \in \setZ\), the homology functor \(H_i^{\mcalP}\) \eqref{eq:homological-functor-of-sequences} induces homological functors
    \begin{equation*}
        h_i^A \colon \mcalP^{\mfrakm_A}_{\{s_n\}}(A) \to \mcalL_{\length}(A); \quad h_i^{C} \colon \mcalP^{\mfrakm_A}_{\{s_n\}}(\Gamma) \to \mcalL_{\lambda_{\Gamma}}(C)
    \end{equation*}
    characterized by the following properties:
    \begin{equation*}
        h_i^A(q_A(F)) = Q_{A, \length}((H_i(F_n))_{n \geq 0}) \quad \text{and} \quad h_i^{C}(q_{\Gamma}(F)) = Q_{C, \lambda_{\Gamma}}((H_i(F_n \otimes^L_{\Gamma} C))_{n \geq 0})
    \end{equation*}
    for all \(F = (F_n)_{n \geq 0}\) in \(\mcalS^{\mfrakm_A}_{\{s_n\}}(A)\) and \(\mcalS^{\mfrakm_A}_{\{s_n\}}(\Gamma)\), respectively.
\end{corollary}

\begin{proof}
    The assertion on \(h_i^A\) follows from \Cref{lem:category-of-sequences-abelian-SN}.

    The base change functor \(- \otimes^L_{\Gamma} C \colon \mcalD(\Gamma) \to \mcalD(C)\) induces a functor \(\mcalP^{\mfrakm_A}_{\{s_n\}}(\Gamma) \to \mcalP^{\mfrakm_A}_{\{s_n\}}(C)\) by \Cref{prop:category-of-sequences-adjoints}.
    Applying \Cref{lem:category-of-sequences-abelian-SN} to \(C\), \(\mfrakm_A C\), and \(\lambda_{\Gamma}\), we get a homological functor \(H_i^{\mcalP} \colon \mcalP^{\mfrakm_A}_{\{s_n\}}(C) \to \mcalL_{\lambda_{\Gamma}}(C)\) for each \(i \in \setZ\).
    Combining these two functors, we get a homological functor \(\mcalP^{\mfrakm_A}_{\{s_n\}}(\Gamma) \to \mcalL_{\lambda_{\Gamma}}(C)\) with the desired property on \(\mcalS^{\mfrakm_A}_{\{s_n\}}(\Gamma)\).
\end{proof}

\begin{proposition} \label{lem:category-of-sequences-heart}
    Let \((A, \mfrakm_A, k)\) be a regular local ring and let \(\underline{x} = x_1, \dots, x_d\) be a regular system of parameters of \(A\). Fix a sequence of positive integers \(\{s_n\}_{n \geq 0}\). Then the following assertions hold:
    \begin{enumerate}
        \item Any \(M = (M_n)_{n \geq 0} \in \mcalA_{\length}(A)\) satisfies \(M = (M_n)_{n \geq 0} \in \mcalS^{\mfrakm_A}_{\{s_n\}}(A)\) when we regard the \(A\)-module \(M_n\) as an object in \(\mcalD(A)\) concentrated in degree \(0\). If \(M \in \mcalZ_{\length}(A)\), then it belongs to \(\mcalN^{\mfrakm_A}_{\{s_n\}}(A)\).
        \item If \(F = (F_n)_{n \geq 0} \in \prod_{n \geq 0} \mcalD(A)\) satisfies \(F_n \in \mcalD_{[-k, k]}(A)\) for some fixed \(k \geq 0\), then \(F \in \mcalS^{\mfrakm_A}_{\{s_n\}}(A)\) if and only if \((H_i(F_n))_{n \geq 0} \in \mcalA_{\length}(A)\) for all \(i \in \setZ\). The same equivalence holds for \(\mcalN^{\mfrakm_A}_{\{s_n\}}(A)\) and \(\mcalZ_{\length}(A)\).
        \item The componentwise \(t\)-structure on \(\prod_{n \geq 0} \mcalD(A)\) induces bounded \(t\)-structures on \(\mcalS^{\mfrakm_A}_{\{s_n\}}(A)\), \(\mcalN^{\mfrakm_A}_{\{s_n\}}(A)\), and \(\mcalP^{\mfrakm_A}_{\{s_n\}}(A)\) such that the functors \(\mcalN^{\mfrakm_A}_{\{s_n\}}(A) \to \mcalS^{\mfrakm_A}_{\{s_n\}}(A) \to \mcalP^{\mfrakm_A}_{\{s_n\}}(A)\) are \(t\)-exact and the functors \(H_i^{\mcalS}\), \(H_i^{\mcalN}\), \(H_i^{\mcalP}\) in \eqref{eq:homological-functor-of-sequences} are the homology functors of the \(t\)-structures on each side.
        \item The functors \(H_0^{\mcalS}\), \(H_0^{\mcalN}\), \(H_0^{\mcalP}\) in \eqref{eq:homological-functor-of-sequences} induce equivalences of abelian categories
        \begin{equation*}
            \mcalS^{\mfrakm_A}_{\{s_n\}}(A)^{\heartsuit} \xrightarrow{\simeq} \mcalA_{\length}(A), \quad \mcalN^{\mfrakm_A}_{\{s_n\}}(A)^{\heartsuit} \xrightarrow{\simeq} \mcalZ_{\length}(A), \quad \mcalP^{\mfrakm_A}_{\{s_n\}}(A)^{\heartsuit} \xrightarrow{\simeq} \mcalL_{\length}(A)
        \end{equation*}
        compatible with the quotient functors.
        \item The \(0\)-th \(\K\)-group \(\K_0(\mcalP^{\mfrakm_A}_{\{s_n\}}(A))\) is generated by the classes of objects \(Q_{A, \length}(M) \in \mcalL_{\length}(A) \simeq \mcalP^{\mfrakm_A}_{\{s_n\}}(A)^{\heartsuit}\) for \(M \in \mcalA_{\length}(A)\).
    \end{enumerate}
\end{proposition}

\begin{proof}
    Since the same argument works for \(\mcalZ_{\length}(A)\) and \(\mcalN^{\mfrakm_A}_{\{s_n\}}(A)\), we only prove the assertions for \(\mcalA_{\length}(A)\) and \(\mcalS^{\mfrakm_A}_{\{s_n\}}(A)\).

    (1): This \(M \in \mcalA_{\length}(A)\) is annihilated by a power of \(\mfrakm_A\) and hence it satisfies the torsion condition in \Cref{def:category-of-sequences-supported}.
    Since \(A\) is regular local and \(\length_A(M_n) < \infty\) for all \(n \geq 0\), the \(A\)-module \(M_n\) is finitely generated and hence it admits the minimal free resolution \(F_n \in \mcalD_{[0, d]}(A)\) of \(M_n\) with \(\rank_A(F_{n, i}) = \beta_i^A(M_n)\) for all \(i\).
    Since \(M = (M_n)_{n \geq 0}\) is isomorphic to \((F_n)_{n \geq 0}\) in \(\prod_{n \geq 0} \mcalD(A)\), it suffices to show that \(\beta_i^A(M_n) = \bigO(s_n)\) for all \(i\) by \Cref{lem:category-of-sequences-representable}.
    Here, we have
    \begin{align*}
        \beta_i^A(M_n) & = \length_A(\Tor_i^A(k, M_n)) = \length_A(H_i(\underline{x}; M_n)) \\
        & \leq \length_A(M_n^{\binom{d}{i}}) = \binom{d}{i} \cdot \length_A(M_n) = \bigO(s_n),
    \end{align*}
    where the inequality follows from that \(H_i(\underline{x}; M_n)\) is a subquotient of \(M_n^{\binom{d}{i}}\).

    (2): the ``only if'' part follows from \Cref{lem:category-of-sequences-abelian-SN}.
    Since \(F_n \in \mcalD_{[-k, k]}(A)\) for all \(n\), the fiber sequence
    \begin{equation*}
        \tau_{\geq i+1} F_n \to \tau_{\geq i} F_n \to H_i(F_n)[i]
    \end{equation*}
    in \(\mcalD(A)\) and the stability of \(\mcalS^{\mfrakm_A}_{\{s_n\}}(A)\) show that the ``if'' part follows from (1) by induction on \(i\).

    (3) and (4): By (2), any truncations \(\tau_{\leq i} F\) and \(\tau_{\geq i} F\) of \(F \in \mcalS^{\mfrakm_A}_{\{s_n\}}(A)\) belong to \(\mcalS^{\mfrakm_A}_{\{s_n\}}(A)\). So the componentwise \(t\)-structure on \(\prod_{n \geq 0} \mcalD(A)\) induces a \(t\)-structure on \(\mcalS^{\mfrakm_A}_{\{s_n\}}(A)\) with the heart
    \begin{equation} \label{eq:heart-of-category-of-sequences}
        \mcalS^{\mfrakm_A}_{\{s_n\}}(A)^{\heartsuit} = \mcalS^{\mfrakm_A}_{\{s_n\}}(A) \cap \prod_{n \geq 0} \Mod(A) \xrightarrow{H_0^{\mcalS}} \mcalA_{\length}(A),
    \end{equation}
    where the last functor is an equivalence by (1) and (2).

    Using \Cref{lem:category-of-sequences-representable} for \(\mcalS^{\mfrakm_A}_{\{s_n\}}(A)\), the restriction of the standard \(t\)-structure on \(\prod_{n \geq 0} \mcalD(A)\) to this subcategory is bounded.
    Applying \cite{antieau2019Ktheoretic}*{Proposition 2.20}, we can equip a bounded \(t\)-structure on \(\mcalP^{\mfrakm_A}(A)\) such that \(\mcalN^{\mfrakm_A}(A) \to \mcalS^{\mfrakm_A}(A) \to \mcalP^{\mfrakm_A}(A)\) are \(t\)-exact.

    We will show that the homology functor \(H_i^{\mcalP}\) is the homology functor \(H_i^{\mcalP'}\) of the \(t\)-structure on \(\mcalP^{\mfrakm_A}(A)\) and that the heart \(\mcalP^{\mfrakm_A}(A)^{\heartsuit}\) is equivalent to \(\mcalL_{\length}(A)\).
    Using the \(t\)-exactness and the equivalence \eqref{eq:heart-of-category-of-sequences}, \(q_A\) induces a functor
    \begin{equation*}
        \overline{q}_A \colon \mcalL_{\length}(A) \xleftarrow{\simeq} \mcalS^{\mfrakm_A}(A)^{\heartsuit}/\mcalN^{\mfrakm_A}(A)^{\heartsuit} \xrightarrow{q_A^{\heartsuit}} \mcalP^{\mfrakm_A}(A)^{\heartsuit}.
    \end{equation*}
    By the construction of \(H_i^{\mcalP}\) and the \(t\)-exactness of \(q_A\), we have an equivalence
    \begin{equation*}
        (\overline{q}_A \circ H_i^{\mcalP}) \circ q_A \simeq q_A \circ H_i^{\mcalS} \simeq H_i^{\mcalP'} \circ q_A
    \end{equation*}
    as a functor \(\mcalS^{\mfrakm_A}(A) \xrightarrow{q_A} \mcalP^{\mfrakm_A}(A) \to \mcalP^{\mfrakm_A}(A)^{\heartsuit}\).
    The universality of the quotient functor \(q_A\) shows
    \begin{equation*}
        \overline{q}_A \circ H_i^{\mcalP} \simeq H_i^{\mcalP'} \colon \mcalP^{\mfrakm_A}(A) \to \mcalP^{\mfrakm_A}(A)^{\heartsuit}
    \end{equation*}
    for any \(i \in \setZ\).
    Restricting to \(i = 0\) and \(\mcalP^{\mfrakm_A}(A)^{\heartsuit}\), we have an equivalence \(\overline{q}_A \circ H_0^{\mcalP} \simeq \id_{\mcalP^{\mfrakm_A}(A)^{\heartsuit}}\).
    On the other hand, we have
    \begin{equation*}
        (H_0^{\mcalP} \circ \overline{q}_A) \circ Q_{A, \length} \simeq H_0^{\mcalP} \circ q_A^{\heartsuit} \simeq Q_{A, \length}
    \end{equation*}
    as a functor \(\mcalA_{\length}(A) \to \mcalL_{\length}(A)\).
    As in the above argument, this shows
    \begin{equation*}
        H_0^{\mcalP} \circ \overline{q}_A \simeq \id_{\mcalL_{\length}(A)} \colon \mcalL_{\length}(A) \to \mcalL_{\length}(A).
    \end{equation*}
    This shows that \(\overline{q}_A \colon \mcalL_{\length}(A) \to \mcalP^{\mfrakm_A}(A)^{\heartsuit}\) is an equivalence and therefore \(H_i^{\mcalP} \simeq H_i^{\mcalP'}\) for all \(i \in \setZ\) under this equivalence.

    (5): For any \(X \in \mcalP^{\mfrakm_A}(A)\), each \(H_i^{\mcalP}(X) \in \mcalL_{\length}(A)\) is zero for all but finitely many \(i \in \setZ\).
    So there exist finitely many \(M_i \in \mcalA_{\length}(A)\) such that
    \begin{equation*}
        [X] = \sum_{i \in \setZ} (-1)^i [\overline{q}_A(H_i^{\mcalP}(X))] = \sum_{i \in \setZ} (-1)^i [\overline{q}_A(Q_{A, \length}(M_i))]
    \end{equation*}
    in \(\K_0(\mcalP^{\mfrakm_A}(A))\) as desired.
\end{proof}

\begin{corollary} \label{cor:K-theory-supported-Galois-unique}
    Let \((A, \Gamma, \underline{x})\) be a generically Galois setup.
    Fix a sequence of positive integers \(\{s_n\}_{n \geq 0}\).
    Then any \(G\)-invariant group homomorphism \(\K_0(\mcalP^{\mfrakm_A}_{\{s_n\}}(\Gamma)) \to V\) is uniquely determined by its values on the subset
    \begin{equation*}
        \setlr{[f^*(q_A(M))] \in \K_0(\mcalP^{\mfrakm_A}_{\{s_n\}}(\Gamma))}{ M \in \mcalA_{\length}(A) \simeq \mcalS^{\mfrakm_A}_{\{s_n\}}(A)^{\heartsuit}},
    \end{equation*}  
    where \(f \colon A \hookrightarrow \Gamma\) is the given inclusion.
\end{corollary}

\begin{proof}
    Let \(\delta\) be a \(G\)-invariant group homomorphism \(\K_0(\mcalP^{\mfrakm_A}_{\{s_n\}}(\Gamma)) \to V\).
    Since \(V\) is a \(\setQ\)-vector space, \(\delta\) uniquely extends to the rationalization \(\delta_{\setQ} \colon \K_0(\mcalP^{\mfrakm_A}_{\{s_n\}}(\Gamma))_{\setQ} \to V\).
    By \Cref{prop:category-of-sequences-derived-Morita}(2), we have an isomorphism
    \begin{equation*}
        \K_0(\mcalP^{\mfrakm_A}_{\{s_n\}}(\Gamma))_{\setQ} \xrightarrow{\simeq} \K_0(\Perf^{\mfrakm_A}(H \otimes^L_A \Gamma))_{\setQ} = F_{H, 0}(\Gamma)
    \end{equation*}
    of abelian groups for \(H\) and \(F_H\) in \Cref{const:category-of-sequences-supported-algebra} and \Cref{const:K-theory-supported-functor}.

    By \Cref{lem:Euler-characteristic-equal} together with \Cref{prop:K-theory-supported-Galois}, the \(G\)-invariant group homomorphism \(\delta_{\setQ}\) is uniquely determined by its values on the subset \(f^*(F_{H, 0}(A))\).
    Since the equivalence above is functorial in \(\Gamma\), the subset \(f^*(F_{H, 0}(A))\) corresponds to the subset \(f^*(\K_0(\mcalP^{\mfrakm_A}_{\{s_n\}}(A))_{\setQ})\).
    So the conclusion follows from \Cref{lem:category-of-sequences-heart}(5).
\end{proof}

\subsection{Stupid truncation of sequences}

A bounded stupid truncation of a free resolution need not preserve the support condition of the original complex.
In this subsection, we show that, under suitable bounds on the ranks of the higher terms, the image of stupid truncation in the asymptotic category has the required support and recovers the homology in the relevant degrees.

\begin{notation} \label{notation:stupid-truncation-of-sequences}
    Let \(A\) be a discrete ring, let \(J = (x_1, \dots, x_r)\) be a finitely generated ideal of \(A\), and let \(\{s_n\}_{n \geq 0}\) be a sequence of positive integers.
    Fix an \(A\)-algebra \(\Gamma\) and a length function \(\lambda\) on \(J^{\infty}\)-torsion \(\Gamma\)-modules.

    For any \(F = (F_n)_{n \geq 0} \in \prod_{n \geq 0} \mcalD(\Gamma)\), the tensor product of the canonical morphism \(\Kos(x_j^v; A)[-1] \to A\) in \(\mcalD(A)\) for \(1 \leq j \leq r\) and \(v > 0\) with \(F_n\) gives a morphism
    \begin{equation*}
        \varepsilon_F^v \colon \Kos(\underline{x}^v; A)[-r] \otimes^L_A F \to F
    \end{equation*}
    in \(\prod_{n \geq 0} \mcalD(\Gamma)\).
\end{notation}

\begin{lemma} \label{lem:stupid-truncation-of-sequences}
    Keep the notation in \Cref{notation:stupid-truncation-of-sequences}.
    Take an object \(P = (P_n)_{n \geq 0} \in \prod_{n \geq 0} \mcalD(\Gamma)\) and fix a representative of \(P_n\) by a complex \((P_{n, i})_{i \in \setZ}\) of finite free \(\Gamma\)-modules concentrated in non-negative degrees.
    Suppose that there exists \(v > 0\) such that \(x_j^v \cdot \id_P \simeq 0\) in \(\prod_{n \geq 0} \mcalD(\Gamma)\) for all \(1 \leq j \leq r\) and that
    \begin{equation} \label{eq:stupid-truncation-of-sequences-rank-condition}
        \rank_{\Gamma}(P_{n, i}) = \begin{cases}
            \bigO(s_n) & \text{if } i \leq r, \\
            \smallo(s_n) & \text{if } i > r
        \end{cases}
    \end{equation}
    for each \(i \geq 0\).
    Write \(\sigma_{\leq k}(P) = (\sigma_{\leq k}(P_n))_{n \geq 0} \in \prod_{n \geq 0} \mcalD(\Gamma)\) for the stupid truncation of the chosen representative of \(P_n\).
    Then there exists a morphism
    \begin{equation*}
        \tau \colon \sigma_{\leq r+1}(P) \to \Kos(\underline{x}^v; A)[-r] \otimes^L_A \sigma_{\leq 2r+1}(P)
    \end{equation*}
    with a factorization \(u \simeq \varepsilon^v_{\sigma_{\leq 2r+1}(P)} \circ \tau\) in \(\mcalS(\Gamma)\), where \(u\) is the canonical morphism \(\sigma_{\leq r+1}(P) \to \sigma_{\leq 2r+1}(P)\).
\end{lemma}

\begin{proof}
    If \(r = 0\), then the assertion is trivial since we can take \(\tau = \id_{\sigma_{\leq 1}(P)}\). So we may assume \(r > 0\).
    For simplicity, we write \(K_v \defeq \Kos(\underline{x}^v; A)\).
    Since \(x_j^v\) acts nullhomotopically on \(P\) for all \(1 \leq j \leq r\), we have a factorization
    \begin{equation} \label{eq:stupid-truncation-of-sequences-factorization}
        \id_P \colon P \xrightarrow{\exists r_P} K_v[-r] \otimes^L_A P \xrightarrow{\varepsilon_P^v} P
    \end{equation}
    in \(\prod_{n \geq 0} \mcalD(\Gamma)\) for some morphism \(r_P\) (\Cref{lem:Koszul-summand}).

    Let \(P/\sigma_{\leq 2r+1}(P)\) be the cofiber of the canonical inclusion \(\sigma_{\leq 2r+1}(P) \hookrightarrow P\) in \(\prod_{n \geq 0} \mcalD(\Gamma)\).
    This is represented by complexes concentrated in degree at least \(2r+2\).
    Since \(K_v[-r]\) is a complex of finite free \(A\)-modules concentrated in degrees \([-r, 0]\), we have
    \begin{equation*}
        H_i(K_v[-r] \otimes^L_A (P/\sigma_{\leq 2r+1}(P))) = 0 \quad \text{for } i \leq r+1.
    \end{equation*}
    This implies the vanishing of homotopy groups of mapping spectra in \(\prod_{n \geq 0} \mcalD(\Gamma)\):
    \begin{align}
        & \pi_0(\mapspt((P_{n, j}[j])_{n \geq 0}, K_v[-r] \otimes^L_A (P/\sigma_{\leq 2r+1}(P)))) \label{eq:vanishing-homotopy-groups} \\
        & \cong \prod_{n \geq 0} \pi_j(K_v[-r] \otimes^L_A (P_n/\sigma_{\leq 2r+1}(P_n)))^{\oplus \rank_{\Gamma}(P_{n, j})} = 0 \nonumber
    \end{align}
    for \(j \leq r+1\) by the freeness of \(P_{n, j}\).
    Since \(P/\sigma_{\leq 2r+1}(P)\) is zero in homology for \(i \leq 2r+1\), we also have
    \begin{equation} \label{eq:vanishing-homotopy-groups-quotient}
        \pi_1(\mapspt((P_{n, j}[j])_{n \geq 0}, (P/\sigma_{\leq 2r+1}(P)))) \cong \prod_{n \geq 0} \pi_{j+1}(P_n/\sigma_{\leq 2r+1}(P_n))^{\oplus \rank_{\Gamma}(P_{n, j})} = 0
    \end{equation}
    for \(j \leq r+1\) since \(r+2 \leq 2r+1\).

    Applying the vanishing \eqref{eq:vanishing-homotopy-groups} and \eqref{eq:vanishing-homotopy-groups-quotient} successively to the fiber sequences \(\sigma_{\leq j-1}(P) \to \sigma_{\leq j}(P) \to (P_{n, j})_{n \geq 0}[j]\) in \(\prod_{n \geq 0} \mcalD(\Gamma)\) for \(0 \leq j \leq r+1\), we obtain
    \begin{align}
        & \pi_0(\mapspt(\sigma_{\leq r+1}(P), K_v[-r] \otimes^L_A (P/\sigma_{\leq 2r+1}(P)))) = 0 \label{eq:vanishing-homotopy-groups-mapping-spectra} \\
        & \pi_1(\mapspt(\sigma_{\leq r+1}(P), P/\sigma_{\leq 2r+1}(P))) = 0. \nonumber
    \end{align}

    Take the morphism \(\tau' \colon \sigma_{\leq r+1}(P) \to P \xrightarrow{r_P} K_v[-r] \otimes^L_A P\) in \(\prod_{n \geq 0} \mcalD(\Gamma)\).
    Using the first vanishing in \eqref{eq:vanishing-homotopy-groups-mapping-spectra} for the exact sequence
    \begin{align*}
        & \pi_0(\mapspt(\sigma_{\leq r+1}(P), K_v[-r] \otimes^L_A \sigma_{\leq 2r+1}(P))) \to \pi_0(\mapspt(\sigma_{\leq r+1}(P), K_v[-r] \otimes^L_A P)) \\
        & \to \pi_0(\mapspt(\sigma_{\leq r+1}(P), K_v[-r] \otimes^L_A (P/\sigma_{\leq 2r+1}(P)))),
    \end{align*}
    we can lift the morphism \(\tau'\) to a morphism
    \begin{equation}
        \tau \colon \sigma_{\leq r+1}(P) \to K_v[-r] \otimes^L_A \sigma_{\leq 2r+1}(P)
    \end{equation}
    in \(\prod_{n \geq 0} \mcalD(\Gamma)\).

    By the construction of \(\tau\), we have a commutative diagram
    \begin{equation*}
        \begin{tikzcd}
        \sigma_{\leq r+1}(P) \arrow[d, "\tau"'] \arrow[r, "u"] \arrow[rrd, "\tau'"']                                               & \sigma_{\leq 2r+1}(P) \arrow[r] & P \arrow[d, "r_P"']                  \\
        K_v[-r] \otimes^L_A \sigma_{\leq 2r+1}(P) \arrow[rr] \arrow[d, "\varepsilon^v_{\sigma_{\leq 2r+1}(P)}"'] &                                 & K_v[-r] \otimes^L_A P \arrow[d, "\varepsilon^v_{P}"'] \\
        \sigma_{\leq 2r+1}(P) \arrow[rr]                                                                                          &                                 & P                                                                     
        \end{tikzcd}
    \end{equation*}
    in \(\prod_{n \geq 0} \mcalD(\Gamma)\), where the composition of the right vertical arrows is equivalent to \(\id_P\).
    This implies that \(u\) and \(\varepsilon^v_{\sigma_{\leq 2r+1}(P)} \circ \tau\) in \(\pi_0(\mapspt(\sigma_{\leq r+1}(P), \sigma_{\leq 2r+1}(P)))\) have the same image in \(\pi_0(\mapspt(\sigma_{\leq r+1}(P), P))\) and hence they are homotopic by the second vanishing in \eqref{eq:vanishing-homotopy-groups-mapping-spectra}.
    This shows the desired factorization \(u \simeq \varepsilon^v_{\sigma_{\leq 2r+1}(P)} \circ \tau\).

    Since the target and the source of \(\tau\) are bounded complexes of finite free \(\Gamma\)-modules, the condition \eqref{eq:stupid-truncation-of-sequences-rank-condition} on their ranks implies that they belong to \(\mcalS(\Gamma)\).
\end{proof}

\begin{proposition} \label{cor:stupid-truncation-of-sequences}
    Keep the notation in \Cref{notation:stupid-truncation-of-sequences} and \Cref{lem:stupid-truncation-of-sequences}.
    Suppose \(\lambda(H_j(\underline{x}^v; \Gamma)) < \infty\) for \(0 \leq j \leq r\) and \(v \geq 1\).
    Then the following assertions hold:
    \begin{enumerate}
        \item The image of the stupid truncation \(\sigma_{\leq r+1}(P) = (\sigma_{\leq r+1}(P_n))_{n \geq 0} \in \mcalS(\Gamma)\) under \(q_{\Gamma}\) belongs to \(\mcalP^J(\Gamma)\).
        \item For every \(i \in \setZ\), the sequence \(H_i(P) = (H_i(P_n))_{n \geq 0} \in \prod_{n \geq 0} \Mod(\Gamma)\) belongs to \(\mcalA_{\lambda}(\Gamma)\).
        \item For every \(i \in \setZ\), we have an isomorphism
        \begin{equation*}
            H_i^{\mcalP}(q_{\Gamma}(\sigma_{\leq r+1}(P))) \cong \begin{cases}
                Q_{\Gamma, \lambda}((H_i(P_n))_{n \geq 0}) & \text{if } i \leq r, \\
                0 & \text{if } i \geq r+1
            \end{cases}
        \end{equation*}
        in \(\mcalL_{\lambda}(\Gamma)\).\footnote{Since we do not know whether \(\sigma_{\leq r+1}(P) \in \mcalS(\Gamma)\) belongs to \(\mcalS^J(\Gamma)\), we cannot apply the compatibility of \(H_i^{\mcalP}\) and \(H_i^{\mcalS}\) in \Cref{lem:category-of-sequences-abelian-SN}.}
    \end{enumerate}
\end{proposition}

\begin{proof}
    For simplicity, we write \(K_v \defeq \Kos(\underline{x}^v; A)\).

    (1): The cofiber of \(u \colon \sigma_{\leq r+1}(P) \to \sigma_{\leq 2r+1}(P)\) in \(\mcalS(\Gamma)\) is represented by a sequence of bounded finite free complexes of \(\Gamma\)-modules in degrees \([r+2, 2r+1]\).
    Moreover, the condition \eqref{eq:stupid-truncation-of-sequences-rank-condition} on the ranks of \(P_{n, i}\) implies that \(\cofib(u)\) belongs to \(\mcalN(\Gamma)\).
    This shows that the canonical morphism \(q_{\Gamma}(u) \colon q_{\Gamma}(\sigma_{\leq r+1}(P)) \to q_{\Gamma}(\sigma_{\leq 2r+1}(P))\) is an isomorphism in \(\mcalP(\Gamma)\).

    By the factorization \(u \simeq \varepsilon^v_{\sigma_{\leq 2r+1}(P)} \circ \tau\) in \Cref{lem:stupid-truncation-of-sequences}, the morphism
    \begin{equation} \label{eq:stupid-truncation-of-sequences-morphism-q}
        q_{\Gamma}(\tau) \colon q_{\Gamma}(\sigma_{\leq r+1}(P)) \to q_{\Gamma}(K_v[-r] \otimes^L_A \sigma_{\leq 2r+1}(P))
    \end{equation}
    has a retraction \(q_{\Gamma}(u)^{-1} \circ q_{\Gamma}(\varepsilon^v_{\sigma_{\leq 2r+1}(P)})\) in \(\mcalP(\Gamma)\).
    Since each \(x_j^v\) acts nullhomotopically on \(K_v\), we have \(q_{\Gamma}(K_v[-r] \otimes^L_A \sigma_{\leq 2r+1}(P)) \in \mcalP^J(\Gamma)\).
    This shows that \(q_{\Gamma}(\sigma_{\leq r+1}(P)) \in \mcalP^J(\Gamma)\) as desired.

    (2): The factorization in \eqref{eq:stupid-truncation-of-sequences-factorization} shows
    \begin{align*}
        \lambda(H_i(P_n)) & \leq \lambda(H_{i+r}(\underline{x}^v; P_n)) = \lambda(H_{i+r}(\underline{x}^v; \sigma_{\leq i+r+1}(P_n))) \\
        & \leq \sum_{j=0}^r \lambda(H_j(\underline{x}^v; \Gamma)) \cdot \rank_{\Gamma}(P_{n, i+r-j}) = \smallo(s_n)
    \end{align*}
    for any \(i > r\), where the second inequality follows from \Cref{lem:length-Koszul-bound} and the last equality follows from the condition \eqref{eq:stupid-truncation-of-sequences-rank-condition} on the ranks of \(P_{n, i}\).

    Since \(H_i(u) \colon H_i(\sigma_{\leq r+1}(P)) \to H_i(\sigma_{\leq 2r+1}(P))\) is an isomorphism in \(\prod_{n \geq 0} \Mod(\Gamma)\) for \(i \leq r\), the factorization \(u \simeq \varepsilon^v_{\sigma_{\leq 2r+1}(P)} \circ \tau\) in \Cref{lem:stupid-truncation-of-sequences} shows that
    \begin{equation} \label{eq:stupid-truncation-of-sequences-retraction-homology}
        H_i(\tau) \colon H_i(\sigma_{\leq r+1}(P)) \to H_i(K_v[-r] \otimes^L_A \sigma_{\leq 2r+1}(P)) \cong (H_{i+r}(\underline{x}^v; \sigma_{\leq 2r+1}(P_n)))_{n \geq 0}
    \end{equation}
    admits a retraction \(H_i(u)^{-1} \circ H_i(\varepsilon^v_{\sigma_{\leq 2r+1}(P)})\) for \(i \leq r\) in \(\prod_{n \geq 0} \Mod(\Gamma)\).
    Applying \Cref{lem:length-Koszul-bound} for \(F = \sigma_{\leq 2r+1}(P) \in \mcalS(\Gamma)\), the target \((H_{i+r}(\underline{x}^v; \sigma_{\leq 2r+1}(P_n)))_{n \geq 0}\) belongs to \(\mcalA_{\lambda}(\Gamma)\) for all \(i \in \setZ\).
    The retraction \eqref{eq:stupid-truncation-of-sequences-retraction-homology} then shows that \(H_i(\sigma_{\leq r+1}(P)) = (H_i(P_n))_{n \geq 0} \in \mcalA_{\lambda}(\Gamma)\) for \(i \leq r\).

    (3): Fix \(i \leq r\).
    By (1) and (2), \(q_{\Gamma}(u)\) and \(H_i(u)\) are isomorphisms in \(\mcalP^J(\Gamma)\) and \(\mcalA_{\lambda}(\Gamma)\), respectively.
    Moreover, since \(\cofib(u) \in \mcalN(\Gamma)\), the morphism
    \begin{equation*}
        K_v[-r] \otimes^L_A u \colon K_v[-r] \otimes^L_A \sigma_{\leq r+1}(P) \to K_v[-r] \otimes^L_A \sigma_{\leq 2r+1}(P)
    \end{equation*}
    has its cofiber in \(\mcalN^J(\Gamma)\). Hence it becomes an isomorphism after applying either \(q_{\Gamma}\) or \(Q_{\Gamma,\lambda} \circ H_i^{\mcalS}\) by \Cref{lem:category-of-sequences-abelian-SN}.

    By the naturality of \(\varepsilon^v\), we have
    \begin{equation*}
        u \circ \varepsilon^v_{\sigma_{\leq r+1}(P)} \simeq \varepsilon^v_{\sigma_{\leq 2r+1}(P)} \circ (K_v[-r] \otimes^L_A u).
    \end{equation*}
    Combining this with the retraction of \eqref{eq:stupid-truncation-of-sequences-morphism-q}, we obtain
    \begin{equation*}
        q_{\Gamma}(\varepsilon^v_{\sigma_{\leq r+1}(P)}) \circ q_{\Gamma}(K_v[-r] \otimes^L_A u)^{-1} \circ q_{\Gamma}(\tau) \simeq q_{\Gamma}(u)^{-1} \circ q_{\Gamma}(\varepsilon^v_{\sigma_{\leq 2r+1}(P)}) \circ q_{\Gamma}(\tau) \simeq \id_{q_{\Gamma}(\sigma_{\leq r+1}(P))}.
    \end{equation*}
    Thus \(H_i^{\mcalP}(q_{\Gamma}(\varepsilon^v_{\sigma_{\leq r+1}(P)}))\) is a split epimorphism and \(H_i^{\mcalP}(q_{\Gamma}(\tau))\) is a split monomorphism in \(\mcalL_{\lambda}(\Gamma)\).
    Similarly, using the retraction of \eqref{eq:stupid-truncation-of-sequences-retraction-homology}, we see that \(Q_{\Gamma, \lambda}(H_i(\varepsilon^v_{\sigma_{\leq r+1}(P)}))\) is a split epimorphism and \(Q_{\Gamma, \lambda}(H_i(\tau))\) is a split monomorphism in \(\mcalL_{\lambda}(\Gamma)\).

    Since both the source and the target of the composite
    \begin{equation*}
        \tau \circ \varepsilon^v_{\sigma_{\leq r+1}(P)} \colon K_v[-r] \otimes^L_A \sigma_{\leq r+1}(P) \to K_v[-r] \otimes^L_A \sigma_{\leq 2r+1}(P)
    \end{equation*}
    belong to \(\mcalS^J(\Gamma)\), we can apply the compatibility in \Cref{lem:category-of-sequences-abelian-SN} to this composite.
    Taking images and using the above splittings, we obtain isomorphisms
    \begin{align*}
        H_i^{\mcalP}(q_{\Gamma}(\sigma_{\leq r+1}(P))) & \cong \Image(H_i^{\mcalP}(q_{\Gamma}(\tau \circ \varepsilon^v_{\sigma_{\leq r+1}(P)}))) \cong \Image(Q_{\Gamma, \lambda}(H_i^{\mcalS}(\tau \circ \varepsilon^v_{\sigma_{\leq r+1}(P)}))) \\
        & \cong Q_{\Gamma, \lambda}(H_i(\sigma_{\leq r+1}(P))) \cong Q_{\Gamma, \lambda}((H_i(P_n))_{n \geq 0})
    \end{align*}
    in \(\mcalL_{\lambda}(\Gamma)\) for \(i \leq r\).

    Applying \(H_i^{\mcalP}\) to the splitting morphism \eqref{eq:stupid-truncation-of-sequences-morphism-q}, we have a splitting morphism
    \begin{align*}
        H_i^{\mcalP}(q_{\Gamma}(\sigma_{\leq r+1}(P))) & \hookrightarrow H_i^{\mcalP}(q_{\Gamma}(K_v[-r] \otimes^L_A \sigma_{\leq 2r+1}(P))) \\
        & = H_{i+r}^{\mcalP}(q_{\Gamma}(K_v \otimes^L_A \sigma_{\leq 2r+1}(P))) \cong Q_{\Gamma, \lambda}((H_{i+r}(\underline{x}^v; \sigma_{\leq 2r+1}(P_n)))_{n \geq 0})
    \end{align*}
    in \(\mcalL_{\lambda}(\Gamma)\) for \(i \geq r+1\).
    Applying \Cref{lem:length-Koszul-bound} for \(F = \sigma_{\leq 2r+1}(P) \in \mcalS(\Gamma)\), we have
    \begin{equation*}
        \lambda(H_{i+r}(\underline{x}^v; \sigma_{\leq 2r+1}(P_n))) \leq \sum_{j = 0}^{r} \lambda(H_j(\underline{x}^v; \Gamma)) \cdot \rank_{\Gamma}(P_{n, i+r-j}) = \smallo(s_n),
    \end{equation*}
    for \(i \geq r+1\), where the last equality follows from the condition \eqref{eq:stupid-truncation-of-sequences-rank-condition} on the ranks of \(P_{n, i}\) for \(i > r\).
    This shows that \(Q_{\Gamma, \lambda}((H_{i+r}(\underline{x}^v; \sigma_{\leq 2r+1}(P_n)))_{n \geq 0})\) vanishes in \(\mcalL_{\lambda}(\Gamma)\) for \(i \geq r+1\) and hence \(H_i^{\mcalP}(q_{\Gamma}(\sigma_{\leq r+1}(P))) = 0\) in \(\mcalL_{\lambda}(\Gamma)\) for \(i \geq r+1\).
\end{proof}

\begin{corollary} \label{cor:stupid-truncation-of-sequences-perfectoid}
    Let \((A, \Gamma, \underline{x})\) be an unramified generically Galois setup with \(d \defeq \dim(A)\) and write \(f \colon A \hookrightarrow \Gamma\) for the canonical inclusion.
    We take the basic setup \((A, \Gamma, \Gamma_{\infty}, \lambda_{\Gamma})\) and the perfectoid \(\Gamma_{\infty}\)-algebra \(C\) in \Cref{cor:setup-basic-setup}.
    Fix a sequence of positive integers \(\{s_n\}_{n \geq 0}\) and a sequence \(P = (P_n)_{n \geq 0} \in \prod_{n \geq 0}\mcalD(\Gamma)\) as in \Cref{lem:stupid-truncation-of-sequences} for \(r = d\) and \(J = \mfrakm_A\).
    Using the notation in \Cref{lem:homological-functor-of-sequences}, we have isomorphisms
    \begin{align*}
        h_i^A(f_*(q_{\Gamma}(\sigma_{\leq d+1}(P)))) & \cong \begin{cases}
            Q_{A, \length}((H_i(f_*(P_n)))_{n \geq 0}) & \text{if } i \leq d, \\
            0 & \text{if } i \geq d+1
        \end{cases}
        \quad \text{and} \\
        h_i^C(q_{\Gamma}(\sigma_{\leq d+1}(P))) & \cong \begin{cases}
            Q_{C, \lambda_{\Gamma}}((H_0(P_n \otimes^L_{\Gamma} C))_{n \geq 0}) & \text{if } i = 0, \\
            0 & \text{if } i \neq 0
        \end{cases}
    \end{align*}
    in \(\mcalL_{\length}(A)\) and \(\mcalL_{\lambda_{\Gamma}}(C)\), respectively.
\end{corollary}

\begin{proof}
    Since \(A\) and \(\Gamma\) have the same residue field, we have \(\length_A(f_*(M)) = \length_{\Gamma}(M)\) for any finite length \(\Gamma\)-module \(M\).
    So it induces a functor \(f_* \colon \mcalL_{\length}(\Gamma) \to \mcalL_{\length}(A)\) which is compatible with the quotient functors \(Q_{\Gamma, \length}\) and \(Q_{A, \length}\), the homological functors in \Cref{lem:category-of-sequences-abelian-SN}, and \(f_* \colon \mcalS(\Gamma) \to \mcalS(A)\) in \Cref{prop:category-of-sequences-adjoints}.
    So the first isomorphism follows from \Cref{cor:stupid-truncation-of-sequences}(3).

    For the second isomorphism, we apply \Cref{cor:stupid-truncation-of-sequences}(3) for the \(A\)-algebra \(C\) and the sequence of complexes \(P \otimes^L_{\Gamma} C = (P_n \otimes_{\Gamma} C)_{n \geq 0}\) to get an isomorphism
    \begin{equation*}
        h_i^C(q_{\Gamma}(\sigma_{\leq d+1}(P))) = H_i^{\mcalP}(q_C(\sigma_{\leq d+1}(P \otimes_{\Gamma} C))) \cong \begin{cases}
            Q_{C, \lambda_{\Gamma}}((H_i(P_n \otimes^L_{\Gamma} C))_{n \geq 0}) & \text{if } i \leq d, \\
            0 & \text{if } i \geq d+1
        \end{cases}
    \end{equation*}
    in \(\mcalL_{\lambda_{\Gamma}}(C)\).

    Since \(i + d + 1 \leq 2d + 1\) for \(1 \leq i \leq d\), the inclusion \(\sigma_{\leq 2d+1}(P_n) \to P_n\) induces an isomorphism on the \((i+d)\)-th Koszul homology with respect to \(\underline{x}^v\) after tensoring with \(C\).
    Using \Cref{cor:length-Koszul-bound}(2) for \(F = \sigma_{\leq 2d+1}(P)\) and the splitting in \Cref{lem:stupid-truncation-of-sequences}, we have
    \begin{equation*}
        \lambda_{\Gamma}(H_i(P_n \otimes^L_{\Gamma} C)) \leq \lambda_{\Gamma}(H_{i+d}(\underline{x}^v; P_n \otimes^L_{\Gamma} C)) \leq \rank_{A}(\Gamma) \cdot v^d \cdot \rank_{\Gamma}(P_{n, i+d}) = \smallo(s_n)
    \end{equation*}
    for \(1 \leq i \leq d\) by the condition \eqref{eq:stupid-truncation-of-sequences-rank-condition} on the ranks of \(P_{n, i}\).
    Thus \(Q_{C, \lambda_{\Gamma}}((H_i(P_n \otimes^L_{\Gamma} C))_{n \geq 0}) = 0\) for \(1 \leq i \leq d\). Together with the above isomorphism, this shows that \(h_i^C(q_{\Gamma}(\sigma_{\leq d+1}(P))) = 0\) for \(i \geq 1\).
\end{proof}

\subsection{Asymptotic comparisons of Euler characteristics}

Combining the results until now, we will prove two comparisons of limits of lengths (\Cref{theo:Euler-characteristic-equal,cor:Euler-characteristic-equal-perfectoid}).

\begin{notation} \label{notation:Euler-characteristic-comparison}
    Let \((A, \Gamma, \underline{x})\) be an unramified generically Galois setup.
    We take the basic setup \((A, \Gamma, \Gamma_{\infty}, \lambda_{\Gamma})\) and the perfectoid \(\Gamma_{\infty}\)-algebra \(C\) in \Cref{cor:setup-basic-setup}.
    Fix a sequence of positive integers \(\{s_n\}_{n \geq 0}\).

    In this case, for \(H\) in \Cref{const:category-of-sequences-supported-algebra}, the two abelian groups \(F_{H, i}(\Gamma) = \K_i^{\mfrakm_A}(H \otimes^L_A \Gamma)_{\setQ}\) and \(\K_i(\mcalP^{\mfrakm_A}_{\{s_n\}}(\Gamma))_{\setQ}\) are isomorphic by \Cref{prop:category-of-sequences-derived-Morita} for all \(i \in \setZ\).
    By the functoriality, these isomorphisms are compatible with extension and restriction of scalars along \(f \colon A \hookrightarrow \Gamma\) and with the action of \(G\).
\end{notation}

\begin{construction} \label{const:Euler-characteristic}
    Keep the notation in \Cref{notation:Euler-characteristic-comparison} and let \(V\) be the \(\setR\)-vector space in \Cref{notation:category-of-sequences-abelian-group}.
    Using \Cref{lem:homological-functor-of-sequences} and \Cref{lem:abelian-category-of-sequences-additive-function}, we can define group homomorphisms
    \begin{align*}
        \chi_A & \colon \K_0(\mcalP^{\mfrakm_A}_{\{s_n\}}(A)) \to V; \quad [X] \mapsto \sum_{i \in \setZ} (-1)^i \cdot \mu_{\length}(h_i^A(X)), \\
        \chi_{\Gamma} & \colon \K_0(\mcalP^{\mfrakm_A}_{\{s_n\}}(\Gamma)) \to V; \quad [X] \mapsto \chi_A(f_*([X])) = \sum_{i \in \setZ} (-1)^i \cdot \mu_{\length}(h_i^A(f_*(X))), \\
        \chi_C & \colon \K_0(\mcalP^{\mfrakm_A}_{\{s_n\}}(\Gamma)) \to V; \quad [X] \mapsto \sum_{i \in \setZ} (-1)^i \cdot \mu_{\lambda_{\Gamma}}(h_i^C(X)),
    \end{align*}
    where \(f_* \colon \mcalP^{\mfrakm_A}(\Gamma) \to \mcalP^{\mfrakm_A}(A)\) is the restriction of scalars functor in \Cref{prop:category-of-sequences-adjoints}.
    Note that the summations are finite since \(h_i^A(X)\) and \(h_i^C(X)\) are zero for all but finitely many \(i \in \setZ\) by \Cref{lem:category-of-sequences-abelian-SN} and the additivity of \(\mu_{\length}\) and \(\mu_{\lambda_{\Gamma}}\) in \Cref{lem:abelian-category-of-sequences-additive-function} ensures that the relations in \(\K_0\) are preserved.
\end{construction}

\begin{lemma} \label{lem:Euler-characteristic-computation}
    Keep the notation in \Cref{notation:Euler-characteristic-comparison}.
    For \(F = (F_n)_{n \geq 0} \in \mcalS^{\mfrakm_A}_{\{s_n\}}(\Gamma)\), we have equalities
    \begin{align*}
        \chi_{\Gamma}([q_{\Gamma}(F)]) = \chi_A([q_A(f_*(F))]) & = \bracketlr{\parenlr{\sum_{i \in \setZ} (-1)^i \frac{\length_{\Gamma}(H_i(F_n))}{s_n}}_{n \geq 0}} \in V, \\
        \chi_C([q_{\Gamma}(F)]) & = \bracketlr{\parenlr{\sum_{i \in \setZ} (-1)^i  \frac{\lambda_{\Gamma}(H_i(F_n \otimes^L_{\Gamma} C))}{s_n}}_{n \geq 0}} \in V.
    \end{align*}
    Note that \(\length_{\Gamma}(-)\) and \(\length_A(-)\) are the same since \(\Gamma\) is finite over \(A\) with the same residue field \(k\).
\end{lemma}

\begin{proof}
    This follows from the definitions of \(\chi_{\Gamma}\) and \(\chi_C\) in \Cref{const:Euler-characteristic}, the definitions of \(h_i^A\) and \(h_i^C\) in \Cref{lem:homological-functor-of-sequences}, and the constructions of \(\mu_{\length}\) and \(\mu_{\lambda_{\Gamma}}\) in \Cref{lem:abelian-category-of-sequences-additive-function}.
\end{proof}

The following theorem is our version of the asymptotic norm comparison in \cite{openai2026Positivity}*{Theorem~4.7}.
The compatible \(G\)-action on \(C\) and the \(G\)-invariance of \(\lambda_{\Gamma}\) allow us to compare the two Euler characteristics on each class individually.
Taking values in \(V\) also allows us to avoid the choice of an ultrafilter.

\begin{theorem} \label{theo:Euler-characteristic-equal}
    Keep the notation in \Cref{notation:Euler-characteristic-comparison}.
    Then \(\chi_{\Gamma}\) and \(\chi_C\) are equal.
    In particular, we have
    \begin{equation*}
        \lim_{n \to \infty} \sum_{i \in \setZ} (-1)^i \frac{\length_{\Gamma}(H_i(F_n)) - \lambda_{\Gamma}(H_i(F_n \otimes^L_{\Gamma} C))}{s_n} = 0
    \end{equation*}
    in \(\setR\) for any \(F = (F_n)_{n \geq 0} \in \mcalS^{\mfrakm_A}_{\{s_n\}}(\Gamma)\).
\end{theorem}

\begin{proof}
    Once we show \(\chi_{\Gamma} = \chi_C\), the second assertion follows from \Cref{lem:Euler-characteristic-computation}.

    To show the equality, it suffices to show that \(\chi_{\Gamma}\) and \(\chi_{C}\) are \(G\)-invariant and that they agree on \(f^*([q_A(M)])\) for all \(M \in \mcalA_{\length}(A)\) by \Cref{cor:K-theory-supported-Galois-unique}.

    Since \(C\) and the normalized length function \(\lambda_{\Gamma}\) are compatible with the \(G\)-action (\Cref{cor:setup-basic-setup}), \(\chi_C\) is \(G\)-invariant.
    The \(G\)-invariance of \(\chi_{\Gamma}\) follows from that of \(f_* \colon \mcalS(\Gamma) \to \mcalS(A)\).

    By \Cref{prop:K-theory-supported-Galois}, we have an equality
    \begin{equation*}
        [f_*f^*(q_A(M))] = f_*f^*([q_A(M)]) = \rank_A(\Gamma) \cdot [q_A(M)]
    \end{equation*}
    in \(F_{H, 0}(A) \cong \K_0(\mcalP^{\mfrakm_A}(A))_{\setQ}\).
    This shows
    \begin{equation} \label{eq:Euler-characteristic-equal-Gamma}
        \chi_{\Gamma}(f^*([q_A(M)])) = \chi_{A}(f_*f^*([q_A(M)])) = \rank_A(\Gamma) \cdot \chi_{A}([q_A(M)])
    \end{equation}
    in \(V\) for all \(M \in \mcalA_{\length}(A)\).

    On the other hand, since each \(M_n\) has finite length over \(A\), \Cref{theo:normalized-length-nontrivial,prop:Tor-length} give
    \begin{equation*}
        \lambda_{\Gamma}(H_i(M_n \otimes^L_A C)) = \begin{cases}
            \rank_A(\Gamma) \cdot \length_A(M_n) & \text{if } i = 0, \\
            0 & \text{if } i \neq 0
        \end{cases}
    \end{equation*}
    for all \(n \geq 0\).
    Combining this with \(f^*(M) = (M_n \otimes^L_A \Gamma)_{n \geq 0} \in \mcalS^{\mfrakm_A}(\Gamma)\), \Cref{lem:Euler-characteristic-computation} shows that
    \begin{align*}
        \chi_C(f^*([q_A(M)])) & = \bracketlr{\parenlr{\sum_{i \in \setZ} (-1)^i \frac{\lambda_{\Gamma}(H_i(f^*(M_n) \otimes^L_{\Gamma} C))}{s_n}}_{n \geq 0}} \\
        & = \bracketlr{\parenlr{\sum_{i \in \setZ} (-1)^i \frac{\lambda_{\Gamma}(H_i(M_n \otimes^L_A C))}{s_n}}_{n \geq 0}} \\
        & = \bracketlr{\parenlr{\frac{\rank_A(\Gamma) \cdot \length_A(M_n)}{s_n}}_{n \geq 0}} = \rank_A(\Gamma) \cdot \chi_A([q_A(M)])
    \end{align*}
    in \(V\), where the last equality follows from \Cref{lem:Euler-characteristic-computation} and the discreteness of \(M_n\).
    This equality and \eqref{eq:Euler-characteristic-equal-Gamma} show that \(\chi_{\Gamma}\) and \(\chi_C\) agree by \Cref{cor:K-theory-supported-Galois-unique}.
\end{proof}

For constant sequences, \Cref{theo:Euler-characteristic-equal} gives the following version of \cite{openai2026Positivity}*{Lemma~3.5}.

\begin{corollary} \label{cor:Euler-characteristic-equal-perfect}
    Keep the notation in \Cref{notation:Euler-characteristic-comparison}.
    Then any perfect \(\Gamma\)-complex \(P\) with \(\length_{\Gamma}(H_i(P)) < \infty\) for all \(i \in \setZ\) satisfies \(\lambda_{\Gamma}(H_i(P \otimes^L_{\Gamma} C)) < \infty\) for all \(i \in \setZ\) and
    \begin{equation*}
        \sum_{i \in \setZ} (-1)^i \length_{\Gamma}(H_i(P)) = \sum_{i \in \setZ} (-1)^i \lambda_{\Gamma}(H_i(P \otimes^L_{\Gamma} C))
    \end{equation*}
    in \(\setR\).
\end{corollary}

\begin{proof}
    By \(\length_{\Gamma}(H_i(P)) < \infty\) for all \(i \in \setZ\), the vanishing of \(H_i(P)\) for all but finitely many \(i \in \setZ\), and the compactness of \(P\), there exists an integer \(v > 0\) such that \(x_i^v \cdot \id_P \simeq 0\) in \(\mcalD(\Gamma)\) for all \(i = 1, \dots, d\), where \(\underline{x} = x_1, \dots, x_d\) is a regular system of parameters of \(A\).
    Take the constant sequence \(F = (P)_{n \geq 0} \in \prod_{n \geq 0} \mcalD(\Gamma)\).
    Choose a bounded finite free representative \((P_i)_{i \in \setZ}\) of \(P\) and use it for every term of the sequence \(F\).
    Since the rank of \(P_i\) is independent of \(n\), we have \(\rank_{\Gamma}(F_{n, i}) = \rank_{\Gamma}(P_i) = \bigO(1)\) along \(n\) for all \(i \in \setZ\) and hence \(F \in \mcalS^{\mfrakm_A}_{\{1\}}(\Gamma)\).

    Taking the base change along \(\Gamma \to C\), we have \(F \otimes^L_{\Gamma} C = (P \otimes^L_{\Gamma} C)_{n \geq 0} \in \mcalS^{\mfrakm_A}_{\{1\}}(C)\) and this shows the finiteness of \(\lambda_{\Gamma}(H_i(P \otimes^L_{\Gamma} C))\) for all \(i \in \setZ\) by \Cref{lem:category-of-sequences-abelian-SN}.

    Applying \Cref{theo:Euler-characteristic-equal} to \(F\) and \(\{s_n\} = \{1\}\), the desired equality holds in \(\setR\).
\end{proof}

\begin{corollary} \label{cor:Euler-characteristic-equal-perfectoid}
    Keep the notation in \Cref{notation:Euler-characteristic-comparison}.
    Take any noetherian local ring \(B\) with a finite local homomorphism \(B \to \Gamma\) with the same residue field.
    Let \(M = (M_n)_{n \geq 0} \in \mcalA_{\length}(B)\), where we take \(J = \mfrakm_B\) in \Cref{def:abelian-category-of-sequences}.
    Suppose that \(\beta_i^B(M_n) = \smallo(s_n)\) for every \(i > d = \dim(A)\).
    Then we have
    \begin{equation*}
        \lim_{n \to \infty} \parenlr{\frac{\lambda_{\Gamma}(M_n \otimes_B C)}{s_n} - \sum_{i=0}^d (-1)^i \frac{\length_{\Gamma}(\Tor^B_i(M_n, \Gamma))}{s_n}} = 0
    \end{equation*}
    in \(\setR\).
\end{corollary}

\begin{proof}
    Since \(M \in \mcalA_{\length}(B)\), we have \(\length_B(M_n) < \infty\) for all \(n \geq 0\) and there exists \(a > 0\) such that \(\mfrakm_B^a \cdot M_n = 0\) for all \(n \geq 0\).
    Choose a minimal free resolution \(P_n \to M_n\) of \(M_n\) over \(B\) for each \(n \geq 0\).
    By \Cref{prop:Tor-length}(1) and \(M \in \mcalA_{\length}(B)\), we have
    \begin{equation*}
        \rank_B(P_{n, i}) = \beta_i^B(M_n) = \length_B(\Tor^B_i(M_n, k)) \leq \length_B(M_n) \cdot \beta_i^B(k) = \bigO(s_n)
    \end{equation*}
    for all \(i \in \setZ\).
    The assumption on \(\beta_i^B(M_n) = \smallo(s_n)\) for \(i > d\) changes the above inequality to \(\rank_B(P_{n, i}) = \smallo(s_n)\) for \(i > d\).
    Also, \(\sqrt{\mfrakm_B \Gamma} = \mfrakm_{\Gamma} = \sqrt{\mfrakm_A \Gamma}\) ensures that \(\mfrakm_A^v \Gamma \subseteq \mfrakm_B^a \Gamma\) for some \(v > 0\) and then \(x_j^v \id_{M_n \otimes_B^L \Gamma} \simeq 0\) for all \(j = 1, \dots, d\) and \(n \geq 0\).
    
    This shows that the sequence \((M_n \otimes^L_B \Gamma)_{n \geq 0} = M \otimes^L_B \Gamma \cong P \otimes_B \Gamma = (P_n \otimes_B \Gamma)_{n \geq 0} \in \prod_{n \geq 0} \mcalD(\Gamma)\) satisfies the conditions in \Cref{lem:stupid-truncation-of-sequences} for a regular system of parameters \(\underline{x} = x_1, \dots, x_d\) of \(A\) and \(v\) taken above.
    \Cref{cor:stupid-truncation-of-sequences-perfectoid} then gives equalities
    \begin{align*}
        h_i^A(f_*(q_{\Gamma}(\sigma_{\leq d+1}(P) \otimes_B \Gamma))) & \cong \begin{cases}
            Q_{A, \length}((\Tor^B_i(M_n, \Gamma))_{n \geq 0}) & \text{if } i \leq d, \\
            0 & \text{if } i \geq d+1
        \end{cases}
        \quad \text{and} \\
        h_i^C(q_{\Gamma}(\sigma_{\leq d+1}(P) \otimes_B \Gamma)) & \cong \begin{cases}
            Q_{C, \lambda_{\Gamma}}((H_0(P_n \otimes_B C))_{n \geq 0}) \cong Q_{C, \lambda_{\Gamma}}((M_n \otimes_B C)_{n \geq 0}) & \text{if } i = 0, \\
            0 & \text{if } i \neq 0
        \end{cases}
    \end{align*}
    in \(\mcalL_{\length}(A)\) and \(\mcalL_{\lambda_{\Gamma}}(C)\), respectively.
    This and \Cref{lem:abelian-category-of-sequences-additive-function} show
    \begin{align*}
        \chi_{\Gamma}([q_{\Gamma}(\sigma_{\leq d+1}(P) \otimes_B \Gamma)]) & = \sum_{i=0}^d (-1)^i \cdot \mu_{\length}(Q_{A, \length}((\Tor^B_i(M_n, \Gamma))_{n \geq 0})) \\
        & = \bracketlr{\parenlr{\sum_{i=0}^d (-1)^i \frac{\length_{\Gamma}(\Tor^B_i(M_n, \Gamma))}{s_n}}_{n \geq 0}} \quad \text{and} \\
        \chi_C([q_{\Gamma}(\sigma_{\leq d+1}(P) \otimes_B \Gamma)]) & = \mu_{\lambda_{\Gamma}}(Q_{C, \lambda_{\Gamma}}((M_n \otimes_B C)_{n \geq 0})) = \bracketlr{\parenlr{\frac{\lambda_{\Gamma}(M_n \otimes_B C)}{s_n}}_{n \geq 0}}
    \end{align*}
    in \(V\).
    Using the equality \(\chi_{\Gamma} = \chi_C\) in \Cref{theo:Euler-characteristic-equal}, we have the desired equality.
\end{proof}

\section{Positivity of Serre's intersection multiplicity} \label{section:positivity-of-Serre}

We now combine the results of the preceding sections to prove Serre's positivity conjecture.

\subsection{Reduction step}

We first recall the dimension inequality, the vanishing theorem, and the equicharacteristic case of the positivity conjecture.

\begin{theorem}[{Serre, Gillet--Soul\'e, and Roberts}] \label{theo:Serre-vanishing}
    Let \((R, \mfrakm, k)\) be a regular local ring and let \(M\) and \(N\) be two non-zero finitely generated \(R\)-modules such that \(\length_R(M \otimes_R N) < \infty\).
    Then the following assertions hold:
    \begin{enumerate}
        \item We have \(\dim(M) + \dim(N) \leq \dim(R)\). 
        \item If \(\dim(M) + \dim(N) < \dim(R)\), then \(\chi^R(M, N) = 0\).
        \item If \(R\) contains a field and \(\dim(M) + \dim(N) = \dim(R)\), then \(\chi^R(M, N) > 0\).
    \end{enumerate}
\end{theorem}

\begin{proof}
    (1) follows from \cite{serre1975Algebre}*{Chapter V, \S B.6, Theorem 3}.
    (2) was proved independently by Gillet--Soul\'e (\cite{gillet1987Intersection}*{Corollary 5.6}) and by Roberts (\cite{roberts1985Vanishing}*{Theorem 1}); Gillet--Soul\'e announced their result in \cite{gillet1985Ktheorie}.
    (3) also follows from \cite{serre1975Algebre}*{Chapter V, \S B.3, Theorem 1}.
\end{proof}

\begin{lemma} \label{lem:Serre-setup-existence}
    Any positive-dimensional complete noetherian local domain \(\Gamma\) with algebraically closed residue field \(k\) of characteristic \(p > 0\) admits a generically separable finite local extension \(A \hookrightarrow \Gamma\) from a complete unramified regular local ring \(A\) of the form \(A = W(k)[[x_2, \dots, x_d]]\) or \(A = k[[x_1, \dots, x_d]]\) for some \(d > 0\).

    Moreover, there exists a finite local extension \(S\) of \(\Gamma\) which is a local normal domain with the same residue field \(k\) and the extension \(\Frac(S)/\Frac(A)\) is Galois. Namely, \((A, S, \underline{x})\) is an unramified generically Galois setup for \(\underline{x} = p, x_2, \dots, x_d\) or \(\underline{x} = x_1, \dots, x_d\).
\end{lemma}

\begin{proof}
    If \(\Gamma\) is of mixed characteristic \((0, p)\), then we can take a system of parameters \(\underline{x} = p, x_2, \dots, x_d\) of \(\Gamma\) and a subring \(A = W(k)[[x_2, \dots, x_d]]\) of \(\Gamma\) such that \(\Gamma\) is finite over \(A\) by the Cohen structure theorem.
    The extension \(A \hookrightarrow \Gamma\) is generically separable since \(A\) is of characteristic \(0\).

    If \(\Gamma\) is of equal characteristic \(p > 0\), then we can use the Cohen--Gabber theorem (\cite{illusie2012Travaux}*{Expos\'e IV, Th\'eor\`eme 2.1.1} or \cite{kurano2018Elementary}*{Theorem 1.1}) to take a desired system of parameters and a generically separable finite local extension \(A \hookrightarrow \Gamma\).

    Let \(S\) be the integral closure of \(A\) in the Galois closure of \(\Frac(\Gamma)\) over \(\Frac(A)\).
    Since \(\Gamma\) is integral over \(A\), it is contained in \(S\).
    Then the fraction field of \(S\) is the Galois closure of \(\Frac(\Gamma)\) over \(\Frac(A)\).
    Excellence of \(A\) ensures that \(S\) is finite over \(A\). Since \(A\) is complete and \(S\) is a domain, \(S\) is isomorphic to a finite product of local rings and thus \(S\) is a local domain.
    This shows that \(S\) is a finite normal local domain over \(\Gamma\) and the residue field of \(S\) is \(k\) since \(k\) is algebraically closed.
    Consequently, the triple \((A, S, \underline{x})\) is an unramified generically Galois setup for \(\underline{x} = p, x_2, \dots, x_d\) or \(\underline{x} = x_1, \dots, x_d\).
\end{proof}

Using the previous results, we can reduce Serre's positivity conjecture to the following case:

\begin{lemma} \label{lem:reduction}
    The positivity of Serre's intersection multiplicity (\Cref{conj:SerreConjecture}) can be reduced to the case where \(R\) is complete with algebraically closed residue field of positive characteristic \(p > 0\), and \(S = M\) and \(T = N\) are two positive-dimensional finite local \(R\)-algebras with the same residue field \(k\).
    Moreover, we may assume that \(S\) and \(T\) are normal domains admitting unramified generically Galois setups \((A_S, S, \underline{s})\) and \((A_T, T, \underline{t})\).
\end{lemma}

\begin{proof}
    By \Cref{theo:Serre-vanishing}(3), we may assume that \(R\) does not contain a field and hence it has at least one prime integer \(p > 0\) in \(\mfrakm_R\).
    As in the proof of \cite{ma2017Lechs}*{Lemma 2.2}, we can take a flat local extension \(R \to R'\) to a regular local ring \((R', \mfrakm_{R'}, k')\) satisfying that \(\mfrakm_R R' = \mfrakm_{R'}\) and \(k'\) is an algebraic closure of \(k\).
    Taking the completion of \(R'\), we may assume that \(R'\) is complete.
    These properties ensure that \(\chi^{R}(M, N) = \chi^{R'}(M', N')\) for \(M' = M \otimes_R R'\) and \(N' = N \otimes_R R'\) holds.
    Moreover, using the Hilbert--Samuel functions, we can show that \(\dim(M) = \dim(M')\), \(\dim(N) = \dim(N')\), and \(\dim(R) = \dim(R')\) hold.
    This reduces to the case where \((R, \mfrakm_R, k)\) is a complete regular local ring with an algebraically closed residue field \(k\) of positive characteristic \(p > 0\).

    Take finite filtrations of \(M\) and \(N\) by finitely generated \(R\)-submodules whose successive quotients are isomorphic to \(R/P_i\) and \(R/Q_j\) for some prime ideals \(P_i\) and \(Q_j\) of \(R\), respectively (\citeSta{00L0}).
    They satisfy \(\Supp(M) = \cup_i V(P_i)\) and \(\Supp(N) = \cup_j V(Q_j)\) (\citeSta{00L4}) and hence every \(P_i + Q_j\) is \(\mfrakm_R\)-primary since \(\length_R(M \otimes_R N) < \infty\).
    By the additivity of \(\chi^R(-, -)\) in each variable, we have
    \begin{equation*}
        \chi^R(M, N) = \sum_{i, j} \chi^R(R/P_i, R/Q_j)
    \end{equation*}
    and \(\dim(R/P_i) \leq \dim(M)\) and \(\dim(R/Q_j) \leq \dim(N)\) hold for all \(i\) and \(j\).

    If one of the pairs \((P_i, Q_j)\) satisfies \(\dim(R/P_i) < \dim(M)\) or \(\dim(R/Q_j) < \dim(N)\), then we have \(\dim(R/P_i) + \dim(R/Q_j) < \dim(M) + \dim(N) = \dim(R)\) and hence \(\chi^R(R/P_i, R/Q_j) = 0\) by \Cref{theo:Serre-vanishing}(2).
    Since \(\Supp(M) = \cup_i V(P_i)\) and \(\Supp(N) = \cup_j V(Q_j)\), there exists at least one pair \((P_i, Q_j)\) satisfying \(\dim(R/P_i) = \dim(M)\) and \(\dim(R/Q_j) = \dim(N)\).
    So it suffices to show the positivity of \(\chi^R(R/P, R/Q)\) for all pairs of prime ideals \(P\) and \(Q\) of \(R\) satisfying \(\dim(R/P) + \dim(R/Q) = \dim(R)\) and \(P + Q\) is \(\mfrakm_R\)-primary.

    If \(\dim(R/P) = 0\), then \(P = \mfrakm_R\) and \(\dim(R/Q) = \dim(R)\) and \(Q = 0\) hold.
    In this case, we have \(\chi^R(R/P, R/Q) = \chi^R(k, R) = 1\) and the positivity holds.
    So we may assume that \(\dim(R/P) > 0\) and \(\dim(R/Q) > 0\).

    By \Cref{lem:Serre-setup-existence}, we can take finite normal local domain extensions \(S\) and \(T\) of \(R/P\) and \(R/Q\), respectively, which admit unramified generically Galois setups \((A_S, S, \underline{s})\) and \((A_T, T, \underline{t})\).
    In this case, \(\dim(S) = \dim(R/P)\) and \(\dim(T) = \dim(R/Q)\) hold, and \(\Supp(S) = V(P)\) and \(\Supp(T) = V(Q)\) hold in \(\Spec(R)\).
    Since \(P + Q\) is \(\mfrakm_R\)-primary, we have \(\length_R(S \otimes_R T) < \infty\).

    Since \(S\) and \(T\) are finite over \(R/P\) and \(R/Q\), respectively, their residue fields are finite extensions of \(k\) and hence they are equal to \(k\) since \(k\) is algebraically closed.

    Put \(r_S \defeq \rank_{R/P} S\) and \(r_T \defeq \rank_{R/Q} T\).
    It suffices to show the equality
    \begin{equation*}
        \chi^R(S, T) = r_S r_T \chi^R(R/P, R/Q).
    \end{equation*}
    Choose bases of \(\Frac(S)\) and \(\Frac(T)\) over \(\Frac(R/P)\) and \(\Frac(R/Q)\), respectively.
    After clearing denominators, we may assume that the basis elements belong to \(S\) and \(T\), respectively. We obtain exact sequences
    \begin{equation*}
        0 \to (R/P)^{\oplus r_S} \to S \to L_S \to 0 \quad \text{and} \quad 0 \to (R/Q)^{\oplus r_T} \to T \to L_T \to 0
    \end{equation*}
    of \(R\)-modules, where \(L_S\) and \(L_T\) are finitely generated torsion modules over \(R/P\) and \(R/Q\), respectively.
    This says that \(\length_R(L_S \otimes_R T)\) and \(\length_R(S \otimes_R L_T)\) are finite.
    If \(L_S\) is zero, \(\chi^R(L_S, T) = 0\) holds.
    If \(L_S\) is non-zero, there exists a non-zero element in \(R/P\) that annihilates \(L_S\), which implies \(\dim(L_S) < \dim(R/P) = \dim(S)\) and hence \(\chi^R(L_S, T) = 0\) by \Cref{theo:Serre-vanishing}(2).
    Similarly, we have \(\chi^R(R/P, L_T) = 0\).

    By the additivity of \(\chi^R(-, -)\) in each variable, we have
    \begin{equation*}
        \chi^R(S, T) = r_S \chi^R(R/P, T) = r_S r_T \chi^R(R/P, R/Q)
    \end{equation*}
    as desired.
\end{proof}

\subsection{Proof in the generically Galois setup}

\begin{notation} \label{notation:Serre-intersection-multiplicity}
    Let \((R, \mfrakm_R, k)\) be a regular local ring with residue characteristic \(p > 0\).
    Let \(S\) and \(T\) be positive-dimensional normal local integral domains that are finite over \(R\) and have the same residue field \(k\).
    Suppose that
    \begin{equation*}
        \length_R(S \otimes_R T) < \infty \quad \text{and} \quad \dim(S) + \dim(T) = \dim(R).
    \end{equation*}
\end{notation}

\begin{lemma} \label{lem:Serre-regular-sequence}
    Keep the notation in \Cref{notation:Serre-intersection-multiplicity}.
    Then there exists a regular sequence \(\underline{r} = r_1, \dots, r_{\dim(S)}\) of \(R\) whose elements lie in \(\ker(R \to T)\) and whose image in \(S\) is a system of parameters of \(S\).
\end{lemma}

\begin{proof}
    Since \(S\) and \(T\) are integral domains, \(P \defeq \ker(R \to S)\) and \(Q \defeq \ker(R \to T)\) are prime ideals of \(R\) with \(\dim(R/P) = \dim(S)\) and \(\dim(R/Q) = \dim(T)\). In particular, we have \(\height(P) = \dim(T)\) and \(\height(Q) = \dim(S)\).
    Since \(S\) and \(T\) are finite over \(R\) and \(\length_R(S \otimes_R T)\) is finite, we have
    \begin{equation*}
        \Spec(R) \supseteq V(P+Q) = \Supp(S) \cap \Supp(T) = \Supp(S \otimes_R T) = \{\mfrakm_R\} \cong V((P+Q)/P) \subseteq \Spec(R/P).
    \end{equation*}
    Since \(S\) is a finite extension of \(R/P\), the extension \(QS\) is \(\mfrakm_S\)-primary in \(S\).

    Suppose that a regular sequence \(r_1, \dots, r_{j-1} \in Q\) in \(R\) exists such that \(\dim(S/(r_1, \dots, r_{j-1})S) = \dim(S)-j+1 > 0\). We allow \(j = 1\) for the base case.
    Take any associated prime ideal \(\mfrakp\) of \(R/(r_1, \dots, r_{j-1})\) having height \(j-1\) in \(R\).
    Since \(j-1 < \dim(S)\), it does not contain \(Q\).
    On the other hand, any minimal prime ideal \(\mfrakq\) of \(S/(r_1, \dots, r_{j-1})S\) is not \(\mfrakm_S\)-primary in \(S\) since \(\dim(S/(r_1, \dots, r_{j-1})S) > 0\).
    This shows that the contraction of \(\mfrakq\) to \(R\) does not contain \(Q\).

    By the prime avoidance lemma, we can take an element \(r_j \in Q\) which does not belong to any of the associated prime ideals of \(R/(r_1, \dots, r_{j-1})\) and the contraction of any minimal prime ideal of \(S/(r_1, \dots, r_{j-1})S\).
    Therefore, \(r_j \in R/(r_1, \dots, r_{j-1})\) is a non-zero divisor and the image of \(r_j\) in \(S/(r_1, \dots, r_{j-1})S\) is not contained in any minimal prime ideal of \(S/(r_1, \dots, r_{j-1})S\).
    This shows that \(r_1, \dots, r_j\) is a regular sequence in \(R\) and the inequalities
    \begin{equation*}
        \dim(S) - j \leq \dim(S/(r_1, \dots, r_j)S) \leq \dim(S/(r_1, \dots, r_{j-1})S) - 1 = \dim(S) - j.
    \end{equation*}
    This ensures the desired sequence \(\underline{r} = r_1, \dots, r_{\dim(S)}\) exists in \(Q\).
\end{proof}

We now combine the two comparisons of Euler characteristics to prove positivity in the generically Galois setup, following the argument in \cite{openai2026Positivity}*{\S~5}.

\begin{theorem} \label{theo:Serre-positivity-setup-case}
    Keep the notation in \Cref{notation:Serre-intersection-multiplicity}.
    Suppose that \(S\) and \(T\) both admit unramified generically Galois setups \((A_S, S, \underline{s})\) and \((A_T, T, \underline{t})\).
    Then \(\chi^R(S, T) > 0\) holds.
    More precisely, let \(C_S\), \(C_T\) and \(\lambda_S\), \(\lambda_T\) be the perfectoid algebras and normalized lengths associated to the setups by \Cref{cor:setup-basic-setup}, respectively. Then we have an inequality
    \begin{equation*}
        \chi^R(S, T) \geq \lambda_S(C_S/\mfrakm_S C_S) \cdot \lambda_T(C_T/\mfrakm_T C_T) > 0.
    \end{equation*}
\end{theorem}

\begin{proof}
    Take a minimal free resolution \(F \to T\) of \(T\) over \(R\).
    Take a perfect \(S\)-complex \(P \defeq F \otimes_R S\), which is isomorphic to \(T \otimes^L_R S\) in \(\mcalD(S)\).
    Since \(\length_S(H_i(P)) = \length_S(\Tor_i^R(T, S)) = \length_R(\Tor_i^R(T, S))\) is finite, we can apply \Cref{cor:Euler-characteristic-equal-perfect} to \(P\) to get an equality
    \begin{align*}
        \chi^R(S, T) & = \sum_{i = 0}^{\dim(R)} (-1)^i \length_S(H_i(P)) \\
        & = \sum_{i = 0}^{\dim(R)} (-1)^i \lambda_S(H_i(P \otimes_S C_S)) = \sum_{i = 0}^{\dim(R)} (-1)^i \lambda_S(\Tor_i^R(T, C_S)),
    \end{align*}
    where the first equality follows from \(\length_S = \length_R\) for \(S\)-modules by \(R/\mfrakm_R \cong S/\mfrakm_S\).
    Choose an \(R\)-regular sequence \(\underline{r}\) in \(\ker(R \to T)\) as in \Cref{lem:Serre-regular-sequence}. Since \(T\) is a finite \(R/(\underline{r})\)-module and the image of \(\underline{r}\) in \(S\) is a system of parameters, we have \(\lambda_{S}(\Tor_i^R(T, C_S)) = 0\) for all \(i > \dim(R) - \dim(S) = \dim(T)\).
    Therefore, we have an equality
    \begin{equation} \label{eq:Serre-positivity-equality-length-lambda}
        \chi^R(S, T) = \sum_{i = 0}^{\dim(T)} (-1)^i \lambda_S(\Tor_i^R(T, C_S))
    \end{equation}
    in \(\setR\).

    Next, applying \Cref{prop:normalized-length-approximation} to \(R \to S\), \(C_S\), and \(\underline{r}\), we obtain a sequence \(\{C_{S, n}\}_{n \geq 0}\) of \(\mfrakm_R^{\infty}\)-torsion finite \(R/(\underline{r})\)-modules and a sequence of positive integers \(\{s_n\}_{n \geq 0}\) such that the equality
    \begin{equation} \label{eq:Serre-positivity-equality-lambda-limit}
        \sum_{i = 0}^{\dim(T)} (-1)^i \lambda_S(\Tor_i^R(T, C_S)) = \lim_{n \to \infty} \sum_{i = 0}^{\dim(T)} (-1)^i \frac{\length_{R/(\underline{r})}{(\Tor_i^{R/(\underline{r})}(C_{S, n}, T))}}{s_n}
    \end{equation}
    holds.

    By \Cref{cor:normalized-length-approximation-asymptotic}, the sequence \(\{C_{S, n}\}_{n \geq 0}\) belongs to \(\mcalA_{\length}(R/(\underline{r}))\) and \(\beta_i^{R/(\underline{r})}(C_{S, n}) = \smallo(s_n)\) for all \(i > \dim(T)\).
    Applying \Cref{cor:Euler-characteristic-equal-perfectoid} for \(R/(\underline{r}) \to T\) and the sequence \(\{C_{S, n}\}_{n \geq 0}\), we have an equality
    \begin{equation} \label{eq:Serre-positivity-equality-lambda-limit-C}
        \lim_{n \to \infty} \sum_{i = 0}^{\dim(T)} (-1)^i \frac{\length_{R/(\underline{r})}{\Tor_i^{R/(\underline{r})}(C_{S, n}, T)}}{s_n} = \lim_{n \to \infty} \frac{\lambda_T(C_{S, n} \otimes_{R/(\underline{r})} C_T)}{s_n}.
    \end{equation}
    The surjection \(C_{S, n} \otimes_{R/(\underline{r})} C_T \twoheadrightarrow C_{S, n} \otimes_{R/(\underline{r})} C_T/\mfrakm_T C_T \cong (C_T/\mfrakm_T C_T)^{\oplus \beta_0^{R/(\underline{r})}(C_{S, n})}\) shows that
    \begin{align}
        \label{eq:Serre-positivity-inequality-lambda-limit-C} \lim_{n \to \infty} \frac{\lambda_T(C_{S, n} \otimes_{R/(\underline{r})} C_T)}{s_n} & \geq \lim_{n \to \infty} \frac{\beta_0^{R/(\underline{r})}(C_{S, n}) \cdot \lambda_T(C_T/\mfrakm_T C_T)}{s_n} \\
        & \geq \lambda_S(C_S/\mfrakm_S C_S) \cdot \lambda_T(C_T/\mfrakm_T C_T) > 0, \nonumber
    \end{align}
    where the second inequality follows from \Cref{cor:normalized-length-approximation-asymptotic} with \(\lambda_S(C_S/\mfrakm_R C_S) \geq \lambda_S(C_S/\mfrakm_S C_S)\) and the positivity follows from \Cref{theo:normalized-length-nontrivial,prop:nontrivial-CM}.

    These equalities and inequalities \eqref{eq:Serre-positivity-equality-length-lambda}, \eqref{eq:Serre-positivity-equality-lambda-limit}, \eqref{eq:Serre-positivity-equality-lambda-limit-C}, and \eqref{eq:Serre-positivity-inequality-lambda-limit-C} prove the assertion.
\end{proof}

\begin{theorem}[{\cite{openai2026Positivity}*{Theorem 1.1}; \Cref{conj:SerreConjecture}}] \label{theo:Serre-positivity}
    The positivity of Serre's intersection multiplicity holds.
\end{theorem}

\begin{proof}
    This follows from \Cref{lem:reduction,theo:Serre-positivity-setup-case}.
\end{proof}





\end{document}